\documentclass[11pt,a4paper]{article}
\usepackage[T1]{fontenc}
\usepackage[utf8]{inputenc}
\usepackage{lmodern}
\usepackage[margin=2.6cm]{geometry}
\usepackage{amsthm,amsmath,amsfonts,amssymb}
\usepackage[numbers,sort&compress]{natbib}
\usepackage{graphicx}
\usepackage{mathtools}
\usepackage{microtype}
\usepackage{hyperref}
\hypersetup{colorlinks=true,linkcolor=black,citecolor=blue,urlcolor=black,
  pdfauthor={Vasileios E. Papageorgiou},
  pdftitle={Stochastic ordering and joint limit theorems for epidemic diffusion models with gatherings}}
\mathtoolsset{showonlyrefs=true}
\NewCommandCopy{\originaleqref}{\eqref}
\DeclareRobustCommand{\eqref}[1]{\begingroup\hypersetup{linkcolor=blue}\originaleqref{#1}\endgroup}
\DeclareRobustCommand{\secref}[1]{\begingroup\hypersetup{linkcolor=blue}\ref{#1}\endgroup}
\AddToHook{env/table/begin}{\setlength{\belowcaptionskip}{6pt}}
\theoremstyle{plain}
\newtheorem{theorem}{Theorem}[section]
\newtheorem{proposition}[theorem]{Proposition}
\newtheorem{lemma}[theorem]{Lemma}
\newtheorem{corollary}[theorem]{Corollary}
\theoremstyle{definition}

\theoremstyle{plain}
\newcommand{\E}{\mathbb E}
\newcommand{\PP}{\mathbb P}
\newcommand{\ind}{\mathbf{1}}
\newcommand{\dif}{\,\mathrm{d}}
\newcommand{\dd}{\mathrm{d}}
\newcommand{\Dt}{\mathcal D}
\newcommand{\QQ}{\mathcal Q}
\newcommand{\sgn}{\operatorname{sgn}}
\newcommand{\eps}{\varepsilon}
\begin{document}
\title{Stochastic ordering and joint limit theorems for\\ epidemic diffusion models with gatherings}
\author{Vasileios E. Papageorgiou\thanks{Department of Mathematics, National and Kapodistrian University of Athens, Athens, Greece. Email: \href{mailto:vpapageor@math.uoa.gr}{vpapageor@math.uoa.gr}. ORCID: \href{https://orcid.org/0000-0002-8131-3484}{0000-0002-8131-3484}.}}
\date{}
\maketitle
\begin{abstract}
We introduce an SIR diffusion in which transmission occurs at social gatherings of random size. Varying the dependence between infections within a gathering, at fixed individual risks, isolates its effect at fixed mean incidence. We study the ordering and joint law of peak prevalence, final size and extinction time. Measuring time by cumulative removals yields exact comparisons at every noise level and estimates that hold over the whole outbreak.

Our main contributions are threefold. For diffusions with a decreasing resource, we characterize the order of upper exit probabilities under all time and resource limits and couple the running maxima, even against competitors with history-dependent coefficients. For small noise, we obtain Gaussian fluctuations of peak and final size and an independent Gumbel limit for extinction time, which decouples from final size only at rate $\sigma\log(1/\sigma)$. We prove the joint limit also for the corresponding Markov chain with random removals. For initially growing pairwise epidemics, larger gatherings reduce expected peak and final size yet prolong the epidemic.
\end{abstract}



\section{Introduction}\label{sec:intro}

In the standard susceptible--infectious--removed (SIR) model, infection spreads through pairwise contacts. At a social gathering, several susceptible individuals may be exposed to the same source of infection. In large populations, each gathering may involve relatively few individuals, yet the combined effect of many gatherings determines how prevalence fluctuates about its deterministic trajectory. Two transmission mechanisms may agree on each attendee's infection probability and hence on mean incidence, while assigning different probabilities to simultaneous infections. These differences matter when assessing the likelihood of an epidemic exceeding a prescribed level.

In a small population, a single infection may trigger an intervention, and the quantities that guide it are the three we study: how high prevalence rises, how many are infected in total and how long the outbreak lasts. Continuous-time Markov chains retain the individual transitions that determine when such events occur. For duration, Economou, G\'omez-Corral and L\'opez-Garc\'ia~\cite{EconomouSIS} study outbreak duration under heterogeneous contacts. For total burden, Lef\`evre and Simon~\cite{LefevreSimon} relate the stages of infection to final size and severity. For the timing of interventions, Lef\`evre and Picard~\cite{LefevrePicard} determine the distribution of the population state at successive detections, and the cost of a threshold policy~\cite{PapCost} depends on how high prevalence rises and when it crosses the threshold. These crossing times respond to demographic change~\cite{PapDemo}, and asymptomatic infections contribute to the peak level itself~\cite{PapSuASR}. In large populations such chains are usually replaced by fluid and diffusion limits, and the effect of grouped transmission on the same three quantities must be studied in that setting.

For large populations, Ball and Neal~\cite{BallNeal} derive a functional central limit theorem for epidemics with short-lived mixing groups. Under their matching conditions, pairs maximize the probability and limiting size of a major outbreak. Their subsequent work~\cite{BallNeal2} couples the initial epidemic to a branching process. The effect of group size on mean incidence is captured by the nonlinear function derived by Cortez~\cite{Cortez} for gatherings of random size. Higher-order interactions also arise in stochastic simplicial models~\cite{Simplicial}.

In this paper, we introduce an SIR diffusion that separates the effect of gathering size on mean incidence from that of dependence on transmission variability. We retain the incidence function of Ball and Neal~\cite{BallNeal} and Cortez~\cite{Cortez} and specify the transmission variance through the second moment of the number of infections per gathering. Under conditional independence, this moment already appears in the covariance structure of Ball and Neal~\cite{BallNeal}. We allow infection outcomes to remain dependent given the composition of a gathering. Varying this dependence while preserving the marginal infection probabilities changes the fluctuations about a common deterministic trajectory. By specifying the diffusion directly, we can study these fluctuations both at a fixed noise level and as the noise vanishes. The diffusion keeps removals deterministic, so that the combined proportion of susceptible and infectious individuals can only decrease. We also treat the Markov chain with random removals that describes a finite population, and show that the limiting results hold for it.

The comparison of epidemic peaks leads to a first-passage problem. Daniels~\cite{Daniels} and Barbour~\cite{BarbourPeak} relate the maximum number of infectives to Brownian boundary crossing. The timing of the maximum also enters the study of random walks~\cite{DS} and epidemic first-passage times~\cite{Curran}. A crossing indicator is generally nonconvex, which limits the use of convex orders~\cite{Hajek,LiuPages}. In diffusion control, Pestien and Sudderth~\cite{PS} identify the role of drift per unit variance in reaching a goal. Sudderth and Weerasinghe~\cite{SW} show how volatility also enters when time is limited. Related stopping problems appear in~\cite{KS,Makasu}. B\"auerle and Bayraktar~\cite{BB} order controlled diffusions after separate changes of time. For epidemic peaks we need to retain the same observation dates in both models.

The peak gives only a partial account of epidemic severity. Dunstan~\cite{Dunstan} derives asymptotic expansions for the first two moments of final size, and Amador and L\'opez-Herrero~\cite{Amador} study cumulative and maximum infections in an SEIR model. Turning to duration, Windridge~\cite{Windridge} obtains a Gumbel extinction limit for a subcritical branching process associated with an SIR epidemic on a random graph. We ask how the size of gatherings and the dependence of infections within them affect the ordering and joint law of peak prevalence, final size and extinction time.

Two outbreaks can reach the same prevalence at the same time with different numbers of susceptibles left. This difference affects their chances of reaching the next level. In our diffusion the same Brownian increment enters the susceptible and infectious proportions with opposite signs. Their sum decreases only through removals. We use this sum as a resource and measure time by the amount consumed. In this clock the comparison of crossings reduces to parabolic equations in which the remaining resource plays the role of time, and the same clock gives estimates that hold uniformly over the whole outbreak. The first use yields exact comparisons at every noise level, and the second yields the small-noise limits. Near extinction the rate of removal tends to zero, so we use a different clock to study duration.

Our first contribution is a comparison theorem for diffusions with a decreasing resource. Weerasinghe~\cite{Fuel} studies a resource spent at a reflecting boundary. Here consumption occurs in the interior at a rate that can depend on both coordinates and differ between systems. Under monotonicity in one system, three local inequalities characterize the order of upper exit probabilities over all intervals, deadlines and resource allowances. Level-crossing orders compare passage times at individual levels~\cite{Irle,FP}. Sacerdote and Smith~\cite{SS} give conditions for ordering first passage times of diffusions through prescribed boundaries. To compare successive crossings we order passage time jointly with consumption, even when the initial resources differ. This permits a single coupling across levels. Only one of the two systems has to be Markov, as in Hajek's comparison of mean rewards~\cite{Hajek}. The other may have coefficients that depend on its whole past, so the comparison identifies an optimal system among all such competitors. For the epidemic we obtain a sharp criterion for pairwise contacts to dominate gatherings in the usual stochastic order on paths of the running maximum. We also obtain sharp bounds over all dependence rules, in the spirit of Miller's comparisons for network epidemics~\cite{Miller}. Both hold for mechanisms that adapt to the course of the epidemic, for example through behavior or interventions.

Our second contribution uses the same clock to control the whole path and gives a joint limit for peak prevalence, final size and extinction time. Barbour~\cite{Barbour} observed asymptotic independence of duration and final size in the standard closed epidemic. In our setting the same Brownian motion drives all three quantities, and fluctuations late in the decline contribute to both final size and extinction. To separate these effects, we switch to a clock adapted to extinction and derive an estimate conditional on the trajectory up to an arbitrary fixed time. We show that the normalized extinction time converges to a Gumbel random variable independent of the limiting Gaussian fluctuations of peak and final size. Viewing extinction as the absorption of a critical Feller diffusion run in a random clock, we then show that this independence sets in only at rate $\sigma\log(1/\sigma)$. Two effects of this order compete, the depletion of susceptibles and the transmission noise that late prevalence shares with final size, and simulations confirm the resulting expansion at realistic population sizes. We express the limiting covariance of peak and final size in terms of the fluctuations accumulated up to the deterministic peak. Finally, we prove the joint limit for the Markov chain with random removals. There a branching process governs the last phase and determines the constant in the Gumbel law, which a diffusion with the same mean and variance does not reproduce.

Our third contribution combines both uses of the clock in a simultaneous comparison of all three outcomes with those of a pairwise epidemic matched for transmission at low prevalence. Using the clock at a fixed noise level, and complementing the limiting comparison of Ball and Neal~\cite{BallNeal}, we prove that allowing larger gatherings strictly reduces expected final size at every positive noise level. More generally, pairwise contacts maximize expected final size among all adaptive mechanisms with the same transmission rate at low prevalence. In the diffusion, susceptibles can be exhausted before prevalence reaches zero and the mean extinction time is infinite, so we compare quantiles instead. We show that when the pairwise epidemic initially grows, larger gatherings reduce both expected peak prevalence and expected final size yet delay each fixed extinction quantile for sufficiently small noise. In the Markov chain the mean extinction time is finite, and in large populations larger gatherings increase it as well.

The rest of the paper is organized as follows. Section~\secref{sec:model} introduces the diffusion, in which the combined proportion of susceptible and infectious individuals acts as a decreasing resource. Section~\secref{sec:comparison} characterizes when the times and resource used at successive crossings of such diffusions are ordered under all deadlines and resource allowances. Section~\secref{sec:dependence} applies this criterion to epidemic peaks and shows that the ranking can reverse with the deadline. Since peaks alone do not rank the mechanisms, Section~\secref{sec:final} shows that gatherings strictly lower mean final size and derives a uniform tracking estimate. Section~\secref{sec:duration} uses this estimate to obtain a conditional Gumbel limit for extinction, and Section~\secref{sec:joint} combines the two into a joint limit for all three outcomes, determines how fast extinction decouples from final size and transfers the joint limit to the Markov chain. Section~\secref{sec:numbers} checks these conclusions at fixed noise levels, and Section~\secref{sec:conclusions} concludes. Sections~\secref{app:comparison}--\secref{app:deviations} contain the remaining proofs, among them those for the Markov chain, the certified numerical bounds and details of the simulations.

\section{An SIR diffusion with gatherings}\label{sec:model}

Two mechanisms can give every attendee of a gathering the same infection risk and still differ in how often attendees are infected together. In this section we make this distinction precise and construct a diffusion whose drift is determined by gathering sizes and individual risks, while its variance also reflects joint infections. This allows us to vary dependence and gathering size separately.

\subsection{Infections at a gathering}

We first describe a single gathering, conditionally on its numbers of infectious and susceptible attendees. The former determines each attendee's risk and the latter limits how many infections can occur together.

We denote the proportions of susceptible, infectious and removed individuals by $S$, $I$ and $R$, respectively. At a state $(s,i,1-s-i)$ of the closed population simplex, where $s,i\geq0$ and $s+i\leq1$, let $C$ be the size of a gathering. Its distribution is
\[
  \PP(C=c)=w_c,\qquad c=2,\ldots,K,\qquad \sum_{c=2}^K w_c=1,
\]
where $K\geq2$ is a fixed integer and $w_c\geq0$. Given $C=c$, the numbers $C_S$ and $C_I$ of susceptible and infectious attendees satisfy
\[
  (C_S,C_I,c-C_S-C_I)\sim\operatorname{Multinomial}(c;s,i,1-s-i).
\]
The conditional distribution of the size, composition and infection outcomes of a gathering depends on previous gatherings only through the current population proportions.

Condition on $(C,C_S,C_I)=(c,m,j)$. A susceptible attendee becomes infected with probability
\[
                    q_j=1-(1-p)^j,\qquad 0<p<1.
\]
Here $p$ is the infection probability with one infectious attendee. We refer to $q_j$ as the individual risk.

The individual risk does not determine how often several attendees are infected together. By \emph{dependence} we mean the relation between the infection outcomes of susceptible attendees at the same gathering, as described by the joint law of their infection indicators given $(c,m,j)$. We assume that this law is exchangeable (invariant under relabeling) with common mean $q_j$, and we fix it independently of the population proportions. A choice of such a law for every composition is called a \emph{dependence rule}. We write $Z$ for the number of infections at the gathering, with $Z=0$ if $C_S=0$.

For example, let two susceptibles meet one infective, so that each is infected with probability $p$. Both are infected with probability $p^2$ if the outcomes are independent, and with probability $p$ if a shared exposure infects either both or neither. If $p\leq1/2$, the outcomes may also exclude each other, and this probability is then zero. The expected count is $2p$ in all three cases, whereas its second moment is $2p+2p^2$, $4p$ and $2p$, respectively. Knowing the individual risks therefore leaves the dependence undetermined. To identify it, one would also need to know how often attendees of the same gathering are infected together. For this reason, in Section~\secref{sec:dependence} we find the two extremal dependence rules for given risks and determine when they bound the epidemic peak under every other rule.

The first two moments of $Z$ determine the transmission coefficients. Write $\PP$ and $\E$ for probability and expectation, with $\E_{s,i}$ averaging over one gathering at the current state. For a gathering intensity parameter $\lambda>0$, set
\begin{equation}\label{eq:moments}
       F(s,i)=\lambda\E_{s,i}[Z],\qquad
       H(s,i)=\lambda\E_{s,i}[Z^2].
\end{equation}
To compute $F$, consider one attendee of a gathering of size $c$, who is susceptible with probability $s$. The number $j$ of infectious individuals among the other $c-1$ attendees is binomial with parameters $c-1$ and $i$, so the average of the individual risk $q_j=1-(1-p)^j$ is $1-(1-pi)^{c-1}$. Summing over the $c$ attendees and averaging over $C$ gives
\begin{equation}\label{eq:F}
 F(s,i)=\lambda s\E\bigl[C\{1-(1-pi)^{C-1}\}\bigr],\qquad
 \beta=\lambda p\E[C(C-1)] .
\end{equation}
Here $\beta$ determines both the bound $F(s,i)\leq\beta si$ and the slope $\partial_i F(s,0)=\beta s$ used to match the pairwise model.
To isolate joint infections in $H$, use $Z^2=Z+Z(Z-1)$. Let $q^{(2)}_{cmj}$ be the probability, given $(c,m,j)$, that two specified susceptible attendees are both infected. Then
\begin{equation}\label{eq:H}
 H(s,i)=F(s,i)+\lambda\E_{s,i}\bigl[C_S(C_S-1)\,q^{(2)}_{C,C_S,C_I}\bigr].
\end{equation}
We set $q^{(2)}_{cmj}=0$ for $m<2$. Thus $H-F$ is the intensity times the expected number of ordered pairs of infections in a gathering.

\subsection{Population dynamics}

Following the instantaneous moment approach \cite{Allen}, we use \eqref{eq:moments} to describe frequent small gatherings. Each infection transfers mass from $S$ to $I$, so the same standard Brownian motion $W$ enters with opposite signs. We take
\begin{equation}\label{eq:SIR}
\begin{aligned}
 \dd S_t&=-F(S_t,I_t)\dif t-\sigma\sqrt{H(S_t,I_t)}\dif W_t,\\
 \dd I_t&=\{F(S_t,I_t)-\gamma I_t\}\dif t
                    +\sigma\sqrt{H(S_t,I_t)}\dif W_t,\\
 \dd R_t&=\gamma I_t\dif t,
\end{aligned}
\end{equation}
where $\gamma>0$ is the removal rate and $\sigma>0$ sets the noise level. We use the usual augmentation $(\mathcal F_t)_{t\geq0}$ of the natural filtration of $W$ and a deterministic initial state $(S_0,I_0,R_0)=(s_0,i_0,1-s_0-i_0)$. To motivate $\sigma=n^{-1/2}$ for $n$ individuals, freeze the state at $(s,i)$ over an interval of length $\Delta t>0$. Let $Z_1,Z_2,\ldots$ be independent copies of $Z$ at this state and let the number $\Pi$ of gatherings be independent of them, with mean and variance $n\lambda\Delta t$. Then
\[
 \operatorname{Var}\left[\frac1n\sum_{k=1}^{\Pi} Z_k\right]
 =\frac{\lambda\Delta t}{n}\{\operatorname{Var}[Z]+(\E[Z])^2\}
 =\frac{H(s,i)\Delta t}{n}.
\]
This explains the raw second moment in \eqref{eq:SIR}, where we allow any $\sigma>0$.

Under conditional independence with common $p$, $H$ agrees with the transmission term of Ball and Neal \cite[Eqns.~(3.6)--(3.8)]{BallNeal}. Their variance rate for prevalence also includes $\gamma i$ from random removals. Here $\dd\langle I\rangle_t=\sigma^2 H(S_t,I_t)\dif t$, where brackets denote quadratic variation. In both models we compare, removals accrue at rate $\gamma I_t$. Transmission noise cancels in $S+I$, so this sum can only decrease.

Equation \eqref{eq:SIR} thus keeps the transmission part of the noise and treats removals as a deterministic outflow. Two considerations support this choice. First, pairs, gatherings and all dependence rules remove infectives at the same rate $\gamma I_t$, so keeping removals deterministic isolates the feature that differs between the models, namely transmission. Second, in a finite population each infection moves an individual from $S$ to $I$ and each removal takes one out of $I$, so $S+I$ never increases. Equation \eqref{eq:SIR} preserves this property exactly, whereas a diffusion with independent removal noise does not, and the exact comparisons in Sections~\secref{sec:comparison}--\secref{sec:final} rely on it.

\pagebreak[3] The noise vanishes at both $I=0$ and $S=0$, where $\sqrt H$ need not be Lipschitz, and the two boundaries play different roles. At $I=0$ the epidemic is extinct, whereas at $S=0$ prevalence can only decline. In the next proposition, we prove that \eqref{eq:SIR} has a unique strong solution in the simplex and describe its behavior on each boundary.

\begin{proposition}\label{prop:exist}
For every initial state in the closed population simplex, \eqref{eq:SIR} has a unique strong solution in that simplex. If $I$ reaches zero, the state stays fixed. If $S$ reaches zero while $I$ is positive, $S$ stays zero and $I$ decays exponentially at rate $\gamma$.
\end{proposition}
\begin{proof}
The conditional laws are fixed on a finite set of compositions. Hence $F$ and $H$ are polynomials in $s$ and $i$. On the simplex,
\[
           0\leq F\leq H\leq KF,\qquad F\leq\beta si,
\]
and $F>0$ for $si>0$. Local Lipschitz continuity holds around each such point, including $s+i=1$. Until an axis is reached, $S+I+R=1$ and $R$ increases. Boundedness of both integrands gives continuous limits at any finite exit, and local existence extends the solution whenever $SI>0$. The stated continuations solve \eqref{eq:SIR}. For uniqueness, the drift inequalities
\[
 -F\leq0,\qquad e^{-\beta t}\{F-(\beta+\gamma)I\}\leq0
\]
make $S$ and $e^{-\beta t}I$ nonnegative supermartingales. Let $X$ denote either process and let $\xi=\inf\{t\geq0:X_t=0\}$. For each fixed $t\geq0$, the optional sampling theorem applied at $\xi\wedge t$ and $t$ gives
\[
 0\leq \E[X_t\mid\mathcal F_{\xi\wedge t}]
 \leq X_{\xi\wedge t}=0
 \qquad\text{on }\{\xi\leq t\}.
\]
Thus $X_t=0$ almost surely on $\{\xi\leq t\}$. Applying this argument at all nonnegative rational times and using continuity shows that $X$ remains at zero after its first hit.
\end{proof}

Proposition~\ref{prop:exist} affects peaks and extinction differently. Prevalence cannot rise after either boundary is reached, so for the peak comparison in Section~\secref{sec:comparison} we can stop at either one. For extinction the distinction matters. If $S$ reaches zero first, $I$ stays positive at every finite time and the epidemic never becomes extinct. Section~\secref{sec:duration} shows that this event has positive but exponentially small probability.

\subsection{Matching gatherings and pairs}

To compare gatherings with pairwise contacts, we match the growth rate of prevalence near $i=0$ at each fixed $s$, that is, the slope $\partial_iF(s,0)=\beta s$. The two models then have the same initial growth rate and the same invasion threshold $\beta s>\gamma$. Matching at positive prevalence would instead give them different growth rates near $i=0$, so differences in their outcomes would partly reflect faster early growth rather than how infections are grouped. 

At a common $\beta$, larger gatherings take place less often, so the two models distribute comparable contacts over different numbers of events. The comparison therefore does not describe a policy that permits larger gatherings at an unchanged frequency. By \eqref{eq:F}, such a policy would raise $\beta$ and with it the early growth of the epidemic. A pair can generate at most one infection, so its first two count moments coincide. We set
\begin{equation}\label{eq:pair}
              F_{\rm P}(s,i)=H_{\rm P}(s,i)=\beta si .
\end{equation}
This is the case $C=2$ with intensity $\beta/(2p)$. We use subscripts P for pairs and G for gatherings, keeping $\beta$, $\gamma$, $\sigma$ and the initial state fixed. We call G nontrivial if $\PP(C\geq3)>0$. Then $F_{\rm G}<F_{\rm P}$ for $si>0$, since $1-(1-pi)^{C-1}\leq(C-1)pi$ in \eqref{eq:F} with strict inequality for $C\geq3$, even though the slopes at $i=0$ agree. The difference arises because several infectives may expose the same susceptible, who can be infected only once.

During an epidemic, gatherings may also change in response to its course, through behavior or interventions. We therefore allow \emph{adaptive mechanisms}, in which the intensity $\lambda_t$, the law of $C$, the infection probability $p_t$ and the conditional infection laws at time $t$ may depend on the whole past. Formally, on some filtered probability space the process solves \eqref{eq:SIR} in the simplex, with $F$ and $H$ replaced by the progressively measurable rates $F_t=\lambda_t\E_t[Z]$ and $H_t=\lambda_t\E_t[Z^2]$, where $\E_t$ averages over one gathering under the mechanism in force at time $t$ and the state $(S_t,I_t)$. We keep $C\leq K$ and bound the transmission rate at low prevalence by that of pairs, $\lambda_tp_t\E_t[C(C-1)]\leq\beta$. As in \eqref{eq:F} and \eqref{eq:H}, then
\begin{equation}\label{eq:adaptive}
 0\leq F_t\leq\beta S_tI_t,\qquad F_t\leq H_t\leq KF_t ,
\end{equation}
and both axes remain absorbing as in Proposition~\ref{prop:exist}. By that proposition, applied successively, such processes exist for every rule that switches between finitely many mechanisms at an increasing sequence of stopping times tending to infinity.

\subsection{Three observations of the same path}

Peak prevalence, final size and extinction time describe different aspects of severity, since the same final size may result from a brief, high peak or from a prolonged outbreak. We therefore define all three on the same path. Fix $s_0,i_0>0$ with $z_0=s_0+i_0\leq z_*\leq1$, where $z_*$ bounds the initial proportion still susceptible or infectious. For a finite deadline $T>0$, the peak $M_T=\sup_{0\leq t\leq T}I_t$ has tail probability
\begin{equation}\label{eq:peak}
 P(T,h)=\PP\left(\max_{0\leq t\leq T} I_t\geq h\right),
                  \qquad i_0<h<s_0+i_0 .
\end{equation}
Set $M_\infty=\sup_{t\geq0} I_t$. Since Brownian fluctuations can increase $S$, we measure total burden by cumulative removals $Y_t=R_t-R_0$. The possibility of an infinite extinction time motivates the use of quantiles. Define final size, extinction time and its $q$-quantile by
\[
\begin{gathered}
 Y_\infty=\lim_{t\to\infty}Y_t,\qquad
 \tau=\inf\{t\geq0:I_t=0\},\\
 Q(q)=\inf\{t:\PP(\tau\leq t)\geq q\},\quad 0<q<1,
\end{gathered}
\]
with $\inf\varnothing=\infty$. Writing $S_\infty=\lim_{t\to\infty}S_t$, we show in \eqref{eq:sizeidentity} that $Y_\infty=z_0-S_\infty$.

To see how past removals constrain future peaks, we add the first two equations in \eqref{eq:SIR} and integrate over $[0,t]$, obtaining
\begin{equation}\label{eq:resource}
          A_t=S_t+I_t=A_0-\gamma\int_0^t I_v\dif v.
\end{equation}
We call $A_t$ a decreasing resource because it can only decline and bounds all subsequent values of $I$. Once $A_t<h$, prevalence can no longer reach $h$. While $I_t>0$, cumulative removals $Y_t$ increase strictly. In Section~\secref{app:clock} we use this property to compare paths when they have consumed the same amount of resource.

The model therefore separates two features of transmission at a gathering. The incidence $F$ depends only on the gathering-size distribution and the individual infection probabilities, whereas dependence between infections at the same gathering enters only through $H-F$. Both coefficients act on a single path, along which $S+I$ can only decrease. The remaining sections compare peak prevalence, final size and extinction time on this path, both when gatherings replace pairs and when only the dependence changes.

\section{Comparison under time and resource limits}\label{sec:comparison}

Suppose that prevalence first reaches $h$ at time $t$. By \eqref{eq:resource}, cumulative removals are then
\[
 Y_t=A_0-A_t=\gamma\int_0^t I_v\dif v.
\]
Two paths that reach $h$ at the same time may have accumulated different removals. A deadline $T$ and a removal allowance $U$ thus impose distinct conditions, $t\leq T$ and $A_t\geq A_0-U$, and a comparison of peaks under both limits must account for the resource as well as for time.

To compare successive crossings we must retain both quantities at the first hit. We do this for a class of diffusions in which the position affects the rate of resource use and the remaining resource affects both drift and variance. Our aim is to find local conditions that order the entire running maximum.

\subsection{The time and resource used at one crossing}

Let $X$ denote position and $A$ the remaining resource. In the epidemic $X=I$ and $A=S+I$, and every model consumes the resource at rate $\gamma X$. To see which conclusions depend on this common rate, we allow the rates to differ. For $j=1,2$ consider the system
\begin{equation}\label{eq:gen}
 \dd X_t=b_j(A_t,X_t)\dif t+\sqrt{a_j(A_t,X_t)}\dif W_t,\qquad
 \dd A_t=-k_j(A_t,X_t)\dif t .
\end{equation}
Here $W$ is standard Brownian motion and $(A_0,X_0)=(z,x)$. We work on $\Dt=\{(z,x):0<x<z\leq z_*\}$ with $0<z_*<\infty$.
The drift $b_j$, variance rate $a_j$ and consumption rate $k_j$ are bounded and locally $C^\infty$ on $\Dt$, with smooth extensions across $z=z_*$ away from the other edges. Both $a_j$ and $k_j$ are strictly positive in $\Dt$ but may approach zero at its boundary. At $X=0$ or $X=A$ we freeze both coordinates at their exit values, which exist by boundedness at any finite exit. Proposition~\ref{prop:exist} justifies this convention for epidemic peaks. Local pathwise uniqueness up to exit and absorption thereafter give a strong Markov process. We will use this property to restart at a crossing.

Write $\PP_j$ and $\E^{(j)}_{z,x}$ for probability and expectation in system $j$ started at $(z,x)$, omitting $j$ for a single law. Let $\tau_y=\inf\{t\geq0:X_t=y\}$ with $\inf\varnothing=\infty$. We use $\ind_E$ for the indicator of $E$, $u^+=\max(u,0)$ and $u\wedge v=\min(u,v)$.

We first require a hit of $h$ before a lower level $\ell$, for two reasons. By bringing both levels close to $x$ we can test the coefficients at the starting state, whereas without a lower level a path may fall far below $x$ before it reaches $h$. The lower level also keeps the path away from $X=0$, where the coefficients may vanish. We remove it in Theorem~\ref{th:records} by letting $\ell\downarrow0$, since a path that reaches $h$ has a positive minimum up to that time. For $0<\ell<x<h<z$ and $T,U>0$, set
\begin{equation}\label{eq:V}
 V_j(T,U;z,x,\ell,h)
 =\PP_j\{\tau_h\leq T,\ \tau_h<\tau_\ell,\ z-A_{\tau_h}\leq U\}.
\end{equation}
We write $U=\infty$ when the resource constraint is omitted and $T=\infty$ when we allow any finite hitting time.

To continue from $h$ to a higher level we need to know both when the process arrives and how much it has used. We therefore record
\[
 \mathbf Z_j^\ell(h)=
 \begin{cases}
  (\tau_h,z-A_{\tau_h}),&\tau_h<\tau_\ell,\\
  (\infty,\infty),&\text{otherwise}.
 \end{cases}
\]
A failed crossing is worse in both coordinates than any successful one. We write $\mathbf Z_2\leq_{\rm st}\mathbf Z_1$ if
$\E[f(\mathbf Z_2)]\leq\E[f(\mathbf Z_1)]$ for every bounded Borel function $f$ nondecreasing in each coordinate on $[0,\infty]^2$. Equivalently, the vectors admit a coupling with $\mathbf Z_2\leq\mathbf Z_1$ coordinatewise almost surely~\cite{Strassen,KKO}. This order compares, for instance, the probabilities of meeting a single bound on a positive weighted sum of time and resource use. In general, comparing the probabilities of rectangles in \eqref{eq:V} alone does not give this conclusion.

There are three local quantities to compare. The variance rate $a_j$ measures variability per unit time. Since the resource decreases at rate $k_j$, the ratio $D_j=a_j/k_j$ measures variability per unit consumed. The ratio $r_j=b_j/a_j$ measures the tendency to exit a narrow interval through its upper endpoint. Theorem~\ref{th:comparison} shows that ordering all three quantities is exactly what is needed to pass from the rectangle tests over all starts and bands to the usual stochastic order.

\begin{theorem}[Time and resource at an upper exit]\label{th:comparison}
Suppose that, for one system $m\in\{1,2\}$, the functions
\[
  x\longmapsto k_m(z,x),\qquad
  z\longmapsto a_m(z,x),\qquad
  z\longmapsto r_m(z,x)
\]
are nondecreasing in the displayed argument at each fixed value of the other argument. The following statements are equivalent.
\begin{enumerate}
\item[(i)] For every admissible start, interval and pair of finite positive limits,
\begin{equation}\label{eq:order}
       V_2(T,U;z,x,\ell,h)\geq V_1(T,U;z,x,\ell,h).
\end{equation}
\item[(ii)] For every admissible start and interval,
$\mathbf Z_2^\ell(h)\leq_{\rm st}\mathbf Z_1^\ell(h)$.
\item[(iii)] Throughout $\Dt$,
\begin{equation}\label{eq:cond}
         a_2\geq a_1,\qquad D_2\geq D_1,\qquad r_2\geq r_1 .
\end{equation}
\end{enumerate}
The implication \textup{(i)}$\Rightarrow$\textup{(iii)} needs no monotonicity.
Moreover, under \textup{(iii)}, \textup{(ii)} continues to hold if system $j$ starts at $(z-u_j,x)$ with $0\leq u_2\leq u_1<z-x$, provided that both costs are still measured from $z$.
\end{theorem}

The last assertion of Theorem~\ref{th:comparison} is essential at the next crossing. A process that has already spent $u_j$ starts the next stage with $z-u_j$ left. Its total cost at the next hit is $z-A_{\tau_h}$, including the amount previously spent. The proof in Section~\secref{app:comparison} compares exactly these costs.

\subsection{Outline of the proof}\label{sec:outline}

For necessity, take the band $(x-\eps,x+\eps)$. A deadline of order $\eps^2$ tests $a_j$ and an allowance of the same order tests $D_j$. With neither limit binding, the upper exit probability is $1/2+\eps r_j/2+o(\eps)$ (Proposition~\ref{lem:local}). Thus each coefficient inequality is necessary. For example, if $a_2>a_1$ but $r_2<r_1$ at the start, system~2 is more likely to exit upward by $t\eps^2$ and less likely by a fixed $T>0$ for small $\eps$, with no resource limit.

For sufficiency we reward an earlier hit and a larger remaining resource. To allow the value of time to depend on how much resource remains, we count arrivals of an independent Poisson process of rate $\alpha$. Starting with $n$ stages, each arrival removes one stage. A hit with $d$ stages left pays $g_d(A_{\tau_h})$, where $g_0=0$ and the rewards are nonnegative and nondecreasing in both arguments. All other outcomes pay zero. The expected rewards solve
\[
 \mathcal L v_n=\alpha(v_n-v_{n-1}),\qquad v_0=0,\qquad
 \mathcal L=b\,\partial_x+\tfrac12a\,\partial_{xx}-k\,\partial_z .
\]
After division by $k$, the remaining resource plays the role of time. The stage count retains information about calendar time without adding a continuous variable.

In the reference system $m$, more stages increase the reward. A higher start also helps, since under a common Brownian motion in resource time the higher path reaches the target using no more resource or calendar time when the lower path succeeds. This uses monotonicity of $k_m$ in $x$ (Lemma~\ref{lem:equation}). Monotonicity of $a_m$ and $r_m$ in $z$ then gives $(v_{m,n})_z\geq0$ by the parabolic minimum principle (Lemma~\ref{lem:monotone}).

Put $v=v_{m,n}$, $\bar v=v_{m,n-1}$ and $j=3-m$. Eliminating $v_{xx}$ from the two generators gives
\[
 \mathcal L_jv-\alpha(v-\bar v)
 =a_j(r_j-r_m)v_x+k_j\Bigl(\frac{D_j}{D_m}-1\Bigr)v_z
 +\alpha\Bigl(\frac{a_j}{a_m}-1\Bigr)(v-\bar v) .
\]
Since $v_x$, $v_z$ and $v-\bar v$ are nonnegative, \eqref{eq:cond} fixes the sign of this expression for either choice of $m$. The expected reward of the reference system is thus a supermartingale or a submartingale along the paths of system $j$, which gives $v_{2,n}\geq v_{1,n}$ at equal starts. Increasing the initial resource in the reference system also gives the comparison at unequal starts. Finally, the arrival count divided by its rate approximates elapsed time. By varying $g_d$ with the stage we recover every continuous reward decreasing in time and increasing in remaining resource (Section~\secref{app:equivalence}). This proves the joint order, which implies \eqref{eq:order}. The last display uses the coefficients of system $j$ only at the current state of its path, so they may depend on the past. We exploit this next.

\subsection{Successive crossings and running maxima}\label{sec:records}

A separate coupling for each level need not preserve the order at two levels on the same path. We now show that the unequal starts in Theorem~\ref{th:comparison} allow us to compare successive crossings in a single coupling. We also use that the proof needs the Markov property only for the reference system. The other process can then be controlled, with coefficients that depend on its whole past. As in Hajek's comparison of mean rewards~\cite{Hajek}, the order then becomes an optimality property of the reference system.

Let $m$ be a system that satisfies the monotonicity of Theorem~\ref{th:comparison}, with coefficients $a_m,k_m$ and ratios $D_m,r_m$. A \emph{competitor} is a process on a filtered probability space with
\[
 \dd X'_t=b'_t\dif t+\sqrt{a'_t}\dif W'_t,\qquad \dd A'_t=-k'_t\dif t ,
\]
where $W'$ is a Brownian motion and $b'_t$, $a'_t\geq0$ and $k'_t\geq0$ are bounded and progressively measurable. It is frozen on leaving $\Dt$, like the systems \eqref{eq:gen}. We call it \emph{dominated} by system $m$ if, almost surely for almost every $t$ before exit,
\begin{equation}\label{eq:adapted}
 a'_t\leq a_m,\qquad a'_t\leq D_mk'_t,\qquad b'_t\leq r_ma'_t ,
\end{equation}
with $a_m$, $D_m$ and $r_m$ evaluated at $(A'_t,X'_t)$, and we say that it \emph{dominates} system $m$ if the three reverse inequalities hold. Under \eqref{eq:cond}, system~1 is dominated by system~2.

For $0\leq\ell<x$, using the same definition of $\mathbf Z_j^\ell(h)$ at $\ell=0$, let
\[
  M_j^\ell(T,U)=\max\{X_t:0\leq t\leq T\wedge\tau_\ell,\ z-A_t\leq U\}
\]
in system $j$. We include $U=\infty$ and write $M_{T,j}=M_j^0(T,\infty)$ for the ordinary running maximum. A prime denotes the same quantities for a competitor. Theorem~\ref{th:records} orders these maxima simultaneously, so that one can compare events involving several observation dates.

\begin{theorem}[Successive crossings]\label{th:records}
Let system $m$ satisfy the monotonicity of Theorem~\ref{th:comparison}, and let a competitor with the same start $(z,x)$ be dominated by it. For each fixed $0\leq\ell<x$ there is a coupling of the two processes such that, almost surely,
\[
 \begin{aligned}
 \mathbf Z_m^\ell(h)&\leq\mathbf Z'^{\,\ell}(h)
                       &&\text{for all }x<h<z,\\
 M'^{\,\ell}(T,U)&\leq M_m^\ell(T,U)
                       &&\text{for all }0\leq T<\infty,\ 0\leq U\leq\infty .
 \end{aligned}
\]
In particular, $(M'_T)_{T\geq0}\leq_{\rm st}(M_{T,m})_{T\geq0}$ in the pointwise order on continuous paths. If the competitor dominates system $m$, all these inequalities reverse. Conversely, if the constrained maxima of two systems \eqref{eq:gen} satisfy $M_1^\ell\leq_{\rm st}M_2^\ell$ for every start and every positive lower barrier, then \eqref{eq:cond} holds.
\end{theorem}
\begin{proof}
We treat a dominated competitor, the other case being symmetric. First fix $\ell>0$ and levels $x=x_0<x_1<\cdots<x_d<z$. At $x_i$ let $\mathbf P_i$ and $\mathbf P'_i$ be the pairs of elapsed time and total consumption for system $m$ and for the competitor, with $\mathbf P_0=\mathbf P'_0=(0,0)$. The failed state $(\infty,\infty)$ is absorbing. By the strong Markov property, $(\mathbf P_i)$ is a Markov chain. From $(t,u)$ its next value is
\[
             (t+\tau_{x_{i+1}},\,z-A_{\tau_{x_{i+1}}})
\]
on success, computed from $(z-u,x_i)$ with the same lower barrier. Write $\mathcal K_i$ for this transition kernel. Section~\secref{app:equivalence} gives two facts. If $\mathbf p\leq\mathbf q$ coordinatewise, then $\mathcal K_i(\mathbf p,\cdot)\leq_{\rm st}\mathcal K_i(\mathbf q,\cdot)$, since system $m$ started with more resource has the smaller times and total costs. Moreover, the conditional law of $\mathbf P'_{i+1}$ given the past of the competitor up to its hit of $x_i$ is at least $\mathcal K_i(\mathbf P'_i,\cdot)$ in the same order. Here the past may influence the later coefficients in any way.

To combine the levels, let $f$ be a bounded increasing Borel function of the $d$ pairs. Put $f_d=f$ and
\[
  f_i(\mathbf p_1,\ldots,\mathbf p_i)=\int f_{i+1}(\mathbf p_1,\ldots,\mathbf p_i,\mathbf y)\,\mathcal K_i(\mathbf p_i,\dif\mathbf y),\qquad 0\leq i<d .
\]
By the first fact and the conditional comparison argument of Kamae, Krengel and O'Brien~\cite{KKO} and Leskel\"a~\cite{Leskela}, each $f_i$ is increasing. By the second fact, $\E[f_{i+1}(\mathbf P'_1,\ldots,\mathbf P'_{i+1})]\geq\E[f_i(\mathbf P'_1,\ldots,\mathbf P'_i)]$. Hence $\E[f(\mathbf P'_1,\ldots,\mathbf P'_d)]\geq f_0=\E[f(\mathbf P_1,\ldots,\mathbf P_d)]$. The kernels are Borel since the stopped solutions form a Markov family and first hits of closed levels on continuous paths are measurable. For $\ell=0$ take $\ell\downarrow0$ in the finite list. Every successful path has a positive minimum up to each finite upper hit, and a failure at zero remains a failure for every positive barrier. Thus every pair in the list eventually agrees with its value for $\ell=0$, and bounded convergence gives the order.

Now enumerate a countable dense subset of $(x,z)$. Each finite sublist can be sorted by level, so the order holds for all finite projections. On the compact product $([0,\infty]^2)^{\mathbb N}$, every continuous increasing function is uniformly approximated by fixing the tail coordinates at $(0,0)$. Strassen's theorem~\cite{Strassen,KKO} therefore couples the two sequences in order. Sampling each path conditionally on its sequence lifts the coupling to the original path laws. Such regular conditional laws exist since continuous path space with uniform convergence on compact time intervals is Polish.

On the event of simultaneous order on the dense set, suppose the competitor hits $h$ before $\ell$. Take levels from the set increasing to $h$. In system~$m$ their hitting times increase to a limit bounded by the competitor's hitting time of $h$. Continuity gives a hit of $h$ at that limit, strictly before $\ell$ since $\ell\ne h$. The resources converge at these times as well. This gives both inequalities for the pair at every $h$, including a hit with $X=A=h$. Finally, a constrained maximum is at least $h$ exactly when the corresponding pair at $h$ is at most $(T,U)$, for finite $T$. This proves the assertion about maxima and, by \eqref{eq:order} and Theorem~\ref{th:comparison}, the converse.
\end{proof}

Theorem~\ref{th:records} makes the dominating system optimal. No competitor that respects \eqref{eq:adapted} can raise the expectation of a bounded increasing functional of the running maximum above its value for system $m$, even if it observes its own past. The coupling can depend on the start and the lower barrier. It orders records without requiring the positions themselves to be ordered or the two systems to use a common Brownian motion. For example, it compares the probability of exceeding a first level by one date and a higher level by a later date. Separate comparisons at the two dates would leave this probability undetermined.

The epidemic models all consume resource at rate $\gamma x$. In Corollary~\ref{cor:common} we show why this common rate eliminates a coefficient test even if we wish to retain the full comparison of successive crossings.
\begin{corollary}[A common consumption rate]\label{cor:common}
Under the monotonicity of Theorem~\ref{th:comparison}, let $k_1=k_2$. The order in \eqref{eq:order} with $U=\infty$ for all starts, intervals and deadlines is equivalent to $a_2\geq a_1$ and $r_2\geq r_1$ on $\Dt$. These inequalities imply all the comparisons of Theorem~\ref{th:records}. Likewise, for a competitor with $k'_t=k_m$ the middle inequality in \eqref{eq:adapted} follows from the first.
\end{corollary}
\begin{proof}
The calendar-time limits in Proposition~\ref{lem:local} give necessity. For sufficiency, $a_2\geq a_1$ also gives $D_2\geq D_1$.
\end{proof}

Corollary~\ref{cor:common} uses a lower barrier for necessity. An ordinary peak counts paths that cross the lower barrier and recover. In Section~\secref{sec:dependence} we obtain a converse for ordinary epidemic peaks by exploiting the particular form of the pairwise coefficients.

In summary, Theorem~\ref{th:comparison} reduces the comparison of upper exits under all deadlines and resource allowances to three pointwise inequalities, on the variance rate, the variance per unit of resource and the drift per unit variance. The inequalities are always necessary. Sufficiency requires monotonicity in one of the two systems. Monotonicity of $k$ in $x$ orders the rewards in Section~\secref{sec:outline} by initial position, and monotonicity of $a$ and $r$ in $z$ orders them by initial resource. 

The second requirement cannot be dropped, even for a common constant consumption rate, because extra variance can then send paths below a band before a later drift carries them up (Proposition~\ref{prop:counter}). Because the order holds jointly for time and resource and survives unequal starts, Theorem~\ref{th:records} extends it to all successive crossings in a single coupling, also when only one of the two processes is Markov. For the epidemic, where all models consume the resource at the same rate, Corollary~\ref{cor:common} reduces the test to the variance rate and the drift per unit variance.

\section{Peak prevalence and the choice of deadline}\label{sec:dependence}

For the epidemic we have $a=\sigma^2H$, $b=F-\gamma i$ and $k=\gamma i$. We first use Corollary~\ref{cor:common} to bound the running maximum when gathering sizes and individual risks are known but the dependence rule is not. The bounds remain valid if this rule changes with the course of the epidemic. We then compare gatherings with pairs. The distinction matters because a change in dependence affects only $H$, whereas replacing gatherings by pairs also changes $F$. We write $P_j(T,h)$ for the peak probability in \eqref{eq:peak} under rule $j$.

\subsection{Extremal dependence at a fixed gathering-size distribution}

Fixing the individual infection probabilities fixes the mean count $mq_j$ at each composition but not its second moment, which determines $H$. In the next lemma, we find the smallest and largest second moments compatible with the marginals and construct infection rules that attain them.

\begin{lemma}\label{lem:extreme}
Given $(C,C_S,C_I)=(c,m,j)$, put $\mu=mq_j$ and $\theta=\mu-\lfloor \mu\rfloor$. Among the exchangeable infection laws with the specified marginals,
\begin{equation}\label{eq:extreme}
 \mu^2+\theta(1-\theta)
       \leq \E[Z^2\mid c,m,j]\leq m^2q_j .
\end{equation}
Both endpoints are attainable.
\end{lemma}
\begin{proof}
For $n=\lfloor \mu\rfloor$ use $(Z-n)(Z-n-1)\geq0$ and $Z^2\leq mZ$. For the lower endpoint take $Z=n+1$ with probability $\theta$ and $Z=n$ otherwise. Given $Z$, select a uniformly random subset of that size. For the upper endpoint give all susceptible attendees the same Bernoulli outcome with mean $q_j$. Both rules have the required marginals, with $Z=0$ when $m=0$.
\end{proof}

Averaging the bounds in Lemma~\ref{lem:extreme} over gathering compositions gives $H_-\leq H\leq H_+$ at every state, for every admissible rule with the given marginals. We denote the two extremal rules by $-$ and $+$. All these rules share the incidence $F$, so they differ only in $H$.

When $F\leq\gamma i$, prevalence tends to fall. Increasing $H$ then raises the variance rate and moves the nonpositive ratio $(F-\gamma i)/(\sigma^2H)$ toward zero. Both changes favor upper crossings. Since $F\leq\beta si$, this argument applies throughout the region if $\beta z_*\leq\gamma$. In Theorem~\ref{th:sharp} we show that the same two rules then bound the law of the whole running maximum and identify when the interval comparison can fail.

\begin{theorem}[Sharp bounds for a fixed size distribution]\label{th:sharp}
Fix $0<z_*\leq1$ and consider all positive starts with $s_0+i_0\leq z_*$. If $\beta z_*\leq\gamma$, then for each admissible conditional law,
\begin{equation}\label{eq:bounds}
 (M_{T,-})_{T\geq0}\leq_{\rm st}(M_T)_{T\geq0}
                       \leq_{\rm st}(M_{T,+})_{T\geq0}.
\end{equation}
For each fixed lower barrier the same rules bound the constrained maxima of Theorem~\ref{th:records} simultaneously in time and resource allowance. In particular $V_-\leq V\leq V_+$ and $P_-(T,h)\leq P(T,h)\leq P_+(T,h)$. The bounds \eqref{eq:bounds} also hold for every adaptive dependence rule, that is, for every adaptive mechanism with this intensity, size law and $p$, whatever conditional infection laws it chooses.

If $\PP(C\geq3)>0$, the condition $\beta z_*\leq\gamma$ is necessary for $V_-\leq V_+$ over all starts and bands, even with no resource limit.

\end{theorem}
\begin{proof}
In \eqref{eq:gen} put $z=s+i$, $x=i$ and
\[
 b(z,x)=F(z-x,x)-\gamma x,\qquad
 a(z,x)=\sigma^2 H(z-x,x),\qquad k(z,x)=\gamma x .
\]
Since $s\leq z_*$, \eqref{eq:F} implies $b\leq0$. At fixed $x$, $b$ increases with $z$. To verify the corresponding property for the two variance rates, condition first on $C=c$ and $C_I=j$. The distribution of $C_I$ at fixed $c,x$ is independent of $z$, while
\[
       C_S\mid c,j\ \sim\ \operatorname{Binomial}
                        \left(c-j,\frac{z-x}{1-x}\right).
\]
A common sequence of uniforms couples these counts in increasing order. Both endpoints in \eqref{eq:extreme} increase weakly in $m$, since the lower endpoint linearly interpolates consecutive squares at $mq_j$. Thus $\partial_z a_\pm\geq0$ and
\[
 \partial_z(b/a_\pm)=\frac{a_\pm b_z-b\,\partial_z a_\pm}{a_\pm^2}\geq0,\qquad
 b/a_-\leq b/a\leq b/a_+ .
\]
Apply Corollary~\ref{cor:common} with the lower rule as reference for the first comparison and the upper rule for the second. Theorem~\ref{th:records} gives \eqref{eq:bounds} and the constrained comparisons. For an adaptive rule, $a'_t=\sigma^2H_t$ satisfies $a_-\leq a'_t\leq a_+$ at the current state, while $b'_t=b$ and $k'_t=k$. As $b\leq0$, this gives $(b/a_+)a'_t\geq b\geq(b/a_-)a'_t$. By \eqref{eq:adapted}, the rule is thus dominated by the upper rule and dominates the lower one, and Theorem~\ref{th:records} applies again. To realize both bounds on one space, condition the two couplings on the path under the given rule and sample the extremal paths independently given that path. Stopping at $S=0$ leaves every running maximum unchanged since prevalence subsequently declines.

Conversely, if $\beta z_*>\gamma$, choose $s$ with $\gamma/\beta<s<z_*$. Then $b>0$ for all sufficiently small $i>0$ by \eqref{eq:F}. With positive probability at least two susceptible attendees and one infectious attendee meet. At such a composition $0<q_j<1$ and the endpoints in \eqref{eq:extreme} differ strictly. Thus $a_+>a_-$ but $b/a_+<b/a_-$. The local limits in Section~\secref{app:local} give opposite rankings at two deadlines for the same sufficiently narrow band.
\end{proof}

Since both rules in Lemma~\ref{lem:extreme} are admissible, the bounds in Theorem~\ref{th:sharp} are attained, including for events that involve several dates. In the language of stochastic control, when $\beta z_*\leq\gamma$ a shared outcome at every gathering maximizes the expectation of every bounded increasing functional of the running maximum over all adaptive dependence rules, and the lower rule minimizes it. Observing the epidemic gives no advantage in either direction. Corollary~\ref{cor:ordinary} below treats necessity without a lower barrier.

\subsection{Nonnegative dependence and uniform comparison with pairs}

We now move beyond the two extremal rules in two directions, first to a family with nonnegative dependence and then to the replacement of gatherings by pairs. The lower rule allows negative dependence among susceptible attendees. When infections arise from a shared exposure, positive dependence is more natural. We therefore consider a family that ranges from independence to a common outcome at fixed marginal risks.

At each gathering, independently of previous choices, we give all susceptible attendees a common Bernoulli outcome with probability $\rho\in[0,1]$ and independent outcomes otherwise. Each outcome has mean $q_j$. For $m\geq2$ and $0<q_j<1$ the conditional correlation is $\rho$, since for the probability that two specified susceptible attendees are both infected at the same gathering, we have
\begin{equation}\label{eq:rho}
    q^{(2)}_{cmj}=q_j^2+\rho q_j(1-q_j).
\end{equation}
For fixed $j$, the conditional second moment $mq_j+m(m-1)\{q_j^2+\rho q_j(1-q_j)\}$ is nondecreasing in both $m$ and $\rho$. The argument of Theorem~\ref{th:sharp} therefore applies with any member of the family as the reference, and the running maximum is stochastically nondecreasing in $\rho$ as a process when $\beta z_*\leq\gamma$.

The comparisons so far keep the gathering-size distribution, and hence the incidence, fixed. Replacing gatherings by pairs changes both. Write G for the gathering model with the given size distribution and P for the matched pairwise model of \eqref{eq:pair}. 

Pairs have higher incidence than any nontrivial gathering law, but their variance can be smaller. Theorem~\ref{th:pair} identifies precisely when the entire running maximum under pairs dominates that under gatherings. Although taking expectations averages over levels, ordering the means for all starts and arbitrarily short deadlines already forces the full process order.

\begin{theorem}[Uniform comparison with pairs]\label{th:pair}
Fix $z_*$ and $\sigma>0$. The following conditions are equivalent, with comparisons over all positive starts satisfying $s_0+i_0\leq z_*$.
\begin{enumerate}
\item[(i)] $H_{\rm G}(s,i)\leq\beta si$ for all $s,i>0$ with $s+i\leq z_*$.
\item[(ii)] $(M_{T,{\rm G}})_{T\geq0}\leq_{\rm st}(M_{T,{\rm P}})_{T\geq0}$.
\item[(iii)] $P_{\rm G}(T,h)\leq P_{\rm P}(T,h)$ for all levels and finite deadlines.
\item[(iv)] $\E[M_{T,{\rm G}}]\leq\E[M_{T,{\rm P}}]$ for all finite deadlines.
\end{enumerate}
Under \textup{(i)}, the coupling of Theorem~\ref{th:records} also orders the times and cumulative removals at successive upper crossings in favor of pairs. Any reverse order in \textup{(ii)}--\textup{(iv)} requires $C=2$ almost surely. More generally, for every $\sigma>0$ the running maximum under pairs dominates, in the sense of \textup{(ii)}, that of every adaptive mechanism with the same start and $H_t\leq\beta S_tI_t$ at all times.
\end{theorem}

\begin{proof}
Write $H=H_{\rm G}$ and $F=F_{\rm G}$. If $H\leq\beta si$, then
\[ \sigma^2(r_{\rm P}-r_{\rm G})=\frac1H\left\{H-F+\gamma i\left(1-\frac{H}{\beta si}\right)\right\}\geq0 .\]
For pairs, $a_{\rm P}=\sigma^2\beta si$ and $r_{\rm P}=(1-\gamma/(\beta s))/\sigma^2$ increase with $s$ at fixed $i$. With pairs as reference, Corollary~\ref{cor:common} and Theorem~\ref{th:records} give (ii) and the passage comparison. Evaluation at $T$ gives (iii), and integration over $h$ gives (iv). For an adaptive mechanism with $H_t\leq\beta S_tI_t$, put $a'_t=\sigma^2H_t$ and $b'_t=F_t-\gamma I_t$. By \eqref{eq:adaptive}, at the current state $r_{\rm P}a'_t-b'_t=H_t-F_t+\gamma I_t\{1-H_t/(\beta S_tI_t)\}\geq0$. Thus pairs dominate it in the sense of \eqref{eq:adapted}, and Theorem~\ref{th:records} applies.

For (iv)$\Rightarrow$(i), the Brownian scaling in Proposition~\ref{lem:local} and reflection yield, for either law,
\[
 \E[M_T]=i_0+\sigma\sqrt{2H(s_0,i_0)T/\pi}+o(\sqrt T).
\]
Indeed, bounded coefficients and the martingale maximal inequality give a uniform second moment bound for $(M_T-i_0)/\sqrt T$ as $T\downarrow0$. Comparing the leading coefficients gives (i) at the arbitrary start.

For nontrivial G at fixed $0<i<z_*$, $\beta si-F$ is a positive multiple of $s$ whereas $H-F=O(s^2)$ by \eqref{eq:H}. Hence $H<\beta si$ for small $s$, excluding reverse dominance.
\end{proof}

Written as $H_{\rm G}-F_{\rm G}\leq\beta si-F_{\rm G}$, the criterion of Theorem~\ref{th:pair} says that pairs dominate precisely when the extra variance from joint infections never exceeds the incidence lost by grouping. A mechanism that satisfies this bound at every time cannot raise any increasing functional of the running maximum above its pairwise value, even if it adjusts the size and dependence of gatherings to the course of the epidemic. The two terms behave differently near $i=0$. If one infective can infect two attendees together with positive probability, the extra variance has order $i$ as $i\downarrow0$ at fixed $0<s<z_*$, whereas the incidence gap has order $i^2$. Uniform dominance by pairs then fails, and the theorem also excludes the reverse dominance. Failure of a uniform order leaves open the ranking at a particular start.

\subsection{Pairs against larger gatherings at a fixed start}

The failure of uniform dominance could merely reflect different rankings at different starts. To show that the deadline alone can reverse the ranking at a fixed start, we compare the advantages of the two models at a single state. Pairs always have the higher drift, since $F_{\rm G}<\beta si$ for nontrivial G. Gatherings have the higher variance wherever $H_{\rm G}>\beta si$. By the discussion after Theorem~\ref{th:pair}, this holds at small prevalence whenever one infective can infect two attendees together. The two advantages act on different time scales. Variance dominates the fluctuations over short times, whereas drift dominates the deterministic motion over longer ones. In the next proposition, we show that for an initially growing pairwise epidemic and small noise, gatherings are more likely to reach a nearby level by an early deadline and less likely to reach it by a later one.

\begin{proposition}[A reversal for ordinary peaks]\label{prop:reversal}
For pairs and a nontrivial gathering model G with a common start $s_0,i_0>0$, suppose
\begin{equation}\label{eq:reversalcond}
 \beta s_0>\gamma,\qquad H_{\rm G}(s_0,i_0)>\beta s_0i_0 .
\end{equation}
For each sufficiently small fixed $d>0$, put $h=i_0+d$. There exist $0<T_1<T_2$ such that for all sufficiently small common $\sigma>0$,
\[
 P_{\rm G}(T_1,h)>P_{\rm P}(T_1,h),\qquad
 P_{\rm G}(T_2,h)<P_{\rm P}(T_2,h).
\]
\end{proposition}
The proof is in Section~\secref{app:reversal}. The later deadline is $T_2=d/v$, where the speed $v$ lies between the two initial drifts. By that date the deterministic pairwise path has passed $h$ and the path under gatherings has not, so the crossing probabilities tend to one and zero as $\sigma\downarrow0$. At a much earlier date both crossings are rare. They then require the noise to raise prevalence by about $d$, which has probability of roughly $\exp\{-d^2/(2\sigma^2H_jt)\}$ at date $t$ with $H_j=H_j(s_0,i_0)$, so the larger variance rate decides the order.

Triples, the smallest groups that allow simultaneous infections, make the variance condition explicit. Substituting \eqref{eq:rho} and $\lambda=\beta/(6p)$ into \eqref{eq:F} and \eqref{eq:H} gives
\begin{equation}\label{eq:triple}
\begin{aligned}
 F_{\rm G}(s,i)&=\beta si(1-pi/2),\\
 H_{\rm G}(s,i)&=\beta si\{1-pi/2+s[p+\rho(1-p)]\}.
\end{aligned}
\end{equation}
To include every triple law, replace $p+\rho(1-p)$ by $\eta=q^{(2)}_{321}/p$, the conditional infection probability of one susceptible given infection of the other when both meet one infective. The two Bernoulli marginals give $\max(0,2-1/p)\leq\eta\leq1$, and every such value is feasible by assigning probabilities $p\eta,p(1-\eta),p(1-\eta),1-2p+p\eta$ to the four outcomes $(1,1),(1,0),(0,1),(0,0)$. By \eqref{eq:triple}, triples have the higher variance whenever $s\eta>pi/2$, so the second condition in \eqref{eq:reversalcond} reads $s_0\eta>pi_0/2$. Section~\secref{sec:numbers} uses this case.

Proposition~\ref{prop:reversal} concerns ordinary peaks, which count paths that fall and later recover, so the deadline alone can reverse the comparison at a fixed start. Pairs and gatherings, however, differ in both drift and variance. It remains to show that dependence alone, which changes the variance at unchanged incidence, can produce the same reversal.

\subsection{Reversals at unchanged mean incidence}

Laws with the same incidence $F$ share the deterministic path. With positive initial drift $b_0$, this path reaches $i_0+d$ at approximately time $d/b_0$. Before this time a crossing requires an upward fluctuation, and after it a miss requires a downward one. In the next theorem, we show that greater variance makes both events more likely, so a difference in variance alone reverses the order of crossing probabilities as the deadline passes $d/b_0$.

\begin{theorem}[Reversal at fixed drift]\label{th:fixeddrift}
Consider two gathering laws with the same incidence $F$ and removal rate $\gamma$. Suppose that at a common initial state with $s_0i_0>0$,
\[
       b_0=F(s_0,i_0)-\gamma i_0>0,\qquad
       H_2(s_0,i_0)>H_1(s_0,i_0).
\]
Fix $0<\theta_1<1<\theta_2<\infty$. For every sufficiently small fixed $d>0$ put $h=i_0+d$ and
\[
             T_1=\frac{\theta_1 d}{b_0},\qquad T_2=\frac{\theta_2 d}{b_0}.
\]
Then, for every sufficiently small common $\sigma>0$ (which may depend on $d$),
\[
     P_2(T_1,h)>P_1(T_1,h),\qquad
     P_2(T_2,h)<P_1(T_2,h).
\]
\end{theorem}
The proof is in Section~\secref{app:fixeddrift}. It compares the displacement $I_t-i_0$ with a Brownian motion of constant drift and bounds separately the paths that first fall and later recover. For small $d$, the hit by $T_1$ and the miss at $T_2$ are both rare as $\sigma\downarrow0$. Their probabilities decay like $\exp(-\mathcal E_j/\sigma^2)$, where $\mathcal E_j$ is close to
\[
 \frac{b_0(1-\theta)^2}{2\theta H_j(s_0,i_0)}\,d,\qquad \theta=\theta_1\ \text{or}\ \theta=\theta_2 .
\]
The larger variance rate gives the smaller decay rate in both cases, so it favors the early hit as well as the late miss.

The late miss in Theorem~\ref{th:fixeddrift} shows that the model with the larger variance can have the smaller probability of an ordinary peak. Since the argument counts every path, including those that fall and recover, it disproves uniform peak ordering without a lower barrier. In the following corollary, we use it to complete Theorem~\ref{th:sharp}, whose necessity part applies only to interval exits. For nontrivial gatherings, $\beta z_*\leq\gamma$ is also necessary for the extremal rules to order ordinary peaks uniformly over all positive noise levels.

\begin{corollary}\label{cor:ordinary}
If $\PP(C\geq3)>0$, then
\[
       (M_{T,-})_{T\geq0}\leq_{\rm st}(M_{T,+})_{T\geq0}
\]
for all admissible starts with $s_0+i_0\leq z_*$ and all common noise levels $\sigma>0$ if and only if $\beta z_*\leq\gamma$. The equivalence holds also for the separate comparisons at every deadline.
\end{corollary}
\begin{proof}
Theorem~\ref{th:sharp} gives sufficiency. If $\beta z_*>\gamma$, its proof provides a start with $b_0>0$ and $H_+>H_-$. The later deadline in Theorem~\ref{th:fixeddrift} contradicts even the corresponding one-time comparison.
\end{proof}

Taken together, the results of this section show that the effect of dependence on peaks is governed by the direction of the epidemic. When it declines at every admissible state, that is, when $\beta z_*\leq\gamma$, the two extremal rules bound the whole running maximum of every other rule, including rules that react to the epidemic (Theorem~\ref{th:sharp}), and within the family \eqref{eq:rho} the running maximum increases stochastically with $\rho$. Above this threshold no such ordering holds for nontrivial gatherings (Corollary~\ref{cor:ordinary}). Greater variance then raises the probability of an early crossing but lowers that of a later one (Theorem~\ref{th:fixeddrift}), so which rule produces the higher peak depends on the deadline. The comparison with pairs behaves in the same way. At any fixed noise level, ordering expected peaks for all starts and deadlines already orders the entire running maximum, but once a single infective can infect two attendees together neither model dominates uniformly (Theorem~\ref{th:pair}), and at a fixed start the ranking can reverse as the deadline changes (Proposition~\ref{prop:reversal}). We next ask whether this obstacle to comparing peaks also arises for mean final size.

\section{Final size and dependence within gatherings}\label{sec:final}

A high peak can be brief, so the peak alone does not measure the cumulative burden of an epidemic. In this section we study the final size $Y_\infty=\gamma\int_0^\infty I_t\dif t$. As in Section~\secref{sec:comparison}, we measure time by removals. At a fixed noise level this clock gives an exact comparison with the pairwise benchmark, and as $\sigma$ decreases it gives estimates that hold over the whole outbreak and isolate the effect of dependence at fixed incidence.

\subsection{Accumulating removals}

Gatherings have lower incidence than pairs, $F_{\rm G}\leq F_{\rm P}$. To use this inequality, we first express mean final size in terms of $F$. The bounded supermartingale $S$ converges almost surely. Since $A$ converges and $\gamma\int_0^\infty I_t\dif t\leq z_0$, the limit of $I=A-S$ is zero. Taking expectations in \eqref{eq:SIR} gives
\begin{equation}\label{eq:sizeidentity}
 Y_\infty=z_0-S_\infty,\qquad
 \E[Y_\infty]=i_0+\E\left[\int_0^\infty F(S_t,I_t)\dif t\right].
\end{equation}
The incidence integrals in \eqref{eq:sizeidentity} are taken along different paths and cannot be compared directly. As in Section~\secref{sec:comparison}, we compare the two models at equal cumulative removals, using $Y$ as a clock (Section~\secref{app:clock}). At removal level $y$ and susceptible fraction $s$, prevalence is $i=z_0-y-s$. With $c=\beta/\gamma$ and this value of $i$, define
\[
\begin{aligned}
 \varphi(y,s)&=\frac{F(s,i)}{\gamma i}=s\,l(i),\qquad
 \chi(y,s)=\frac{H(s,i)}{\gamma i},\\
 l(i)&=\frac{\lambda p}{\gamma}\E\left[C\sum_{j=0}^{C-2}(1-pi)^j\right].
\end{aligned}
\]
Per unit removed, $\varphi$ is the mean rate of susceptible loss, $l(i)$ the rate per susceptible and $\sigma^2\chi$ the variance rate $D$ of Section~\secref{sec:comparison}. These functions are polynomials, which we also use at $i=0$ and slightly beyond, and they satisfy $l(0)=c$ and $l'\leq0$ on $[0,1]$. With $N_t$ denoting the martingale part of $S_t$, we have
\begin{equation}\label{eq:tracking}
 \begin{aligned}
 \dd S_t&=-\varphi(Y_t,S_t)\dif Y_t+\dd N_t,\qquad
 \dd\langle N\rangle_t=\sigma^2\chi(Y_t,S_t)\dif Y_t,\\
 N_t&=-\sigma\int_0^t\sqrt{H(S_v,I_v)}\dif W_v .
 \end{aligned}
\end{equation}
For pairs $\varphi=\chi=cs$. Gatherings differ from pairs in two ways. Per unit removed they infect susceptibles more slowly, $\varphi\leq cs$, and joint infections add variance, $\chi-\varphi\geq0$. We examine how each difference affects the integral in \eqref{eq:sizeidentity}.

\subsection{A comparison valid at every positive noise level}

To compare the two models, we use the pairwise epidemic as a benchmark at each state visited by the gathering model. Suppose that at time $t$ we have $A_t=z$ and $S_t=s$, so that $I_t=z-s$. We denote by $v(z,s)$ the expected proportion of the population that would become newly infected after time $t$ if transmission were to occur exclusively through pairwise contacts from that time onward. The difference between the models then appears as the drift of $v$ along this path. To keep the equation uniformly parabolic, we stop short of $z=0$ and $s=0$ and weight incidence by a smooth cutoff $\omega_e$. In the next lemma, we prove that $v$ is nondecreasing in $z$ and concave in $s$, which determines the sign of this drift.
\begin{lemma}\label{lem:curvature}
Take $0<2e<1$ and a smooth nondecreasing function $\omega=\omega_e$ with values in $[0,1]$, zero near $2e$ and one for $z\geq3e$. On $2e<z\leq2$, $e<s<z$, let $v=v_e(z,s)$ solve
\begin{equation}\label{eq:sizepde}
 v_z=cs\bigl(\omega-v_s+\tfrac12\sigma^2v_{ss}\bigr),\qquad
 v(2e,s)=v(z,e)=v(z,z)=0 .
\end{equation}
Then $v\geq0$, $v_z\geq0$ and $v_{ss}\leq0$.
\end{lemma}
\begin{proof}
The change of variable $(s-e)/(z-e)$ gives a uniformly parabolic problem on a rectangle for fixed $e$. The data are compatible at the corners, so classical theory gives a smooth solution \cite{LSU}. The maximum principle yields $v\geq0$. The boundary values of $v_z$ are zero at $s=e$ and $-v_s\geq0$ at $s=z$. Differentiating in $z$ gives a nonnegative source $cs\omega'$, hence $v_z\geq0$.

Two supersolutions of \eqref{eq:sizepde}, verified by substitution, give
\[
 v\leq\omega(z)(s-e),\qquad
 v\leq\omega(z)\frac{cz}{1-cz}(z-s)\quad(cz<1).
\]
At $s=e$, $v_s\leq\omega$ and $v_z=0$ give $v_{ss}\leq0$. At $s=z$,
\[
 \tfrac12cz\sigma^2v_{ss}=(cz-1)v_s-cz\,\omega\leq0
\]
by $v_s\leq0$ if $cz\geq1$ and the second bound otherwise. Finally $q=v_{ss}$ has zero initial value and satisfies
\[
 q_z=c\bigl\{\tfrac12\sigma^2 s q_{ss}+(\sigma^2-s)q_s-2q\bigr\}.
\]
The maximum principle gives $q\leq0$.
\end{proof}

\pagebreak[3] The two signs in Lemma~\ref{lem:curvature} match the two differences between gatherings and pairs. The sign of $v_z$ controls the effect of lower incidence, and the sign of $v_{ss}$ controls the effect of simultaneous infections. For peaks, uniform dominance by pairs required a bound on $H_{\rm G}$. For mean final size no such bound is needed. In the next theorem, we use the two signs to prove that allowing gatherings of three or more individuals strictly reduces expected final size at every positive noise level, regardless of dependence within a gathering. The comparison again needs the Markov property only for pairs, so it extends to adaptive mechanisms.

\begin{theorem}[Mean final size]\label{th:final}
For every nontrivial law and every $\sigma>0$, we have $\E[Y_{\infty,{\rm G}}]<\E[Y_{\infty,{\rm P}}]$ under any admissible dependence structure. More generally, every adaptive mechanism with the same start satisfies $\E[Y_\infty]\leq\E[Y_{\infty,{\rm P}}]$, with strict inequality if $F_t<\beta S_tI_t$ on a set of positive measure for $\dd t\times\dd\PP$.
\end{theorem}
\begin{proof}
We prove the second assertion, which contains the first since $F_{\rm G}<\beta si$ for $si>0$. The identity \eqref{eq:sizeidentity} holds for an adaptive mechanism with $F_t$ in place of $F(S_t,I_t)$, by the same argument. Stop at the first time $\xi_e$ at which $A=2e$, $S=e$ or $I=0$, taking $e$ small enough to start inside the domain of Lemma~\ref{lem:curvature}. Apply It\^o's formula to $v_e(A,S)$ and add the accumulated incidence weighted by $\omega_e(A)$. By \eqref{eq:sizepde}, the drift of this sum at time $t$ is
\begin{equation}\label{eq:finalgap}
\begin{aligned}
 &-\gamma I_tv_z+F_t(\omega-v_s)+\tfrac12\sigma^2H_tv_{ss}\\
 &\qquad=-\gamma I_t\left(1-\frac{F_t}{\beta S_tI_t}\right)v_z+\tfrac12\sigma^2(H_t-F_t)v_{ss}\leq0 .
\end{aligned}
\end{equation}
The two terms are nonpositive by \eqref{eq:adaptive} and Lemma~\ref{lem:curvature}. Both vanish for pairs. Denote the negative of the right-hand side of \eqref{eq:finalgap} by $\delta_{e,t}$. Stopping first at $t\wedge\xi_e$ and letting $t\to\infty$ gives
\[
 v_e(z_0,s_0)=
 \E\left[\int_0^{\xi_e}\omega_e(A_t)F_t\dif t\right]
 +\E\left[\int_0^{\xi_e}\delta_{e,t}\dif t\right].
\]
The terminal value vanishes even on $\{\xi_e=\infty\}$ since $I_t\to0$. For each $t$ with $F_t>0$ the path stays off both axes on $[0,t]$, so $\xi_e>t$ and $\omega_e(A_t)=1$ for small $e$. Since
\[
 \int_0^\infty F_t\dif t\leq c\int_0^\infty S_t\dif Y_t\leq c z_0^2,
\]
dominated convergence and \eqref{eq:sizeidentity} give the limit $\E[Y_\infty]-i_0$ for the first term. For pairs the second term is zero. Thus $\E[Y_{\infty,{\rm P}}]-\E[Y_\infty]$ is the limit of the second term, which is nonnegative.

To show that the difference is positive, take a locally smoothly convergent subsequence of $v_e$ on $0<s<z<2$, using $0\leq v_e\leq s$ and interior estimates \cite{LSU}. Its limit satisfies $v>0$, $v_z\geq0$ and
\[
 v_z=cs\bigl(1-v_s+\tfrac12\sigma^2v_{ss}\bigr),\qquad
 (v_z)_z=cs\bigl(-(v_z)_s+\tfrac12\sigma^2(v_z)_{ss}\bigr).
\]
Positivity of $v$ follows from the positive source. An interior zero of $v_z$ would force $v_z=0$ on the earlier triangle by the strong maximum principle. For small fixed $s$ the second supersolution as $z\downarrow s$ would then imply $v(z,s)=0$ there. Hence $v_z>0$. By \eqref{eq:finalgap} and Fatou's lemma, along the subsequence the limit of the second term is at least
\[
 \E\left[\int_0^\infty\gamma I_t\left(1-\frac{F_t}{\beta S_tI_t}\right)v_z(A_t,S_t)\,\ind_{\{S_tI_t>0\}}\dif t\right],
\]
which is positive under the stated condition.
\end{proof}

Theorem~\ref{th:final} ranks mean final sizes even when Theorem~\ref{th:pair} gives no uniform ranking of peaks. Among all adaptive mechanisms whose transmission rate at low prevalence does not exceed $\beta$, pairwise contacts maximize the expected final size, and no restriction on the variance is needed.

\subsection{The deterministic path and its terminal point}

Rules with the same $F$ share a deterministic path, so dependence affects final size only through fluctuations about it. To isolate this effect, we follow the path in the removal clock up to its endpoint. For $\sigma=0$, let $u(y)$ and $\psi(y)$ be the susceptible and infectious proportions when cumulative removals reach $y$. Thus $\bar S_t=u(\bar Y_t)$ and $\bar I_t=\psi(\bar Y_t)$, where $\bar Y_0=0$ and
\begin{equation}\label{eq:profile}
 u'(y)=-\varphi(y,u(y)),\quad u(0)=s_0,\qquad
 \psi(y)=z_0-y-u(y),\quad \bar Y'_t=\gamma\psi(\bar Y_t).
\end{equation}
Let $y_*$ be the first zero of $\psi$, $s_*=z_0-y_*$ the terminal susceptible fraction and $d_*=1-cs_*$. Final size depends on the whole path and the outbreak can last arbitrarily long, so estimates on fixed time intervals do not suffice. In the next lemma, we prove that the deterministic path reaches its endpoint with negative slope, $\psi'(y_*)=-d_*<0$, and we use this to bound deviations from the path uniformly in time.

\begin{lemma}\label{lem:track}
We have $y_*<z_0$, $d_*>0$ and $\psi'(y_*)=-d_*$. With $N$ from \eqref{eq:tracking} there exist constants $a_0,C_0>0$ independent of $\sigma$ such that, for $0<r<a_0$,
\begin{equation}\label{eq:concentrate}
 \PP\left(\sup_{t\geq0}\big\{|Y_t-\bar Y_t|+|S_t-\bar S_t|+
 |I_t-\bar I_t|\big\}>C_0r\right)
 \leq 2\exp[-r^2/(2Kcz_0\sigma^2)] .
\end{equation}
\end{lemma}
The proof is in Section~\secref{app:track}. At equal removals, the distance between $S$ and $u(Y)$ is controlled by the martingale $N$, whose quadratic variation over the whole outbreak is at most $Kcz_0\sigma^2$. The negative slope of $\psi$ at $y_*$ then prevents the error in $Y$ from growing with time, because near the endpoint $Y$ is drawn back toward $\bar Y$.

Lemma~\ref{lem:track} supplies two ingredients for the rest of the paper. The negative slope makes the terminal removal level a smooth function of the state near the deterministic path, so we can differentiate it with respect to the susceptible fraction. The uniform bound \eqref{eq:concentrate} controls errors both at the random endpoint and at the increasing times used in Section~\secref{sec:duration}.

\subsection{How dependence changes the mean and the distribution}

To trace the effect of a fluctuation at removal level $y$, let $\Theta(y,s)$ be the deterministic final size from that point with susceptible fraction $s$. Since $\psi'(y_*)=-d_*<0$, the implicit function theorem extends this map smoothly near the curve $(y,u(y))$, using the nearby root even just beyond the terminal boundary. A bar denotes evaluation along the deterministic path, so that $\bar\varphi(y)=\varphi(y,u(y))$, and similarly for $\bar\varphi_s$, $\bar\varphi_{ss}$, $\bar\chi$, $\bar\Theta_s$ and $\bar\Theta_{ss}$. For $0\leq v\leq y\leq y_*$ set
\[
 J(v,y)=\exp\left(-\int_v^y\bar\varphi_s(r)\dif r\right).
\]
Here $J(v,y)$ describes how a small change in the susceptible fraction at $v$ propagates to $y$. At removal level $y$, $\bar\Theta_s$ and $\bar\Theta_{ss}$ measure the sensitivity and curvature of final size, and $\bar\chi$ is the variance rate per unit removed, up to the factor $\sigma^2$. We write $\xrightarrow{\PP}$ and $\Longrightarrow$ for convergence in probability and in distribution, respectively.

At fixed incidence, all dependence rules give the same deterministic final size $y_*$, so dependence affects final size only at smaller orders. In the following theorem, we show how it enters the Gaussian fluctuations of order $\sigma$ and the correction of order $\sigma^2$ to the mean.

\begin{theorem}[Final-size response at fixed incidence]\label{th:response}
For a fixed positive start, as $\sigma\downarrow0$,
\begin{equation}\label{eq:response}
 \begin{aligned}
 \E[Y_\infty]&=y_*+\sigma^2 y_2+o(\sigma^2),
 &y_2&=\frac12\int_0^{y_*}\bar\chi(y)\,\bar\Theta_{ss}(y)\dif y,\\
 \frac{Y_\infty-y_*}{\sigma}&\ \Longrightarrow\ \mathcal N(0,V_Y),
 &V_Y&=\int_0^{y_*}\bar\chi(y)\,\bar\Theta_s(y)^2\dif y .
 \end{aligned}
\end{equation}
Here $\mathcal N(0,V_Y)$ denotes the centered normal law with variance $V_Y$. The weights are given by
\begin{equation}\label{eq:curv}
\begin{aligned}
 \bar\Theta_s(y)&=-J(y,y_*)/d_*,\\
 \bar\Theta_{ss}(y_*)&=-c/d_*^3-\bar\varphi_s(y_*)/d_*^2,\\
 \bar\Theta_{ss}(y)&=J(y,y_*)^2\,\bar\Theta_{ss}(y_*)+
 \frac{J(y,y_*)}{d_*}\int_y^{y_*}\bar\varphi_{ss}(v)J(y,v)\dif v .
\end{aligned}
\end{equation}
In particular two rules at fixed $F$ with ordered $\bar\chi$ and strict inequality on an interval have crossing final-size distributions for sufficiently small noise.
\end{theorem}
\begin{proof}
The deterministic terminal level is constant along solutions. Near the terminal point its boundary value is $y$. Thus
\[
 \Theta_y-\varphi\Theta_s=0,\qquad \Theta(y,z_0-y)=y .
\]
On this boundary $(c(z_0-y)-1)\Theta_s=1$. Differentiation along the boundary and then use of the transport equation give, at $(y_*,s_*)$,
\[
 \frac{c}{d_*^2}=\Theta_{ys}-\Theta_{ss}
 =-\frac{\varphi_s}{d_*}-d_*\Theta_{ss}.
\]
Differentiation of the transport equation and evaluation along $u$ now give
\[
 \bar\Theta_s'=\bar\varphi_s\bar\Theta_s,\qquad
 \bar\Theta_{ss}'=2\bar\varphi_s\bar\Theta_{ss}+\bar\varphi_{ss}\bar\Theta_s,\qquad \bar\Theta_s(y_*)=-1/d_* .
\]
Solving backward gives \eqref{eq:curv}.

Extend $\Theta$ with a smooth cutoff that equals one near the deterministic curve. By \eqref{eq:concentrate} the probability of leaving that neighborhood is $O(e^{-b/\sigma^2})$ for some $b>0$. Apply It\^o's formula in \eqref{eq:tracking} and let $t\to\infty$. Since $Y_\infty\leq z_0$ and $S_\infty=z_0-Y_\infty$,
\begin{equation}\label{eq:release}
 Y_\infty-y_*=\int_0^\infty\Theta_s(Y_t,S_t)\dif N_t
 +\frac{\sigma^2}{2}\int_0^\infty(\chi\Theta_{ss})(Y_t,S_t)\dif Y_t
 +\epsilon_\sigma ,
\end{equation}
where $\epsilon_\sigma$ collects the terminal and transport errors due to the cutoff and satisfies $\E[|\epsilon_\sigma|]=O(e^{-b/\sigma^2})$. Indeed the boundary and transport errors are bounded and vanish on the indicated neighborhood of the path, with the terminal boundary identity used near $y_*$. The first integral has mean zero since $\Theta_s$ is bounded and $\langle N\rangle_\infty\leq Kcz_0\sigma^2$. The second integral without its prefactor converges in $L^1$ to $\int_0^{y_*}\bar\chi(y)\bar\Theta_{ss}(y)\dif y$ by \eqref{eq:concentrate}, boundedness and the substitution $y=Y_t$.

Realize all solutions with the same $W$. The normalized stochastic integral in \eqref{eq:release} converges in $L^2$ to
\begin{equation}\label{eq:Zfinal}
 Z_Y=-\int_0^\infty \bar\Theta_s(\bar Y_t)\sqrt{H(\bar S_t,\bar I_t)}\dif W_t .
\end{equation}
On compact intervals this follows by the isometry. The expected squared tail beyond $T$ is bounded by $C\E[Y_\infty-Y_T]$, with limit $C(y_*-\bar Y_T)$ for the bound as $\sigma\downarrow0$. This tends to zero as $T\to\infty$. Changing variables gives $\operatorname{Var}[Z_Y]=V_Y$. Write $V_{Y,1}$ and $V_{Y,2}$ for two rules with the same $F$. If $V_{Y,2}>V_{Y,1}$, the difference of the cumulative distribution functions (CDFs), second minus first, at $y_*+\sigma x$ converges to
\[
 \Phi\bigl(x/\sqrt{V_{Y,2}}\bigr)-\Phi\bigl(x/\sqrt{V_{Y,1}}\bigr),
\]
strictly positive for $x<0$ and strictly negative for $x>0$.
\end{proof}

Theorem~\ref{th:response} treats the spread and the mean differently. The weight $\bar\Theta_s^2$ in \eqref{eq:response} is positive, so ordered $\bar\chi$ give ordered limiting variances. Stronger dependence, which raises $\bar\chi$, therefore always widens the limiting distribution of final size. The weight $\bar\Theta_{ss}$ in the mean combines a negative terminal term with a nonnegative integral, since $\varphi_{ss}=-2l'+s l''\geq0$, so the order of the variances does not by itself fix the sign of the effect on the mean. For the two triple laws of Section~\secref{sec:numbers}, the wider spread comes with the smaller mean.

Final size thus responds to gatherings and to dependence in different ways. Replacing pairs by gatherings of three or more lowers the mean final size at every noise level, whatever the dependence and even if gatherings adapt to the epidemic (Theorem~\ref{th:final}). At fixed incidence, dependence leaves the deterministic final size unchanged and enters only through the fluctuations, where stronger dependence widens the limiting distribution (Theorem~\ref{th:response}). Relating these effects to peak and duration requires the law of the extinction time, which we derive next.

\section{Extinction and persistence}\label{sec:duration}

A smaller deterministic final size leaves more susceptibles, and these slow the final decline in prevalence. A smaller epidemic may therefore last longer. To compare durations, we first determine whether extinction occurs in finite time and then derive its asymptotic law, conditionally on the early part of the path. Near extinction removals stop, so the removal clock of Section~\secref{sec:final} no longer resolves time, and we replace it by a clock adapted to the decay of prevalence.

\subsection{The mass at infinity and an extinction clock}

By Proposition~\ref{prop:exist}, exhaustion of susceptibles while $I>0$ implies $\tau=\infty$. This occurs with positive probability at every noise level, because transmission noise can exhaust the susceptibles while prevalence is still positive (Section~\secref{app:mass}). The mean extinction time is thus infinite for every gathering law, including pairs, and cannot be used to compare durations. This mass at infinity is an artifact of deterministic removal, and we show below that it is exponentially small. For the diffusion we therefore compare extinction probabilities and quantiles. In the Markov chain of Section~\secref{sec:markov} the mean extinction time is finite, and we compare the means as well.

To build this clock, we separate drift from noise near extinction. Define $\alpha(s,i)=\gamma-F(s,i)/i$ and $h_0(s,i)=H(s,i)/i$ for $i>0$, with continuous extensions $\alpha(s,0)=\gamma-\beta s$ and $h_0(s,0)=\partial_i H(s,0)$. Set
\begin{equation}\label{eq:clockext}
 B_t=\exp\left\{\int_0^t\alpha(S_v,I_v)\dif v\right\},\qquad
 U_t=\sigma^2\int_0^t h_0(S_v,I_v)B_v\dif v .
\end{equation}
The factor $B_t$ removes the drift while preserving the zeros of $I$. In the clock $U_t$, the quadratic variation of $\mathcal I_t=B_tI_t$ grows at rate $\mathcal I_t$, as for a critical Feller diffusion, so extinction by time $t$ is governed by $U_t$. In the following lemma, we bound extinction probabilities in terms of $U_t$. We also allow a weight that depends on the path up to an earlier time, which we need for the joint limit in Section~\secref{sec:joint}.

\begin{lemma}\label{lem:extclock}
Fix $t\geq0$, deterministic bounds $0<u_-\leq u_+$ and an error tolerance $0\leq\epsilon\leq1$. If $\PP(u_-\leq U_t\leq u_+)\geq1-\epsilon$, then
\[
 e^{-2i_0/u_-}-\epsilon\leq\PP(\tau\leq t)\leq e^{-2i_0/u_+}+\epsilon .
\]
The same comparison holds from any fixed observation time $0\leq R\leq t$ in the following weighted form. Put $\mathcal I_t=B_t I_t$ and let $0\leq \Xi\leq1$ be $\mathcal F_R$-measurable. If $\PP(u_-\leq U_t-U_R\leq u_+)\geq1-\epsilon$, then
\begin{equation}\label{eq:weighted}
 \E[\Xi e^{-2\mathcal I_R/u_-}]-\epsilon
 \leq\E[\Xi\ind_{\{\tau\leq t\}}]\leq
 \E[\Xi e^{-2\mathcal I_R/u_+}]+\epsilon .
\end{equation}
\end{lemma}
\begin{proof}
Since $\dd\mathcal I=B\sigma\sqrt H\dif W$ and $\dd\langle\mathcal I\rangle=\mathcal I\dif U$,
\[
 \exp\{-2\mathcal I_s/(v-U_s+U_R)\},\qquad R\leq s\leq t,
\]
stopped at $U_s-U_R=v-\delta$, is a bounded martingale for $0<\delta<v$. Multiply by $\Xi$ and take expectations. For $v-\delta>u_+$ its terminal value before weighting equals one on $\{\tau\leq t,U_t-U_R\leq u_+\}$. This gives the upper bound as $\delta\downarrow0$, $v\downarrow u_+$. For $v<u_-$ it tends to zero on $\{\tau>t,U_t-U_R\geq u_-\}$ as $\delta\downarrow0$, since $\min_{[R,t]}\mathcal I>0$ there. Boundedness and $v\uparrow u_-$ give the lower bound. Set $R=0$, $\Xi=1$ for the first assertion.
\end{proof}

Lemma~\ref{lem:extclock} reduces the estimation of extinction probabilities to bounds on the single integral $U_t$. Section~\secref{app:certify} uses this reduction for the medians in Table~\ref{tab:benchmark}. Here we combine it with \eqref{eq:concentrate} to show that the mass at infinity is exponentially small: for some $C,b>0$ independent of $\sigma$,
\[
                  0<\PP(\tau=\infty)\leq C e^{-b/\sigma^2}.
\]
Indeed, while the path stays close to the deterministic one, $\alpha$ and $h_0$ are eventually bounded below by positive constants, so $U_t\to\infty$ and extinction is certain by Lemma~\ref{lem:extclock}. By \eqref{eq:concentrate}, the path leaves such a neighborhood only with exponentially small probability. Section~\secref{app:mass} gives the details.

Consequently, each fixed quantile $Q(q)$ with $0<q<1$ is finite for sufficiently small $\sigma$, and quantiles can replace the mean in comparisons of duration.

\subsection{A conditional Gumbel limit}

By Lemma~\ref{lem:extclock}, extinction becomes likely once $U_t$ is of order one. Along the deterministic path $B_t$ grows exponentially, so this happens when the growth of $B_t$ offsets the factor $\sigma^2$ in \eqref{eq:clockext}. Write $\alpha_*$ and $I_*$ for the rate and amplitude of the final decline of $\bar I$, and $h_*$ for the limiting value of $h_0$,
\[
 \alpha_*=\gamma d_*=\gamma-\beta s_*,\quad
 h_*=h_0(s_*,0),\quad I_*=\lim_{t\to\infty}e^{\alpha_*t}\bar I_t,\qquad
 L_\sigma=\log(1/\sigma^2).
\]
Here $h_*\geq\beta s_*>0$ by \eqref{eq:H}. Balancing $\sigma^2 e^{\alpha_*t}=e^x$ for fixed $x\in\mathbb R$ suggests the time scale below. Set
\[
 t_\sigma(x)=(L_\sigma+x)/\alpha_*,\qquad
 \Lambda(x)=\exp\left(-\frac{2\alpha_*I_*}{h_*}e^{-x}\right).
\]

\pagebreak[3] The fluctuations of peak and final size are determined, up to an error that vanishes as $R$ grows, by the path up to a fixed time $R$. In the next theorem, we show that the normalized extinction time has a Gumbel limit that is asymptotically independent of the path up to any such time. We also derive an approximation for each fixed extinction quantile.

\begin{theorem}[Extinction given an initial segment]\label{th:duration}
We have $I_*\in(0,\infty)$. For every fixed $0\leq R<\infty$ and $x\in\mathbb R$,
\begin{equation}\label{eq:gumbel}
 \sup_{0\leq \Xi\leq1,\ \Xi\in L^\infty(\mathcal F_R)}
 \left|\E[\Xi\ind_{\{\tau\leq t_\sigma(x)\}}]-\Lambda(x)\E[\Xi]\right|
 \longrightarrow0
 \qquad(\sigma\downarrow0),
\end{equation}
where the supremum is over $\mathcal F_R$-measurable random variables. In particular for each fixed $0<q<1$,
\begin{equation}\label{eq:quant}
 Q(q)=\frac{1}{\alpha_*}
 \left\{L_\sigma+\log\left(\frac{2\alpha_*I_*}{h_*(-\log q)}\right)\right\}+o(1).
\end{equation}
\end{theorem}
\begin{proof}
By \eqref{eq:profile} and Lemma~\ref{lem:track}, $\psi(y)=d_*(y_*-y)+O((y_*-y)^2)$. Separation of variables gives
\begin{equation}\label{eq:amplitude}
 I_*=d_* y_* \exp\left\{\int_0^{y_*}
 \left(\frac{d_*}{\psi(y)}-\frac1{y_*-y}\right)\dif y\right\},
\end{equation}
with a bounded integrand near the endpoint. Write $t=t_\sigma(x)$ and let $\bar B_v=i_0/\bar I_v$ be the deterministic integrating factor. The symbols $O_{\PP}(a_\sigma)$ and $o_{\PP}(a_\sigma)$ denote terms that, after division by $a_\sigma>0$, are bounded in probability or converge to zero in probability, respectively. The uniform estimate \eqref{eq:concentrate} and smoothness imply
\[
 \sup_{v\leq t}\left|\log\frac{B_v}{\bar B_v}\right|=O_{\PP}(\sigma t)=o_{\PP}(1),
 \qquad
 \sup_{v\geq0}|h_0(S_v,I_v)-h_0(\bar S_v,\bar I_v)|=O_{\PP}(\sigma).
\]
Here $h_0(\bar S_v,\bar I_v)$ is continuous and positive with limit $h_*>0$. Hence
\[
 U_t=(1+o_{\PP}(1))\sigma^2\int_0^t
 h_0(\bar S_v,\bar I_v)\bar B_v\dif v
 \xrightarrow{\PP} U_*:=\frac{h_* i_0}{\alpha_* I_*}e^x.
\]
At fixed $R$, $U_R\to0$ and $\mathcal I_R\to i_0$ in probability. Use \eqref{eq:weighted} with $u_\pm=U_*\pm\delta$ and error $\PP(|U_t-U_R-U_*|>\delta)$. Since $e^{-2i_0/U_*}=\Lambda(x)$, both bounds approach $\Lambda(x)\E[\Xi]$. The bound $\Xi\leq1$ makes the convergence uniform in $\Xi$. Let $\delta\downarrow0$ to obtain \eqref{eq:gumbel}. Taking $\Xi=1$ and inverting the continuous strictly increasing limit yields \eqref{eq:quant}, including finiteness for sufficiently small $\sigma$.
\end{proof}

Taking $\Xi=1$ gives the marginal law of $\tau$ and, through \eqref{eq:quant}, the extinction quantiles that we compare below. Because \eqref{eq:gumbel} holds uniformly over $\Xi$, the early event may also depend on $\sigma$. In Section~\secref{sec:joint} we use this to show that extinction is asymptotically independent of the fluctuations that determine peak and final size.

\subsection{Two effects on the extinction date}

Formula \eqref{eq:quant} separates two effects on the extinction date. The decay rate $\alpha_*$ determines the coefficient of the leading term $L_\sigma$, while $h_*$ enters only the bounded correction. Fix $0<q<1$ and let $\sigma\downarrow0$. To compare decay rates, observe that for nontrivial G,
\[
 u_{\rm G}(y)=s_0\exp\left[-\int_0^y l(\psi_{\rm G}(v))\dif v\right]
 >s_0e^{-cy}=u_{\rm P}(y),\qquad 0<y\leq y_{*,{\rm G}},
\]
since $l(i)<c$ for $i>0$. Comparison up to the first zero gives $y_{*,{\rm G}}<y_{*,{\rm P}}$, hence $s_{*,{\rm G}}>s_{*,{\rm P}}$ and $\alpha_{*,{\rm G}}<\alpha_{*,{\rm P}}$. By \eqref{eq:quant},
\begin{equation}\label{eq:lag}
 Q_{\rm G}(q)-Q_{\rm P}(q)=
 (\alpha_{*,{\rm G}}^{-1}-\alpha_{*,{\rm P}}^{-1})L_\sigma+O(1)
 \longrightarrow+\infty .
\end{equation}
Gatherings thus leave more susceptibles at the end of the deterministic path, so prevalence decays more slowly and extinction comes later, with a delay that grows like $\log(1/\sigma^2)$. Rules with the same $F$ and $\gamma$ share the profile, $\alpha_*$ and $I_*$, so they differ only through $h_*$:
\begin{equation}\label{eq:shift}
 Q_2(q)-Q_1(q)=\alpha_*^{-1}\log(h_{*,1}/h_{*,2})+o(1).
\end{equation}
In particular, for the mixture in \eqref{eq:rho}, only gatherings with one infective contribute to the first-order coefficient of $H$ at $i=0$. Counting ordered triples gives
\[
 h_*=\beta s_*+\lambda p[p+\rho(1-p)]s_*^2\E[C(C-1)(C-2)] .
\]
Increasing $\rho$ in a nontrivial law raises $h_*$ and, by \eqref{eq:shift}, moves each fixed quantile earlier by a bounded amount for sufficiently small noise. This shift cannot offset the growing delay in \eqref{eq:lag}, so for sufficiently small noise gatherings end later than pairs whatever the dependence within them.

Extinction therefore behaves differently from peak and final size. The mean extinction time is infinite in every model, but the mass at infinity is exponentially small, and the normalized extinction time $\alpha_*\tau-L_\sigma$ has a Gumbel limit (Theorem~\ref{th:duration}). The decay rate $\alpha_*$, which depends only on the incidence, determines the leading order of each quantile, while dependence enters only through $h_*$ in a bounded correction. Gatherings therefore end later than pairs by an amount that grows like $\log(1/\sigma^2)$, whereas stronger dependence in the family \eqref{eq:rho} brings extinction forward by a bounded amount. Within this family, stronger dependence thus leaves the deterministic path unchanged but acts on all three outcomes. It raises peak probabilities when the epidemic declines everywhere and otherwise can make their ranking depend on the deadline (Section~\secref{sec:dependence}), it widens the limiting distribution of final size (Theorem~\ref{th:response}), and it brings extinction forward.

\section{Joint fluctuations and simultaneous comparisons}\label{sec:joint}

The same Brownian motion drives peak prevalence, final size and extinction time, so their fluctuations need not be independent. In this section we express the peak fluctuation through the same stochastic integral as the final-size fluctuation in \eqref{eq:Zfinal} and then use the conditional form of Theorem~\ref{th:duration} to study extinction jointly with both. We then determine the rate at which extinction decouples from final size. Finally, we prove the corresponding limit and comparison for the Markov chain with random removals.

\subsection{The peak and the terminal point on one path}

The peak fluctuation is generated by the part of the path before the deterministic maximum, so we first locate this maximum. Along \eqref{eq:profile},
\[
 \psi'=u\,l(\psi)-1,\qquad
 \psi''=-l(\psi)\quad\text{whenever }\psi'=0 .
\]
Thus every stationary point is a strict maximum. Let $y_m$ maximize $\psi$, set $m_*=\psi(y_m)$ and write $b_0=F(s_0,i_0)-\gamma i_0$ for the initial drift. If $b_0>0$, then $0<y_m<y_*$ and $\bar Y_{t_m}=y_m$ for some finite $t_m$. Otherwise $y_m=t_m=0$.

To measure the variance accumulated by level $y$, we weight each earlier contribution $\bar\chi(v)$ by the squared sensitivity $J(v,y)^2$ from Section~\secref{sec:final}. Define
\[
 V(y)=\int_0^y J(v,y)^2\bar\chi(v)\dif v,\qquad V_M=V(y_m),
\]
and
\[
 \mathbf{\Sigma}=
 \begin{pmatrix}
  V_M & J(y_m,y_*)V_M/d_*\\
  J(y_m,y_*)V_M/d_* & V_Y
 \end{pmatrix},
\]
where $V_Y=V(y_*)/d_*^2$ is the variance in \eqref{eq:response}, by \eqref{eq:curv}.

The off-diagonal entry of $\mathbf{\Sigma}$ comes from fluctuations before the deterministic peak, which affect both the peak and the final size. Fluctuations after the peak affect only the final size. In the next theorem, we show that although one Brownian motion drives all three outcomes, the limiting fluctuations of peak and final size are jointly Gaussian with covariance $\mathbf{\Sigma}$ and independent of the Gumbel limit for the normalized extinction time.

\begin{theorem}[Joint law of the three outcomes]\label{th:joint}
For each fixed positive start and gathering mechanism, as $\sigma\downarrow0$,
\begin{equation}\label{eq:joint}
 \begin{pmatrix}
 (M_\infty-m_*)/\sigma\\
 (Y_\infty-y_*)/\sigma\\
 \alpha_*\tau-L_\sigma
 \end{pmatrix}
 \ \Longrightarrow\
 \begin{pmatrix}Z_M\\ Z_Y\\ G_*\end{pmatrix},
 \qquad
 \begin{pmatrix}Z_M\\Z_Y\end{pmatrix}
 \sim\mathcal N_2(\mathbf{0},\mathbf{\Sigma}).
\end{equation}
The limiting peak and final-size fluctuations $Z_M$ and $Z_Y$ have a centered bivariate normal law with covariance matrix $\mathbf{\Sigma}$. The variable $G_*$ has distribution function $\Lambda$ and is independent of the Gaussian vector. The third coordinate is allowed to be $+\infty$ before passage to the limit. If $b_0>0$ the Gaussian vector is nondegenerate and has strictly positive correlation. If $b_0\leq0$ its first coordinate vanishes.
\end{theorem}

\begin{proof}
Use a common Brownian motion for all $\sigma$. From \eqref{eq:release} and \eqref{eq:Zfinal}, $(Y_\infty-y_*)/\sigma\to Z_Y$ in probability. For the peak, let $\widetilde I_t=I_t-\psi(Y_t)=u(Y_t)-S_t$ be the deviation of prevalence from the profile at equal removals, and set
\[
 \widetilde\varphi_t=\int_0^1\varphi_s\bigl(Y_t,u(Y_t)-v\widetilde I_t\bigr)\dif v .
\]
We work up to exit from the neighborhood used for \eqref{eq:release}, whose probability tends to zero. Then
\begin{equation}\label{eq:linear}
 \dd\widetilde I_t=-\widetilde\varphi_t\widetilde I_t\dif Y_t+
               \sigma\sqrt{H(S_t,I_t)}\dif W_t,\qquad \widetilde I_0=0 .
\end{equation}
On compact time intervals $\widetilde\varphi_t\to\bar\varphi_s(\bar Y_t)$ and $Y'_t\to\bar Y'_t$ uniformly in probability by \eqref{eq:concentrate}. Boundedness and the maximal inequality give uniform convergence in probability of the stochastic integrals in the equation for $\widetilde I$ after division by $\sigma$. Variation of constants, or Gronwall's inequality in \eqref{eq:linear}, therefore yields
\[
 \widetilde I_t/\sigma\ \xrightarrow{\PP}\
 Z(t)=\int_0^t J(\bar Y_v,\bar Y_t)\sqrt{H(\bar S_v,\bar I_v)}\dif W_v
\]
uniformly on every compact interval.

Let $\widehat t$ be the first maximizing time of $I$, which exists since $I_t\to0$. Uniqueness of the deterministic maximum, $\bar I_t\to0$ and \eqref{eq:concentrate} give $\widehat t\to t_m$ in probability. Since the extended profile decreases just beyond $y_*$, with probability tending to one,
\[
 \widetilde I_{t_m}+\psi(Y_{t_m})-\psi(y_m)\ \leq\ M_\infty-m_*
 \ \leq\ \widetilde I_{\widehat t}.
\]
At an interior peak $\psi'(y_m)=0$ and $Y_{t_m}-y_m=O_{\PP}(\sigma)$, so the profile difference is $O_{\PP}(\sigma^2)$. At an initial peak it is zero. It follows that $(M_\infty-m_*)/\sigma\to Z_M=Z(t_m)$ in probability.

The two Gaussian integrals have deterministic kernels. By \eqref{eq:curv}, \eqref{eq:Zfinal} and $H(\bar S_t,\bar I_t)\dif t=\bar\chi(\bar Y_t)\dif\bar Y_t$,
\[
 Z_Y=\frac{J(y_m,y_*)}{d_*}Z_M+
 \frac1{d_*}\int_{t_m}^\infty J(\bar Y_v,y_*)\sqrt{H(\bar S_v,\bar I_v)}\dif W_v .
\]
The second term is independent of $Z_M$ with positive variance, giving $\mathbf{\Sigma}$ and, for $b_0>0$, the stated correlation.

It remains to justify independence from extinction. For $R>t_m$, truncate the integral in \eqref{eq:Zfinal} at $R$, obtaining $Z_Y^R$. Write $\mathbf{Z}^R=(Z_M,Z_Y^R)^\top$ and let $\mathbf{Z}_\sigma$ denote the first two coordinates on the left of \eqref{eq:joint}. For every Lipschitz $f:\mathbb R^2\to[0,1]$, \eqref{eq:gumbel} gives
\[
 \lim_{\sigma\downarrow0}\E[f(\mathbf{Z}^R)\ind_{\{\tau\leq t_\sigma(x)\}}]
 =\Lambda(x)\E[f(\mathbf{Z}^R)] .
\]
As $R\to\infty$, $Z_Y^R\to Z_Y$ in $L^2$ and
\[
 \lim_{R\to\infty}\limsup_{\sigma\downarrow0}
 \E[|f(\mathbf{Z}_\sigma)-f(\mathbf{Z}^R)|]=0.
\]
This proves the product limit at every $x$. The mass at $+\infty$ tends to zero as shown in Section~\secref{sec:duration}.
\end{proof}

Theorem~\ref{th:joint} gives joint probabilities in closed form. For $b_0>0$, consider the event that peak and final size both exceed their deterministic values and that extinction occurs by a given date in the extinction window. With $r_{MY}=\operatorname{Corr}(Z_M,Z_Y)$, independence in Theorem~\ref{th:joint} gives
\begin{equation}\label{eq:orthant}
 \lim_{\sigma\downarrow0}\PP\{M_\infty>m_*,\ Y_\infty>y_*,\
 \tau\leq t_\sigma(x)\}
 =\Lambda(x)\left(\frac14+\frac{\arcsin r_{MY}}{2\pi}\right).
\end{equation}
Indeed, after a linear map to independent standard normal variables, the two inequalities define a sector of angle $\pi/2+\arcsin r_{MY}$.

\subsection{A smaller epidemic with a longer decline}

We now return to the comparison with pairs. Since pairs have the higher incidence, the pairwise epidemic may grow initially while the gathering epidemic declines from the start, so the two deterministic peaks can occur at different locations. Theorem~\ref{th:joint} covers both cases. In the next corollary, we show that if the pairwise epidemic initially grows, allowing larger gatherings lowers the expected peak and the mean final size but delays each fixed extinction quantile, for sufficiently small noise.

\begin{corollary}[Simultaneous comparison with pairs]\label{cor:simultaneous}
Suppose $\PP(C\geq3)>0$ and $\beta s_0>\gamma$. For every fixed $0<q<1$ and all sufficiently small common $\sigma>0$,
\begin{equation}\label{eq:simultaneous}
 \E[M_{\infty,{\rm G}}]<\E[M_{\infty,{\rm P}}],\qquad
 \E[Y_{\infty,{\rm G}}]<\E[Y_{\infty,{\rm P}}],\qquad
 Q_{\rm G}(q)>Q_{\rm P}(q).
\end{equation}
In fact, under any coupling the probability of the three corresponding strict pathwise inequalities $M_{\infty,{\rm G}}<M_{\infty,{\rm P}}$, $Y_{\infty,{\rm G}}<Y_{\infty,{\rm P}}$ and $\tau_{\rm G}>\tau_{\rm P}$ tends to one as $\sigma\downarrow0$.
\end{corollary}
\begin{proof}
For $0<y\leq y_{*,{\rm G}}$ the strict profile comparison before \eqref{eq:lag} gives $\psi_{\rm G}(y)<\psi_{\rm P}(y)$. If $y_{m,{\rm G}}=0$, use $m_{*,{\rm P}}>i_0$ instead. Thus $m_{*,{\rm G}}<m_{*,{\rm P}}$ and $y_{*,{\rm G}}<y_{*,{\rm P}}$. Theorem~\ref{th:joint} yields
\[
 (M_\infty,Y_\infty,\tau/L_\sigma)
 \xrightarrow{\PP}(m_*,y_*,1/\alpha_*).
\]
The three deterministic gaps are strict. A union bound proves the assertion for any coupling. Boundedness gives convergence of both means, and \eqref{eq:lag} gives the quantile inequality.
\end{proof}

Corollary~\ref{cor:simultaneous} describes a smaller epidemic with a longer decline. Under any coupling, the gathering epidemic has the lower peak, the smaller final size and the later extinction, with probability tending to one. These comparisons concern the whole outbreak, and over a short horizon the ranking can differ. For gatherings satisfying \eqref{eq:reversalcond}, Proposition~\ref{prop:reversal} shows that the smaller expected all-time peak in \eqref{eq:simultaneous} coexists with a higher probability of a rapid crossing at the same start.

\subsection{How fast extinction decouples from final size}\label{sec:decouple}

Theorem~\ref{th:joint} makes extinction asymptotically independent of peak and final size, but at a fixed noise level some dependence remains, and two mechanisms point in opposite directions. An outbreak that infects more individuals leaves fewer susceptibles, so its prevalence declines faster and it should end sooner. Yet the transmission events that keep prevalence away from zero late in the outbreak also add to its final size. To weigh the two, we use an exact description of extinction. By the proof of Lemma~\ref{lem:extclock}, $\mathcal I_t=B_tI_t$ is a martingale with $\dd\langle\mathcal I\rangle_t=\mathcal I_t\dif U_t$. Run in the clock $U$, it is therefore a critical Feller diffusion, and $\tau$ is the time at which $U$ reaches the absorption time of this diffusion (Lemma~\ref{lem:feller}). The absorption time has distribution function $\exp(-2i_0/u)$ for every $\sigma$, so all departures from the Gumbel limit come from the clock. The clock depends on the susceptibles left at the end of the outbreak, whereas the Feller diffusion shares its noise with final size.

Write $\Delta_\sigma=(Y_\infty-y_*)/\sigma$ for the normalized final size, and recall that $V_Y=\operatorname{Var}[Z_Y]$. Set
\begin{equation}\label{eq:theta}
 \vartheta=\frac1{\alpha_*}\left(\beta V_Y-\frac{h_*}{d_*}\right).
\end{equation}
In the next theorem, we show that the dependence between extinction and final size is of order $\sigma L_\sigma$ with coefficient $\vartheta$, and we identify the following term, which is of order $\sigma$.

\begin{theorem}[Rate of decoupling]\label{th:decouple}
Fix a positive start and $x\in\mathbb R$, and let $f$ be three times continuously differentiable with bounded derivatives $f'$, $f''$ and $f'''$. As $\sigma\downarrow0$,
\begin{equation}\label{eq:decouple}
 \operatorname{Cov}\bigl(f(\Delta_\sigma),\ind_{\{\alpha_*\tau-L_\sigma\leq x\}}\bigr)
 =\sigma\,\Lambda'(x)\,\E[f'(Z_Y)]\bigl\{\vartheta(L_\sigma+x-1)+c_1\bigr\}+o(\sigma),
\end{equation}
where $c_1$ is the explicit constant given in Section~\secref{app:nextorder}, which depends on neither $\sigma$, $x$ nor $f$. Moreover, $\PP(\alpha_*\tau-L_\sigma\leq x)=\Lambda(x)+O(\sigma^2L_\sigma^3)$.
\end{theorem}

The proof is in Section~\secref{app:decouple}. It follows two processes along the path, the final size predicted from the current state and the probability of extinction by the given date if the clock $U$ evolved deterministically from that state. The second is a martingale up to an error of order $\sigma^2$ times a power of $L_\sigma$, so the covariance is the expected joint variation of the two processes. The two terms of $\vartheta$ in \eqref{eq:theta} correspond to the two mechanisms. A final size larger by $\sigma z$ leaves $\sigma z$ fewer susceptibles and raises the decay rate $\gamma-\beta s$ by $\beta\sigma z$. Over a decline of length $L_\sigma/\alpha_*$ this lowers the normalized extinction time $\alpha_*\tau-L_\sigma$ by $\beta\sigma zL_\sigma/\alpha_*$, which gives the term $\beta V_Y/\alpha_*$. For the second mechanism, transmission noise raises or lowers $\mathcal I_t$ and final size together. Late in the decline, each unit of calendar time adds the same amount $\sigma i_0h_*/d_*$ to the covariance of $\mathcal I_t$ and $\Delta_\sigma$. This covariance therefore also grows linearly with $L_\sigma$, and it gives the term $-h_*/(\alpha_*d_*)$, since a larger $\mathcal I_t$ delays extinction. The last assertion of Theorem~\ref{th:decouple} shows that the Gumbel approximation is much more accurate for $\tau$ alone than for its joint law with final size. Terms of order $\sigma$ disappear from the marginal law because the fluctuations of the clock have mean zero to this order, whereas the dependence on final size is of exact order $\sigma\log(1/\sigma)$ unless $\vartheta=0$.

For the models of Table~\ref{tab:benchmark}, $\vartheta$ equals $0.059$ for pairs, $0.035$ for E and $0.139$ for C, so depletion wins as $\sigma\downarrow0$. At realistic noise levels, however, the term with $\vartheta$ is not the dominant one. Taking $f(z)=z$ in \eqref{eq:decouple} gives
\begin{equation}\label{eq:nextorder}
 \frac{\operatorname{Cov}\bigl(\Delta_\sigma,\ind_{\{\alpha_*\tau-L_\sigma\leq x\}}\bigr)}{\sigma\Lambda'(x)}
 =\vartheta(L_\sigma+x-1)+c_1+o(1).
\end{equation}
The largest part of $c_1$, $-V_Y\partial_sh_0(s_*,0)/h_*$, reflects a third mechanism. A larger outbreak leaves fewer susceptibles and hence less transmission noise near extinction, which slows the Feller clock and delays extinction. Section~\secref{sec:simulation} compares \eqref{eq:nextorder} with simulations. For the three models $c_1$ lies between $-2.93$ and $-1.95$. At the asymptotic median the right-hand side of \eqref{eq:nextorder} therefore stays negative for populations below about $6\times10^8$ under C, and for far larger ones under pairs and E. Larger outbreaks thus tend to end later, although their final decline is faster. Together with Theorem~\ref{th:joint} and Corollary~\ref{cor:simultaneous}, this describes the three outcomes on one path, including how far the duration of an outbreak still reflects its size at a given noise level.

\subsection{The same limits for the Markov chain}\label{sec:markov}

The diffusion \eqref{eq:SIR} keeps removals deterministic. We now show that the joint limit and the comparison with pairs hold for a finite population in which removals are random. Consider $n$ individuals. Gatherings occur at rate $n\lambda$, their attendees are drawn uniformly without replacement, and infections occur as in Section~\secref{sec:model}. Each infective is removed after an independent exponential time with mean $1/\gamma$. Initially $\lfloor ns_0\rfloor$ individuals are susceptible and $\lfloor ni_0\rfloor$ are infectious. Write $M^n_\infty$ for the largest proportion of infectives, $Y^n_\infty$ for the proportion removed after time zero and $\tau^n$ for the extinction time.

Only the last phase requires a new argument. When few infectives remain, two of them rarely attend the same gathering, so each acts on its own at the susceptible fraction $s_*$. Per infective, gatherings with $z\geq1$ infections then occur at rate $\nu_z=\lambda\lim_{i\downarrow0}\PP_{s_*,i}(Z=z)/i$, where $\sum_zz\nu_z=\beta s_*$. The number of infectives behaves like a subcritical branching process, whose survival probability to time $t$ from one particle is asymptotic to $\kappa_*e^{-\alpha_*t}$ with
\begin{equation}\label{eq:kolmogorov}
 \kappa_*=\exp\left\{-\int_0^1\left(\frac1v-\frac{\alpha_*}{\Gamma(v)}\right)\dif v\right\},\qquad
 \Gamma(v)=\gamma v-(1-v)\sum_{z}\nu_z\{1-(1-v)^z\}.
\end{equation}
For pairs $\kappa_*=\alpha_*/\gamma$. In the next theorem, we show that random removals increase the Gaussian variances and that the constant $\kappa_*$ of \eqref{eq:kolmogorov} replaces $2\alpha_*/h_*$ in the Gumbel law. The limits remain independent, and the mean extinction time is now finite.

\begin{theorem}[Joint law for the gathering chain]\label{th:chain}
For each fixed start $s_0,i_0>0$ and gathering mechanism, as $n\to\infty$,
\begin{equation}\label{eq:chainjoint}
 \bigl(\sqrt n(M^n_\infty-m_*),\ \sqrt n(Y^n_\infty-y_*),\ \alpha_*\tau^n-\log n\bigr)
 \ \Longrightarrow\ (Z^\circ_M,Z^\circ_Y,G^\circ).
\end{equation}
Here $(Z^\circ_M,Z^\circ_Y)$ is centered Gaussian with the covariance matrix $\mathbf\Sigma$ computed from $\bar\chi+\bar\varphi^2$ in place of $\bar\chi$. The variable $G^\circ$ is independent of it and has distribution function $\exp(-\kappa_*I_*e^{-x})$. Moreover $\E[M^n_\infty]\to m_*$, $\E[Y^n_\infty]\to y_*$ and
\begin{equation}\label{eq:chainmean}
 \E[\tau^n]=\frac1{\alpha_*}\bigl\{\log n+\E[G^\circ]\bigr\}+o(1),\qquad
 \E[G^\circ]=\log(\kappa_*I_*)+0.5772\ldots,
\end{equation}
where the last number is Euler's constant.
\end{theorem}

The proof is in Section~\secref{sec:chain}. It bounds the distance to the deterministic path uniformly in time, follows the chain until about $n^{3/4}$ infectives remain and then compares it from above and below with branching processes. The conditional probability of extinction by a given date converges to a constant at that switch, which gives the independence in \eqref{eq:chainjoint}. The additional term $\bar\varphi^2$ comes from the randomness of removals, because one more removal at level $y$ shifts final size as much as returning $\bar\varphi(y)$ infectives to the susceptible class, by the transport equation in the proof of Theorem~\ref{th:response}. In the next corollary, we show that the comparison with pairs persists and extends to the mean extinction time, and that dependence within gatherings acts on extinction through $\kappa_*$.

\begin{corollary}[Comparisons for the chain]\label{cor:chain}
\textup{(i)} Suppose $\PP(C\geq3)>0$ and $\beta s_0>\gamma$. For all sufficiently large $n$,
\[
 \E[M^n_{\infty,{\rm G}}]<\E[M^n_{\infty,{\rm P}}],\qquad
 \E[Y^n_{\infty,{\rm G}}]<\E[Y^n_{\infty,{\rm P}}],\qquad
 \E[\tau^n_{\rm G}]>\E[\tau^n_{\rm P}],
\]
and $\E[\tau^n_{\rm G}]-\E[\tau^n_{\rm P}]=(\alpha_{*,{\rm G}}^{-1}-\alpha_{*,{\rm P}}^{-1})\log n+O(1)$. Each fixed quantile of $\tau^n$ is also larger under {\rm G}, and under any coupling the probability of the three pathwise inequalities tends to one.

\textup{(ii)} Consider two dependence rules with the same intensity, size law and $p$. Suppose that at every gathering with one infective the number of infections under the second rule is larger in the convex order. Then $\kappa_{*,2}\leq\kappa_{*,1}$ and
\[
 \E[\tau^n_2]-\E[\tau^n_1]\longrightarrow\alpha_*^{-1}\log(\kappa_{*,2}/\kappa_{*,1})\leq0 ,
\]
with strict inequality if these numbers differ in law for some composition that occurs with positive probability.
\end{corollary}

In Corollary~\ref{cor:chain}(ii) the shared outcome gives the earliest extinction and the lower rule of Lemma~\ref{lem:extreme} the latest among all rules with the given marginals, since they have the largest and smallest counts in the convex order. In the family \eqref{eq:rho}, extinction comes earlier as $\rho$ increases. Random removals thus change the constants of Theorem~\ref{th:joint} but not the comparisons. The smaller epidemic with a longer decline of Corollary~\ref{cor:simultaneous} describes finite populations too, where it holds for the expectations of all three outcomes. The exact comparisons of Sections~\secref{sec:comparison}--\secref{sec:final} remain specific to a resource that decreases at a rate (Section~\secref{app:deterministic}).

\section{Numerical comparisons}\label{sec:numbers}

In this section we examine whether the reversals in Section~\secref{sec:dependence} and the simultaneous comparison in Corollary~\ref{cor:simultaneous} hold at specified noise levels. We compare the rigorous bounds in Tables~\ref{tab:bounds} and~\ref{tab:benchmark} with the predictions of the theory and evaluate the joint limit at fixed incidence. Finally, we simulate the diffusion and the Markov chain for populations of several hundred to several tens of thousands. Throughout, $\gamma=1$ and $s_0+i_0=1$.

\subsection{Two reversals at fixed noise}

Proposition~\ref{prop:reversal} and Theorem~\ref{th:fixeddrift} predict reversals for sufficiently small noise. To verify them at fixed $\sigma$, we use \eqref{eq:bracket} from Section~\secref{app:crossing} with target $h=i_0+d$ and auxiliary level $i_0-w$ to bound the effect of paths that fall and return. Both examples use $\beta=2$. For the comparison of pairs and triples take
\[
  i_0=0.4,\quad p=0.9,\quad \sigma=0.02,\quad
  d=0.0004,\quad w=0.01 .
\]
For pairs as in \eqref{eq:pair} and triples as in \eqref{eq:triple} with $\rho=0.5$, the initial drifts are $0.08$ and $-0.0064$, respectively, while $H$ equals $0.48$ and $0.6672$. Thus the drift favors pairs and the variance favors rapid crossings under triples.

To isolate the effect of variance, we next compare two triple laws with
\[
  i_0=0.1,\quad p=0.1,\quad \sigma=0.005,\quad
  d=0.00025,\quad w=0.001 .
\]
Independent outcomes ($\rho=0$) and a shared outcome ($\rho=1$) give the same initial drift $b_0=0.0791$. We place the deadlines on either side of $d/b_0\simeq0.00316$, as suggested by Theorem~\ref{th:fixeddrift}.

\begin{table}[!ht]
\centering
\caption{Guaranteed bounds on the probability that prevalence reaches the target $h$ by the deadline $T$. In the first comparison Model~1 is pairs and Model~2 is triples. In the second, both models are triples with the same incidence, and infections within a gathering are independent in Model~1 and shared in Model~2. The last column names the model with the higher probability.}\label{tab:bounds}
\setlength{\tabcolsep}{5pt}
\begin{tabular}{@{}lcccl@{}}
\hline
Comparison & $T$ & Model 1 & Model 2 & More likely\\
\hline
Pairs and triples & $0.0004$ & $[0.167,0.184]$ & $[0.212,0.229]$ & Triples\\
$h=0.4004$ & $0.008$ & $[0.845,0.872]$ & $[0.769,0.791]$ & Pairs\\[3pt]
Independent and shared & $0.002$ & $[0.222,0.247]$ & $[0.319,0.343]$ & Shared\\
$h=0.10025$ & $0.00625$ & $[0.945,0.958]$ & $[0.912,0.927]$ & Independent\\
\hline
\end{tabular}
\end{table}

\begin{figure}[!ht]
\centering
\includegraphics[width=\linewidth]{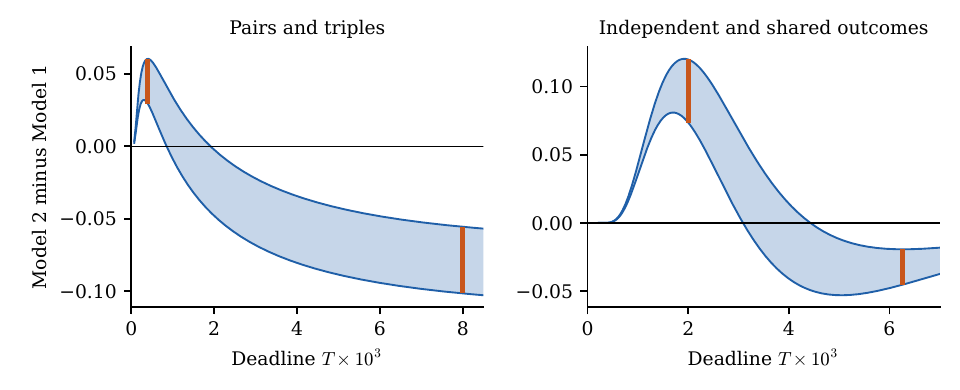}
\caption{Bounds on the difference between the peak probabilities in Table~\ref{tab:bounds}, Model~2 minus Model~1. Vertical bars indicate the two deadlines in each comparison. A shaded interval lying entirely above or below zero determines the sign. Where the interval contains zero the bounds leave the sign unresolved.}\label{fig:bounds}
\end{figure}

Each interval in Table~\ref{tab:bounds} is certain to contain the corresponding probability, since it is computed with outward rounding in Section~\secref{app:arithmetic}. When the two intervals in a row are disjoint, the model with the higher interval is therefore more likely to reach the target by that deadline. This is the case in all four rows, and in both comparisons the ranking changes between the two deadlines.

In the first comparison, prevalence starts at $40\%$ and must rise by $d=0.0004$. By $T=0.0004$ the drift of pairs adds only about $0.00003$, so reaching the target requires a favorable fluctuation, and triples have the larger variance. They reach it with probability at least $0.212$, against at most $0.184$ for pairs. By $T=0.008$ the drift of pairs adds about $0.0006$, more than the required rise, whereas the drift of triples is negative. Pairs now reach the target with probability at least $0.845$, against at most $0.791$ for triples.

In the second comparison the drifts agree, so only the variance matters. At $T=0.002$ the deterministic path is still below the target. A crossing requires an upward fluctuation, which is more likely under shared outcomes. At $T=0.00625$ the deterministic path has passed the target. Now a miss requires a downward fluctuation, which is again more likely under shared outcomes, so their crossing probability is the lower one. Dependence within gatherings can thus raise the risk of exceeding a level early and lower the risk of exceeding it by a later date. Figure~\ref{fig:bounds} extends the comparison to all deadlines in the plotted range and shows where the bounds leave the ranking undecided.

\subsection{A common comparison of severity and duration}

To test Corollary~\ref{cor:simultaneous} at a fixed noise level, we compare pairs with both extremes of dependence in Lemma~\ref{lem:extreme}. Take triples with $p=1/2$. When two susceptibles meet one infective, rule E infects exactly one chosen uniformly and rule C gives both a common outcome. Both preserve the individual risks. Thus
\[
 F=\beta si(1-i/4),\qquad H=F+\beta\eta s^2 i,\qquad
 \eta=0\ \text{for E},\qquad \eta=1\ \text{for C}.
\]
We use $\beta=2$, $\sigma=10^{-4}$ and $(s_0,i_0)=(0.75,0.25)$. Since $H_{\rm E}=F$ and $H_{\rm C}=F+2s^2i$, Theorem~\ref{th:pair} gives uniform pairwise dominance of the running maximum only over E. For example, the probability of reaching $27\%$ by time $1$ and $29\%$ by time $2$ is no larger under E than under pairs, at any common positive noise level. At this start, however, both triple laws give much smaller probabilities of reaching $29\%$ by time $2$.

The bounds in Table~\ref{tab:benchmark}, derived in Section~\secref{app:certify}, place the expected all-time peak and mean final size for both triple laws at least $1.1$ and $1.3$ percentage points below the pairwise values, respectively. Yet the median extinction time $Q(1/2)$ is at least $0.4$ time units later. The bounds on peak and final size coincide for E and C because the two rules share the same deterministic path, and at this noise level dependence has a visible effect only on extinction.

\begin{table}[!ht]
\centering
\caption{Bounds at $\sigma=10^{-4}$ for pairs (P), triples with mutually exclusive infections (E) and triples with a shared outcome (C). The first row concerns all starts, levels and finite deadlines. The remaining rows use $(s_0,i_0)=(0.75,0.25)$.}\label{tab:benchmark}
\begin{tabular}{@{}lccc@{}}
\hline
Quantity & P & E & C\\
\hline
Pairs dominate uniformly & Equality & Yes & No\\
$P(2,0.29)$ & $[0.99995,1]$ & $[0,0.00005]$ & $[0,0.00005]$\\
$\E[M_\infty]$ & $[0.296,0.299]$ & $[0.282,0.285]$ & $[0.282,0.285]$\\
$\E[Y_\infty]$ & $[0.866,0.870]$ & $[0.849,0.853]$ & $[0.849,0.853]$\\
$\PP(\tau\leq28.5)$ & $[0.551,0.621]$ & $[0.300,0.389]$ & $[0.350,0.440]$\\
$Q(1/2)$ & $[27.9,28.3]$ & $[28.9,29.3]$ & $[28.7,29.1]$\\
\hline
\end{tabular}
\end{table}

To assess the accuracy of the duration approximation, we evaluate \eqref{eq:quant} using \eqref{eq:amplitude}. The medians $28.144$, $29.119$ and $28.921$ for P, E and C lie within the respective bounds. At $t=28.5$ the Gumbel probabilities are $0.5867$, $0.3428$ and $0.3938$. The approximate median under C precedes that under E by $0.1975$, but their overlapping finite-noise bounds leave the order open.

\begin{figure}[!ht]
\centering
\includegraphics[width=\linewidth]{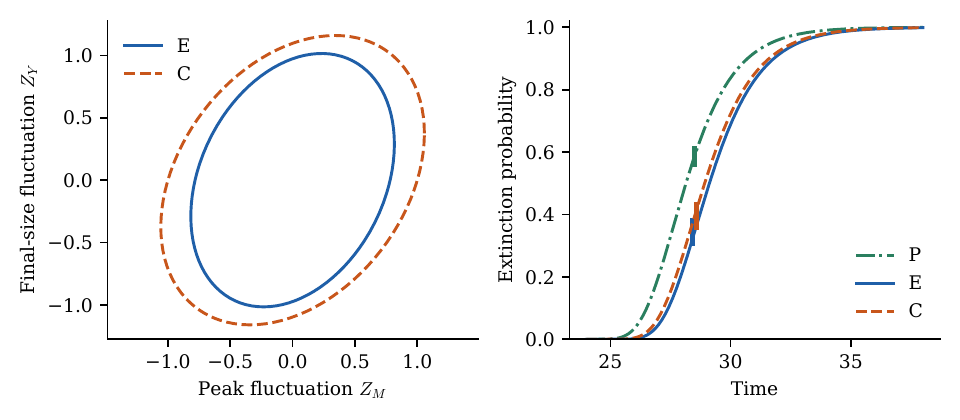}
\caption{Models from Table~\ref{tab:benchmark}. Left, ellipses containing $90\%$ of the bivariate Gaussian limit for exclusive (E) and shared (C) infections. Right, Gumbel approximations at $\sigma=10^{-4}$ with vertical bars giving the finite-noise bounds at time $28.5$. P denotes pairs.}\label{fig:joint}
\end{figure}

The left panel of Figure~\ref{fig:joint} shows how dependence acts at fixed incidence. Rules E and C have the same deterministic size $y_*\simeq0.85120$ but different limiting standard deviations $\sqrt{V_Y}$ in \eqref{eq:response}, namely $0.47333$ and $0.54053$. At $y_*-0.5\sigma$ the limiting CDFs are $0.1454$ and $0.1775$, and at $y_*+0.5\sigma$ the ranking reverses, as Theorem~\ref{th:response} predicts. The coefficients $y_2$ of $\sigma^2$ in \eqref{eq:response} are $-0.511$ under E and $-0.660$ under C, so the wider spread under C comes with the smaller mean.

Combining these fluctuations with extinction, we evaluate joint probabilities at each model's own asymptotic median, so that the extinction factor in \eqref{eq:orthant} is always $1/2$. The limiting peak and size correlations are $0.3271$, $0.2853$ and $0.3235$ for P, E and C (Figure~\ref{fig:joint}). The probabilities of exceeding both deterministic severity levels and ending by the corresponding median tend to $0.1515$, $0.1480$ and $0.1512$. Independence of all three coordinates would give $0.125$.

\subsection{Simulation at moderate population sizes}\label{sec:simulation}

The limits of Sections~\secref{sec:duration} and~\secref{sec:joint} concern $\sigma\downarrow0$, whereas $\sigma=n^{-1/2}$ for a population of $n$ individuals. To test them for populations of several hundred to several tens of thousands, we simulated \eqref{eq:SIR} for the three models of Table~\ref{tab:benchmark} at noise levels between $0.005$ and $0.04$. Section~\secref{app:simulation} describes the scheme and gives the results in detail. The Gumbel approximation is accurate throughout, since the probability of extinction by the asymptotic median differs from $1/2$ by at most $0.005$. The normalized covariance on the left of \eqref{eq:nextorder} is negative in every case and follows the two-term prediction within about two standard errors, whereas the leading term $\vartheta(L_\sigma+x-1)$ alone has the wrong sign. For example, under C at $\sigma=0.01$ the simulated value is $-1.50\pm0.04$, the prediction is $-1.53$ and the leading term alone is $1.40$. The correlation between final size and extinction by the median is about $-0.1$ at $\sigma=0.04$ and $-0.02$ at $\sigma=0.01$. Asymptotic independence is therefore a good approximation at these population sizes, but the sign of the remaining dependence is set by the term of order $\sigma$.

We next simulate the Markov chain of Section~\secref{sec:markov} for the same three models (Section~\secref{app:chainsim}). Table~\ref{tab:chain} shows that \eqref{eq:chainmean} predicts the mean extinction time within $0.007$ already for $n=400$. The branching constant $\kappa_*$ is essential here. Near extinction the diffusion with removal noise added has the constant $2\alpha_*/(h_*+\gamma)$ instead, which would shift the predicted means by about $0.6$. Already for $n=400$ both triple laws have a lower mean peak, a smaller mean final size and a longer mean duration than pairs, as Corollary~\ref{cor:chain} predicts for large $n$. The correlation between final size and extinction by the asymptotic median is negative and close to its value in the diffusion at $\sigma=n^{-1/2}$. Larger outbreaks thus tend to end later in the chain as well.

\begin{table}[!ht]
\centering
\caption{Simulation of the Markov chain for the models of Table~\ref{tab:benchmark}, with $5\times10^5$ to $10^6$ paths for $n\leq1600$ and $10^5$ for $n=10^4$. The prediction is \eqref{eq:chainmean} without its remainder. The standard errors of the mean extinction times are at most $0.003$ for $n\leq1600$ and $0.006$ for $n=10^4$. The last column is the correlation between $Y^n_\infty$ and the indicator of extinction by the asymptotic median.}\label{tab:chain}
\begin{tabular}{@{}lcccccc@{}}
\hline
Model & $n$ & $\E[M^n_\infty]$ & $\E[Y^n_\infty]$ & $\E[\tau^n]$ & Prediction & Correlation\\
\hline
P & $400$ & $0.319$ & $0.866$ & $8.778$ & $8.781$ & $-0.114$\\
P & $1600$ & $0.306$ & $0.867$ & $10.660$ & $10.666$ & $-0.060$\\
P & $10^4$ & $0.300$ & $0.868$ & $13.161$ & $13.158$ & $-0.026$\\[3pt]
E & $400$ & $0.305$ & $0.849$ & $9.005$ & $9.011$ & $-0.139$\\
E & $1600$ & $0.293$ & $0.851$ & $10.981$ & $10.985$ & $-0.077$\\
E & $10^4$ & $0.286$ & $0.851$ & $13.599$ & $13.594$ & $-0.034$\\[3pt]
C & $400$ & $0.309$ & $0.849$ & $8.987$ & $8.994$ & $-0.115$\\
C & $1600$ & $0.294$ & $0.851$ & $10.972$ & $10.967$ & $-0.060$\\
C & $10^4$ & $0.287$ & $0.851$ & $13.580$ & $13.576$ & $-0.026$\\
\hline
\end{tabular}
\end{table}

The numerical examples thus confirm the main comparisons at fixed noise levels and in finite populations. Both deadline reversals of Section~\secref{sec:dependence} are established by disjoint bounds at the stated noise levels (Table~\ref{tab:bounds}). At $\sigma=10^{-4}$, both triple laws have a lower expected peak and a smaller mean final size than pairs but a later median extinction time (Table~\ref{tab:benchmark}), as Corollary~\ref{cor:simultaneous} predicts, and the Gumbel approximation places each median within its bounds. One difference remains too small to resolve, since the finite-noise bounds leave the medians under E and C unordered. Simulations at noise levels between $0.005$ and $0.04$ confirm the Gumbel approximation and the two-term expansion \eqref{eq:nextorder} of the dependence between extinction and final size, and simulations of the Markov chain confirm the mean extinction time \eqref{eq:chainmean} from a few hundred individuals on.

\section{Conclusions}\label{sec:conclusions}

Measuring time by the consumption of a decreasing resource gives both exact comparisons at a fixed noise level and estimates that hold over the whole outbreak as the noise vanishes. For diffusions with a decreasing resource and monotonicity in one system, three conditions are equivalent: three pointwise inequalities on the coefficients, the order of upper exit probabilities over all bands and limits, and the joint stochastic order of passage time and resource use. The comparison remains valid when a process arrives at the next stage with more resource left and when the coefficients of the dominated process depend on its whole past. This gives a single coupling across levels and makes the dominating system optimal among all such competitors. In the epidemic, ordering expected peaks for every start and deadline is already enough to order the entire running maximum for gatherings versus pairs. The comparison of mean final sizes requires no variance restriction. At matched transmission near zero prevalence, allowing gatherings of three or more individuals strictly reduces expected final size at every positive noise level, and no adaptive mechanism exceeds the pairwise value.

The joint limit identifies how fluctuations at different stages of the epidemic contribute to its outcomes. Only fluctuations accumulated up to the deterministic peak contribute to the limiting covariance of peak prevalence and final size. Their joint Gaussian limit is independent of the Gumbel limit for normalized extinction time. This independence sets in slowly, at rate $\sigma\log(1/\sigma)$, because the depletion of susceptibles and the noise shared by late prevalence and final size act over the whole decline. At realistic population sizes a further effect of order $\sigma$ dominates, and larger outbreaks tend to end later. When the pairwise epidemic initially grows, gatherings reduce expected peak prevalence yet delay each fixed extinction quantile for sufficiently small noise. The larger proportion of susceptibles remaining at the deterministic endpoint accounts for the slower decline in prevalence.

All comparisons between gatherings and pairs are made at a common $\beta$. They concern two epidemics with the same early growth and should not be read as a recommendation in favor of larger gatherings, which would raise $\beta$ if they took place as often as smaller ones. Their implication is for prediction. A value of $\beta$ estimated from the early phase does not determine the later course of an epidemic, because the way contacts are grouped into gatherings also affects its peak, final size, duration and variability.

The joint limit and the comparison with pairs also hold for the Markov chain with random removals, where larger gatherings increase even the mean extinction time in large populations. In the chain, however, infections arrive in jumps, and with random removal noise the combined proportion of susceptible and infectious individuals is no longer a resource that decreases at a rate, so the comparison theorem does not apply. We leave open whether pairs also maximize the peak under the variance criterion, and the expected final size, in every finite population.

\section*{Declarations}

\noindent\textbf{Competing interests.} The author declares no competing interests.

\noindent\textbf{Funding.} This research received no specific grant from any funding agency.

\noindent\textbf{Data and code availability.} The numerical examples in Section~\secref{sec:numbers} use the stated model parameters and require no empirical data. The ancillary files contain the programs that reproduce the tables, the figures and the simulations.

\clearpage
\setcounter{section}{0}
\renewcommand{\thesection}{\Alph{section}}
\renewcommand{\theHsection}{L\Alph{section}}
\counterwithin{equation}{section}
\renewcommand{\theHequation}{L\Alph{section}.\arabic{equation}}

\section{\texorpdfstring{Proof of Theorem~\ref{th:comparison}}{Proof of Theorem 3.1}}\label{app:comparison}

This section proves Theorem~\ref{th:comparison} and the facts used in the proof of Theorem~\ref{th:records}. To prove necessity we let the two endpoints approach the start. Sufficiency requires a joint comparison of the time and resource used at an upper exit. We let the reward for the resource depend on the number of arrivals of an independent Poisson process before the hit. Sections~\secref{app:clock} and~\secref{app:monotone} establish the three monotonicity properties of these rewards in the reference system. Section~\secref{app:equivalence} then compares them with a competitor whose coefficients may depend on its whole past, as needed for Theorem~\ref{th:records}, and passes to arbitrary monotone tests. Section~\secref{app:counter} shows that the monotonicity assumption cannot be dropped.

\subsection{Local exit probabilities}\label{app:local}

In a single system write $\mathcal L=b\,\partial_x+\tfrac12a\,\partial_{xx}-k\,\partial_z$ for the generator in the interior. Brownian scaling suggests a time horizon of order $\eps^2$ for a displacement of size $\eps$.

For $0<\eps<\min(x,z-x)$ write $V^\eps(T,U)$ for \eqref{eq:V} in a single system with endpoints $x\pm\eps$. The reference probability for both limits is
\[
  P_0(v)=\tfrac12\PP\left(\sup_{0\leq u\leq v}|W_u|\geq1\right),
\]
where $W$ is standard Brownian motion. By symmetry, $P_0(v)$ is the probability that $W$ leaves $(-1,1)$ through $1$ by time $v$. It is strictly increasing since, for $0<u<v$, Brownian motion can stay in $(-1/2,1/2)$ up to $u$ and cross $1$ before $v$ with positive probability.

\pagebreak[3] To prove necessity in Theorem~\ref{th:comparison}, we must isolate each coefficient. In the next proposition, we show that shrinking bands recover $a$ under a deadline of order $\eps^2$, $D$ under a resource allowance of order $\eps^2$, and $r$ from the first-order correction to the exit probability $1/2$.

\begin{proposition}[Local exit probabilities]\label{lem:local}
At any fixed start in $\Dt$, evaluate $a,D,r$ at $(z,x)$. For $t,u>0$ and fixed $T\in(0,\infty]$, as $\eps\downarrow0$,
\begin{align}
 V^\eps(t\eps^2,\infty)&\longrightarrow P_0(at),&
 V^\eps(T,u\eps^2)&\longrightarrow P_0(Du),\label{eq:localclock}\\
 V^\eps(T,\infty)&=\tfrac12+\tfrac{\eps}{2}r+o(\eps).
                                                   \label{eq:localdrift}
\end{align}
For the ordinary peak with level $x+\eps$ and deadline $t\eps^2$ the limit is $2\{1-\Phi(1/\sqrt{at})\}$, where $\Phi$ is the standard normal distribution function.
\end{proposition}
\begin{proof}
Write $a_0=a(z,x)$, $b_0=b(z,x)$ and $k_0=k(z,x)$. Stop at the first exit $\xi$ from a small compact neighborhood of $(z,x)$ in $\Dt$, taken relative to the upper edge if $z=z_*$. In this neighborhood $a$ and $k$ are bounded away from zero. For $q=\eps^2v_0$ with $v_0>0$ fixed, boundedness of the coefficients and the martingale maximal inequality give
\begin{align*}
 \sup_{t\leq q}|A_{t\wedge\xi}-z|&\leq Cq,\\
 \E\left[\sup_{t\leq q}|X_{t\wedge\xi}-x|^2\right]
 &\leq 2q^2\sup |b|^2+8q\sup a=O(\eps^2).
\end{align*}
Here $C$ denotes a finite local bound that may change from line to line. In particular $\PP(\xi\leq q)\to0$ as $\eps\downarrow0$. Since $\sqrt a$ is Lipschitz on this neighborhood, replacing it by its initial value produces an error satisfying
\[
 \E\left[\sup_{t\leq q}\left|\int_0^{t\wedge\xi}
 \bigl(\sqrt{a(A_s,X_s)}-\sqrt{a_0}\bigr)\dif W_s\right|^2\right]
 \leq C\int_0^q(s^2+s)\dif s=O(\eps^4).
\]
The drift over this interval is $O(\eps^2)$. For the resource, the error after division by $\eps^2$ is at most $v_0\sup_{s\leq q\wedge\xi}|k(A_s,X_s)-k_0|$ before the stop. This tends to zero in probability. Removing the stop therefore gives
\[
 \sup_{v\leq v_0}\left\{
 \left|\frac{X_{\eps^2 v}-x}{\eps}-\sqrt{a(z,x)}\frac{W_{\eps^2v}}{\eps}\right|
 +\left|\frac{z-A_{\eps^2v}}{\eps^2}-k(z,x)v\right|\right\}
 \xrightarrow{\PP}0.
\]
By Brownian scaling, the limiting path and the resource used at time $v$ are $\sqrt{a_0}W_v$ and $k_0v$. Almost surely, Brownian motion crosses the endpoint immediately after hitting it, and its exit time has no atom at a fixed positive time. Hence the exit side and the deadline test pass to the limit. Symmetry gives $P_0(a_0t)$ for the two-sided exit, while reflection at the upper level alone gives the stated peak limit.

For the resource constraint, take $v_0>u/k_0$. With probability tending to one the rescaled time of consuming $u\eps^2$ lies between $u/k_0-\delta$ and $u/k_0+\delta$ for any sufficiently small fixed $\delta>0$. Also $\eps^2v_0<T$ for small $\eps$. Bounding the exit probability by the two calendar-time comparisons and letting $\delta\downarrow0$ gives $P_0(a_0u/k_0)=P_0(Du)$.

For \eqref{eq:localdrift} the leading probability $1/2$ does not distinguish the drifts. We retain the first correction. Let $\tau_\eps$ be the band exit time capped at $t_0\in(0,T)$, chosen small enough that the path stays in the neighborhood while in the band up to $t_0$. With the starting point $x$ fixed, set $f(y)=(y-x)^2$. On this band the generator $\mathcal L=b\partial_y+(a/2)\partial_{yy}-k\partial_z$ satisfies $\mathcal L f=a+2(y-x)b\geq c_0>0$ for small $\eps$. Applying It\^o's formula between $s\wedge\tau_\eps$ and $\tau_\eps$ gives
\[
 c_0\E[(\tau_\eps-s)^+\mid\mathcal F_s]
 \leq \E[f(X_{\tau_\eps})-f(X_{s\wedge\tau_\eps})\mid\mathcal F_s]
 \leq \eps^2\ind_{\{s<\tau_\eps\}}.
\]
Take $s=0$ for the first moment. For the second, integrate in $s$ and use $\tau_\eps^2=2\int_0^\infty(\tau_\eps-s)^+\dif s$. We obtain
\[
\E[\tau_\eps]\leq\eps^2/c_0,\qquad
 \E[\tau_\eps^2]\leq 2(\eps^2/c_0)\E[\tau_\eps]\leq 2\eps^4/c_0^2 .
\]
Thus $\PP(\tau_\eps=t_0)\leq\E[\tau_\eps^2]/t_0^2=O(\eps^4)$. Off this event the squared displacement is $\eps^2$ and the signed displacement is $\eps$ or $-\eps$ according to the exit side. Replacing the capped exit by the exit test at $T$ therefore costs at most $O(\eps^6)$ and $O(\eps^5)$ in the respective expectations. Before $\tau_\eps$, each coefficient differs from its initial value by at most $C(\eps+s)$ at time $s$. Applying It\^o's formula to both displacements gives
\begin{align*}
\eps^2+O(\eps^6)&=a_0\E[\tau_\eps]+O(\eps\E[\tau_\eps]+\E[\tau_\eps^2]),\\
 \eps\{2V^\eps(T,\infty)-1\}&=b_0\E[\tau_\eps]+O(\eps\E[\tau_\eps]+\E[\tau_\eps^2]+\eps^5).
\end{align*}
The first identity yields $\E[\tau_\eps]=\eps^2/a_0+O(\eps^3)$. Inserting this in the second gives $2V^\eps(T,\infty)-1=\eps b_0/a_0+O(\eps^2)$, as required.
\end{proof}

Proposition~\ref{lem:local} tests each inequality in \eqref{eq:cond} separately and requires no monotonicity assumption. Its last statement concerns an ordinary peak, with no lower barrier, and recovers the variance rate alone. This gives the necessity argument in Theorem~\ref{th:pair}.

\subsection{Resource time and rewards at Poisson stages}\label{app:clock}

For sufficiency we compare paths that have used the same amount of resource, so we measure time by resource consumed. This clock and the transformed coefficients are well behaved only on compact subsets of $\Dt$, so we first stop each path before it can reach the boundary $X=A$. Fix $h<z_c<z$ and set
\[
  \tau_{\QQ}=\inf\{t\geq0:X_t\notin(\ell,h)\ \text{or}\ A_t\leq z_c\},
  \qquad \QQ=[z_c,z_*]\times[\ell,h].
\]
Since $\QQ$ is a compact subset of $\Dt$, we have $\min_{\QQ}k>0$ and $\tau_{\QQ}\leq(z_*-z_c)/\min_{\QQ}k$. Hence the clock
\[
           u(t)=z-A_t=\int_0^t k(A_v,X_v)\dif v
\]
is strictly increasing on $[0,\tau_{\QQ}]$. For $0\leq u\leq u(\tau_{\QQ})$, write $t(u)$ for its inverse and set $\widetilde X_u=X_{t(u)}$. A change of time in the stochastic integral gives
\begin{equation}\label{eq:time}
 \begin{aligned}
 \dd \widetilde X_u&=(Dr)(z-u,\widetilde X_u)\dif u+\sqrt{D(z-u,\widetilde X_u)}\dif\widetilde W_u,\\
 t(u)&=\int_0^u \frac{\dd v}{k(z-v,\widetilde X_v)} .
 \end{aligned}
\end{equation}
Indeed, put $\widetilde W_u=\int_0^{t(u)}\sqrt{k(A_v,X_v)}\dif W_v$. Its quadratic variation is $u$ up to the stop, so the martingale time change \cite{RY} gives a Brownian motion up to that time. In the new clock $\dd t=\dd u/k$, so the drift becomes $b/k=Dr$ and the variance rate $a/k=D$. Both systems now have $z-u$ left. The inverse clocks in \eqref{eq:time} record how much calendar time each has used.

A fixed upper-exit reward multiplied by a deadline indicator tests only a restricted class of functions of the two costs. We use a Poisson process $\Pi$ of rate $\alpha>0$, independent of the diffusion, to let the reward for the resource depend on the elapsed time. With $n$ stages available, there are $(n-\Pi_t)^+$ left at time $t$. The time of the $n$th arrival is an Erlang deadline, as in the approximation of finite-horizon ruin probabilities~\cite{AAU}.

Let $g_0=0$ and let $g_1,g_2,\ldots$ be smooth nondecreasing functions on $[z_c,z_*]$, zero near $z_c$, with $0\leq g_1\leq g_2\leq\cdots\leq1$. We index stages by $n$ throughout. An earlier hit leaves at least as many stages and can only increase the reward at a fixed remaining resource. In Lemma~\ref{lem:equation} we derive the recursion for this reward and show how the consumption rate controls its dependence on the initial position.

\begin{lemma}\label{lem:equation}
Set $v_0=0$ and, for $n\geq1$, put
\[
 v_n(z,x)=\E_{z,x}\!\left[
   \ind_{\{X_{\tau_{\QQ}}=h\}}\,
   g_{(n-\Pi_{\tau_{\QQ}})^+}(A_{\tau_{\QQ}})\right].
\]
Then $v_n$ solves the parabolic equation
\begin{equation}\label{eq:rec}
 (v_n)_z=Dr\,(v_n)_x+\tfrac12D(v_n)_{xx}
                         -\frac{\alpha}{k}(v_n-v_{n-1})
\end{equation}
on $\QQ$, with $v_n(z_c,x)=v_n(z,\ell)=0$ and $v_n(z,h)=g_n(z)$. The functions are smooth and $v_n\geq v_{n-1}$. If $k(z,\cdot)$ is nondecreasing, then $(v_n)_x\geq0$.
\end{lemma}
\begin{proof}
Solve \eqref{eq:rec} successively in $n$, treating $z$ as the time variable. Since $\min_{\QQ}D>0$, uniformly parabolic Dirichlet theory \cite[Chapter~IV, Section~5]{LSU} applies. At each step the known source is $\alpha v_{n-1}/k$. The boundary data vanish near $z_c$, so the solutions also vanish there by induction and the corner conditions hold at every step.

To identify the solution, multiply \eqref{eq:rec} by $k$, obtaining $\mathcal L v_n=\alpha(v_n-v_{n-1})$. The downward jumps of the stage count contribute $\alpha(v_{n-1}-v_n)$ to the joint generator at stage $n\geq1$. The sum vanishes, also at stage zero since $v_0=0$. Thus $v_{(n-\Pi_t)^+}(A_t,X_t)$ stopped at $\tau_{\QQ}$ is a bounded martingale. Optional sampling and the boundary data give the stated expectation. Using the same $\Pi$ and the same diffusion for two consecutive stage counts gives $v_n\geq v_{n-1}$.

Finally drive \eqref{eq:time} from $x_1<x_2$ with the same $\widetilde W$. The paths cannot cross before either exits, since pathwise uniqueness makes them agree from their first meeting. Write $\widetilde X^{(j)}$ for the path from $x_j$ and $t_j$ for its inverse clock. If the lower path reaches $h$ after consuming $u_1$ units of resource, the upper path cannot have exited through $\ell$ and must reach $h$ at some $u_2\leq u_1$. As $k(z,\cdot)$ is nondecreasing,
\[
 t_2(u_2)=\int_0^{u_2}\frac{\dif v}{k(z-v,\widetilde X^{(2)}_v)}
 \leq\int_0^{u_2}\frac{\dif v}{k(z-v,\widetilde X^{(1)}_v)}
 \leq t_1(u_1).
\]
Using a common independent $\Pi$, we have $\Pi_{t_2(u_2)}\leq\Pi_{t_1(u_1)}$ and $z-u_2\geq z-u_1$. Both comparisons favor the higher path. If the lower path fails, its reward is zero. Taking expectations gives the monotonicity in $x$.
\end{proof}

Lemma~\ref{lem:equation} gives two of the three signs needed in the comparison identity \eqref{eq:identity}. The sign of $(v_n)_x$ controls the term involving $r$, and that of $v_n-v_{n-1}$ controls the term involving $a$. The term involving $D$ requires one further sign, that of the derivative with respect to the remaining resource.

\subsection{Monotonicity in the remaining resource}\label{app:monotone}

More initial resource relaxes the resource constraint, but it also changes the coefficients along the whole path, and these changes could in principle lower the reward. In the next lemma, we use \eqref{eq:rec} to prove that under the monotonicity assumptions on the reference system, increasing $z$ cannot lower the expected reward.
\begin{lemma}\label{lem:monotone}
For any stage count $n$, if $k_x\geq0$, $a_z\geq0$ and $r_z\geq0$ on $\QQ$, then $(v_n)_z\geq0$ there.
\end{lemma}
\begin{proof}
Put $w_n=(v_n)_z$ and $q=\alpha/k$. Differentiation of \eqref{eq:rec} gives
\begin{align*}
 (w_n)_z={}&Dr\,(w_n)_x+\tfrac12D(w_n)_{xx}-q(w_n-w_{n-1})\\
            &+(Dr)_z(v_n)_x+\tfrac12D_z(v_n)_{xx}-q_z(v_n-v_{n-1}) .
\end{align*}
The term involving $(v_n)_{xx}$ has no known sign. By \eqref{eq:rec},
\[
 \tfrac12D_z(v_n)_{xx}=\frac{D_z}{D}
       \bigl\{w_n-Dr\,(v_n)_x+q(v_n-v_{n-1})\bigr\}.
\]
Since $D/q=a/\alpha$,
\[
 (Dr)_z-rD_z=Dr_z,\qquad qD_z/D-q_z=q\,a_z/a .
\]
Substitution yields
\begin{align*}
 (w_n)_z={}&Dr\,(w_n)_x+\tfrac12 D(w_n)_{xx}
       +\left(\frac{D_z}{D}-q\right)w_n+q w_{n-1}\\
       &+D r_z(v_n)_x+q\frac{a_z}{a}(v_n-v_{n-1}) .
\end{align*}
Assume $w_{n-1}\geq0$, starting with $w_0=0$. Lemma~\ref{lem:equation} gives $(v_n)_x\geq0$ and $v_n\geq v_{n-1}$, so all source terms are nonnegative. At $z=z_c$ we have $w_n=0$ because $v_n$ vanishes near $z_c$. Differentiating the lateral data gives $w_n(z,\ell)=0$ and $w_n(z,h)=g_n'(z)\geq0$. For a constant $C>\sup_{\QQ}(D_z/D-q)$ the equation for $e^{-C(z-z_c)}w_n$ has strictly negative zeroth-order coefficient. The parabolic minimum principle now gives $w_n\geq0$, completing the induction.
\end{proof}

Lemma~\ref{lem:monotone} supplies the last sign needed in \eqref{eq:identity}. Since $D_z$ cancels from the source terms in its proof, the variance per unit consumed need not be monotone in the remaining resource. This is why Theorem~\ref{th:comparison} imposes monotonicity on $a$ and $r$ but not on $D$.

\subsection{Necessity and sufficiency}\label{app:equivalence}

Lemmas~\ref{lem:equation} and~\ref{lem:monotone} concern the reference system alone. We now evaluate its expected reward along the path of a competitor $(X',A')$ in the sense of Section~\secref{sec:records}, with adapted coefficients $a'_t$, $b'_t$, $k'_t$ and filtration $(\mathcal F'_t)$. The reference system is the system $m$ of Theorem~\ref{th:comparison}, and we omit its index. In the next lemma, we show that the pointwise inequalities \eqref{eq:adapted} make the reward a supermartingale along the competitor, whatever its past.

\begin{lemma}\label{lem:competitor}
Let the reference system satisfy the monotonicity assumptions of Theorem~\ref{th:comparison} and let $v_n$ be the functions of Lemma~\ref{lem:equation} for it. Let $\varrho$ be a stopping time of the competitor and $\Pi$ a Poisson process of rate $\alpha$ independent of the competitor. On the event $\{\varrho<\infty,\ (A'_\varrho,X'_\varrho)\in\QQ\}$ put
\[
\begin{aligned}
 \tau'_{\QQ}&=\inf\{t\geq\varrho:X'_t\notin(\ell,h)\ \text{or}\ A'_t\leq z_c\},\\
 V'_n&=\E\Bigl[\ind_{\{\tau'_{\QQ}<\infty,\,X'_{\tau'_{\QQ}}=h\}}\,
 g_{(n-\Pi_{\tau'_{\QQ}-\varrho})^+}(A'_{\tau'_{\QQ}})\Bigm|\mathcal F'_\varrho\Bigr].
\end{aligned}
\]
If the competitor is dominated by the reference system, then $V'_n\leq v_n(A'_\varrho,X'_\varrho)$. If it dominates the reference system, then $V'_n\geq v_n(A'_\varrho,X'_\varrho)$.
\end{lemma}
\begin{proof}
To avoid assuming a sign for $(v_n)_{xx}$, solve the reference equation \eqref{eq:rec} for that derivative,
\[
 \tfrac12(v_n)_{xx}=\frac{\alpha(v_n-v_{n-1})}{a}-r(v_n)_x+\frac{(v_n)_z}{D}.
\]
Put $\mathcal L'_tv=b'_tv_x+\tfrac12a'_tv_{xx}-k'_tv_z$, with the derivatives evaluated at $(A'_t,X'_t)$. Substitution gives
\begin{equation}\label{eq:identity}
\begin{aligned}
  \mathcal L'_t v_n-\alpha(v_n-v_{n-1})
  ={}&(b'_t-r\,a'_t)(v_n)_x
     +\left(\frac{a'_t}{D}-k'_t\right)(v_n)_z\\
     &+\alpha\left(\frac{a'_t}{a}-1\right)(v_n-v_{n-1}) .
\end{aligned}
\end{equation}
By Lemmas~\ref{lem:equation} and~\ref{lem:monotone}, $(v_n)_x$, $(v_n)_z$ and $v_n-v_{n-1}$ are nonnegative. Thus \eqref{eq:adapted} makes the right-hand side of \eqref{eq:identity} nonpositive when the competitor is dominated, and the reverse inequalities make it nonnegative. The last factor retains the effect of elapsed time.

At stage $n\geq1$ the left-hand side of \eqref{eq:identity} is the drift of $v_{(n-\Pi_{t-\varrho})^+}(A'_t,X'_t)$ for $\varrho\leq t<\tau'_{\QQ}$, since arrivals contribute $-\alpha(v_n-v_{n-1})$. At stage zero the process vanishes. The derivatives of $v_n$ and the coefficients $a'_t$ are bounded on $\QQ$, so the stochastic integral is a martingale. The process stopped at $\tau'_{\QQ}$ is therefore a bounded supermartingale in the first case and a bounded submartingale in the second. At $\tau'_{\QQ}<\infty$ it equals the reward by the boundary data. On $\{\tau'_{\QQ}=\infty\}$ it tends to zero, because the stages are exhausted. Bounded convergence gives both claims.
\end{proof}

Lemma~\ref{lem:competitor} uses the Markov property of the reference system only. We next replace the stage rewards by arbitrary monotone functions of the time and resource used, and let the two systems start with different resources. Fix a common initial budget $\bar z\leq z_*$ from which both total costs are measured.

\begin{proposition}[One crossing against a competitor]\label{prop:kernel}
Let the reference system satisfy the monotonicity assumptions of Theorem~\ref{th:comparison} and fix $0<\ell<x<h$. Let $\varrho$ be a stopping time with $X'_\varrho=x$ on $\{\varrho<\infty\}$ and put $u'=\bar z-A'_\varrho$. Write $\mathbf Z'=(\tau'_h-\varrho,\bar z-A'_{\tau'_h})$ if after $\varrho$ the competitor hits $h$ before $\ell$, at the time $\tau'_h$, and $\mathbf Z'=(\infty,\infty)$ otherwise. For $0\leq u<\bar z-x$ let $\mathcal K(u,\cdot)$ be the law of $(\tau_h,\bar z-A_{\tau_h})$, with the same convention, for the reference system started at $(\bar z-u,x)$. Then on $\{\varrho<\infty\}$, for every bounded Borel function $f$ on $[0,\infty]^2$ that is nonincreasing in each coordinate,
\[
 \E[f(\mathbf Z')\mid\mathcal F'_\varrho]\leq\int f\dif\mathcal K(u,\cdot)
 \qquad\text{for }0\leq u\leq u',\ u<\bar z-x,
\]
if the competitor is dominated by the reference system. If it dominates the reference system, the reverse inequality holds for $u'\leq u<\bar z-x$.
\end{proposition}
\begin{proof}
We treat a dominated competitor. The other case reverses every inequality, and there the claim is immediate when $\bar z-u\leq h$, since the reference system then cannot reach $h$.

\smallskip
\noindent\textsc{Unequal starts.}\enspace
By \eqref{eq:adapted}, $k'_t>0$ whenever $a'_t>0$, and $X'$ does not increase while $a'_t=0$. If $\bar z-u'\leq h$, the resource therefore falls below $h$ before $X'$ can reach $h$, so $f(\mathbf Z')$ takes its smallest value and the claim holds. Otherwise $h<\bar z-u'\leq\bar z-u$. For cutoffs $z_c<\bar z-u'$, Lemmas~\ref{lem:competitor} and~\ref{lem:monotone} give
\begin{equation}\label{eq:unequal}
 V'_n\leq v_n(\bar z-u',x)\leq v_n(\bar z-u,x).
\end{equation}
Monotonicity of the reference system alone thus suffices even after a restart.

\smallskip
\noindent\textsc{Joint rewards.}\enspace
Give $[0,\infty]$ its compact order topology. Let $f$ be continuous on $[0,\infty]^2$ and nonincreasing in each coordinate. By subtracting its minimum $f(\infty,\infty)$ and rescaling we may take $0\leq f\leq1$ and $f(\infty,\infty)=0$. We approximate the payoff $f$ on success, with zero on failure.

For an integer $n\geq1$ use $n$ stages at rate $\alpha_n=\sqrt n$. The count divided by $\alpha_n$ will estimate time, and the mean lifetime of the stages tends to infinity. At a hit with $d$ stages left the desired reward as a function of the remaining resource $y$ is
\[
 G_{d,n}(y)=f\left((n-d)/\alpha_n,(\bar z-y)^+\right),
       \qquad 1\leq d\leq n .
\]
These functions are nondecreasing in $y$ and in $d$. We continue to pay zero at stage zero. The common $\bar z$ ensures that we compare total consumption, even at unequal starts.

First keep $n$ fixed. To include a hit at $X=A=h$, use the target $h-\delta$ and cutoff $z_c=h-\delta/2$, with $0<\delta<h-x$. Smooth all $G_{d,n}$ in $y$ with the same nonnegative mollifier of radius $\delta$, extending by constants beyond the endpoints of $[0,z_*]$. Multiply by a common smooth nondecreasing cutoff taking values in $[0,1]$, zero near $z_c$ and one on $[h,z_*]$. These are admissible data for Lemma~\ref{lem:equation} at the reduced target. On $[h,z_*]$ they converge uniformly to the prescribed rewards.

Average over the Poisson process first. At a successful exit at elapsed time $t$ with resource $y$ the smoothed payoff is
\[
 \sum_{\nu=0}^{n-1}e^{-\alpha_n t}\frac{(\alpha_n t)^\nu}{\nu!}
                      g_{n-\nu}(y).
\]
The following applies to the paths of either system. On a true upper hit the times of hitting $h-\delta$ increase to the hitting time of $h$ by continuity, and the resource at those hits is at least $h$. Thus the cutoff is one and the sum converges to the same expression with $G_{n-\nu,n}$ at the true hit. On a failed path, hits of the reduced targets before the lower barrier and the cutoff cannot occur along a sequence $\delta\downarrow0$ with bounded times. A finite limit would give a hit of $h$ before $\ell$ by continuity. Along any sequence of successful approximations on such a path the times therefore diverge, and the finite Poisson sum tends to zero. Bounded convergence, conditionally on $\mathcal F'_\varrho$ for the competitor, carries \eqref{eq:unequal} to the true level for each $n$.

Finally, for every fixed finite $t$ the rate-$\alpha_n$ Poisson count $\Pi^{(n)}_t$ satisfies
\[
 \E[(\Pi^{(n)}_t/\alpha_n-t)^2]=t/\alpha_n\longrightarrow0,\qquad
 \PP(\Pi^{(n)}_t\geq n)\leq t\alpha_n/n\longrightarrow0 .
\]
Conditioning on the path and using bounded convergence gives the comparison for $f$ at the actual crossing, with the stipulated value on failure.

\smallskip
\noindent\textsc{All monotone tests.}\enspace
Applying the comparison to countably many continuous tests at once, we may work with a regular conditional law of $\mathbf Z'$ given $\mathcal F'_\varrho$. To see that these tests suffice, identify each copy of $[0,\infty]$ with $[0,1]$ by $t\mapsto t/(1+t)$, sending $\infty$ to one. For a nonempty closed lower set $\mathcal C$ in the square, the distance to $\mathcal C$ is nondecreasing in each coordinate. Indeed, a point of $\mathcal C$ can be reduced coordinatewise to its minimum with the argument. Hence $(1-k\,\mathrm{dist}(\cdot,\mathcal C))^+$ decreases to $\ind_{\mathcal C}$ as $k\to\infty$ through continuous nonincreasing functions. Every Borel lower set is approximated from within in probability by the closed lower hulls of its compact subsets, by regularity. This gives the order for all lower sets and hence, by integration over level sets, for all bounded monotone Borel tests.
\end{proof}

Proposition~\ref{prop:kernel} contains the sufficiency part of Theorem~\ref{th:comparison} as the case in which the competitor is itself a Markov system. We now complete the proof of that theorem.

\begin{proof}[Proof of Theorem~\ref{th:comparison}]
\textsc{Necessity.}\enspace
Assume \eqref{eq:order} for all admissible arguments. Fix $(z,x)\in\Dt$ and take endpoints $x\pm\eps$. On any upper hit we have $A_{\tau_{x+\eps}}\geq x+\eps$, so choosing $U=z-x$ makes the resource constraint redundant. First use the deadline $t\eps^2$ with this $U$. Then use the allowance $u\eps^2$ with a fixed finite $T>0$. By \eqref{eq:localclock}, respectively,
\[
 P_0(a_2t)\geq P_0(a_1t),\qquad P_0(D_2u)\geq P_0(D_1u)
 \qquad(t,u>0).
\]
Since $P_0$ is strictly increasing, $a_2\geq a_1$ and $D_2\geq D_1$. Finally keep $T$ fixed and again take $U=z-x$. The leading terms cancel in the difference, so \eqref{eq:localdrift} gives
\[
 0\leq\lim_{\eps\downarrow0}\frac{2}{\eps}
 \left(V_2^\eps(T,U)-V_1^\eps(T,U)\right)=r_2-r_1 .
\]
This proves necessity at the chosen state without any monotonicity assumption.

\smallskip
\noindent\textsc{Sufficiency.}\enspace
Assume \eqref{eq:cond} and the monotonicity hypotheses for system $m$. The other system is a competitor with $a'_t=a_{3-m}(A'_t,X'_t)$, and similarly for $b'_t$ and $k'_t$. By \eqref{eq:cond} it dominates system $m$ if $m=1$ and is dominated by it if $m=2$. Proposition~\ref{prop:kernel} with $\varrho=0$ and $\bar z=z$ gives (ii), also from the starts $(z-u_j,x)$ with $0\leq u_2\leq u_1<z-x$. Taking rectangles at equal starts recovers \eqref{eq:order}.
\end{proof}

The proof compares any joint reward that favors earlier hits and lower total consumption. Since Proposition~\ref{prop:kernel} is conditional on the past of the competitor and allows unequal resources, it applies again at each later hit. Theorem~\ref{th:records} uses this property to order successive passages.

\subsection{The monotonicity assumption cannot be dropped}\label{app:counter}

The proof of sufficiency uses monotonicity of $k$ in $x$ to order the rewards by initial position (Lemma~\ref{lem:equation}) and monotonicity of $a$ and $r$ in $z$ to order them by initial resource (Lemma~\ref{lem:monotone}). In the next proposition, we show that dropping the second assumption can invalidate even the comparison for a single band, despite \eqref{eq:cond} and a constant consumption rate.

\begin{proposition}\label{prop:counter}
Even for a common constant consumption rate, the inequalities in \eqref{eq:cond} need not imply \eqref{eq:order} if neither system has the stated monotonicity in the resource.
\end{proposition}
\begin{proof}
Take $z_*=z=0.9$, $k_1=k_2=1$, $x=0.2$, $\ell=0.1$, $h=0.3$ and $T=0.3$. Let $f,g$ be nonnegative smooth functions supported in $(0,0.1)$ and $(0.15,0.3)$, respectively, with integrals $1$ and $0.2$. For a constant $\xi>0$, put
\[
   a_1=\xi^2,\quad a_2=\xi^2+f(0.9-A),\qquad
   b_1=b_2=g(0.9-A).
\]
The ratios agree because the supports are disjoint. Until exit, $0.9-A_t=t$. As $\xi\downarrow0$, the unconstrained path in system 1 converges uniformly in probability to $0.2+\int_0^t g(v)\dif v$, ending at $0.4$, so $V_1\to1$ for $U=0.3$. In system 2 the Brownian time by $0.1$ is at least one on paths still in the band. With $\zeta=\inf\{u:|W_u|=0.1\}$ for a standard Brownian motion $W$, symmetry gives
\[
 V_2\leq \PP(W_\zeta=0.1)+\PP(\zeta\geq1)
 \leq \tfrac12+\E[\zeta]=0.51 .
\]
\end{proof}

In Proposition~\ref{prop:counter} the extra variance of system~2 acts early and sends many paths below the band before the later drift can carry them up. Without monotonicity in the resource, the timing of the two effects, and not only their size, decides the comparison.

\section{Bounds for ordinary crossings}\label{app:crossing}

Proposition~\ref{prop:reversal}, Theorem~\ref{th:fixeddrift} and Table~\ref{tab:bounds} concern ordinary peaks, so the bounds must include paths that fall below an auxiliary level and later recover. We first bound the crossing probability and then use the bounds to prove the two reversals.

\subsection{Comparison with Brownian motion}\label{app:brownian}

We compare the displacement with Brownian motion of constant drift until the path leaves a band and bound separately the probability of leaving it below. Write $d=h-i_0>0$ and choose $0<w<i_0$ for the lower level $i_0-w$.
Let $z_0=s_0+i_0$ and assume $s_-=z_0-\gamma hT-h>0$. By \eqref{eq:resource}, until either level is reached or time $T$ elapses,
\begin{equation}\label{eq:box}
       i_0-w\leq i\leq h,\qquad
       s_-\leq s\leq s_+=z_0-i_0+w .
\end{equation}
Use bounds $0<\underline H\leq H\leq \overline H$ and $\underline r\leq (F-\gamma i)/H\leq \overline r$ on the admissible part of this rectangle. Here $\underline r,\overline r$ bound the ratio with $H$ in the denominator, since the displacement will be divided by $\sigma^2$. Put
\[
 v_-=\underline H T/\sigma^2,\qquad v_+=\overline H T/\sigma^2,\qquad y_d=d/\sigma^2,\qquad y_w=w/\sigma^2 .
\]
For $v,y>0$ and $r\in\mathbb R$ define
\begin{equation}\label{eq:brownian}
 \Psi(v,r,y)=\Phi\left(\frac{rv-y}{\sqrt v}\right)
       +e^{2ry}\Phi\left(\frac{-rv-y}{\sqrt v}\right).
\end{equation}
\pagebreak[3] Here $\Psi$ is the probability that a standard Brownian motion with drift $r$ reaches $y$ by time $v$. Our coefficient bounds apply only while the path stays in the rectangle \eqref{eq:box}. In the next proposition, we use $\Psi$ to bound the ordinary peak probability, with an error term $e^{-L}$ for paths that exit below and later return.

\begin{proposition}\label{prop:interval}
Let
\[
 L=\max\left\{
       \frac{\big[(y_w+\min(\underline r,0)v_+)^+\big]^2}{2v_+},
       \ 2(\underline r)^+ y_w\right\}.
\]
Then the ordinary peak probability satisfies
\begin{equation}\label{eq:bracket}
 \Psi(v_-,\underline r,y_d)-e^{-L}\ \leq\ P(T,h)\
                      \leq\ \Psi(v_+,\overline r,y_d)+e^{-L}.
\end{equation}
\end{proposition}
\begin{proof}
Let $\xi$ be the first hit of $h$ or $i_0-w$, capped at $T$, and set $X_t=(I_t-i_0)/\sigma^2$. The quadratic variation of its martingale part up to $\xi$ is
\[
 v(t)=\sigma^{-2}\int_0^t H(S_u,I_u)\dif u,\qquad t\leq\xi .
\]
The lower bound on $H$ makes $v$ strictly increasing. Write $t(v)$ for its inverse and $\widetilde W$ for the Brownian motion obtained by the martingale time change. Since $\dif v=H\dif t/\sigma^2$, we obtain
\[
 X_{t(v)}=\widetilde W_v+\int_0^v
 \frac{F(S_{t(q)},I_{t(q)})-\gamma I_{t(q)}}{H(S_{t(q)},I_{t(q)})}\dif q .
\]
Thus $\widetilde W_v+\underline r v\leq X_{t(v)}\leq \widetilde W_v+\overline r v$ up to $v(\xi)$. Extend $\widetilde W$ beyond the stop if necessary. We always have $v(\xi)\leq v_+$, and $v(\xi)\geq v_-$ if $\xi=T$.

Let $E_-$ be the event of hitting the lower level before the upper one and by time $T$. On $E_-$, $\widetilde W_v+\underline r v\leq-y_w$ at some $v\leq v_+$. Put $m=[y_w+\min(\underline r,0)v_+]^+$. For $m>0$ this requires a Brownian fall of at least $m$. Applying the maximal inequality to $\exp(-\theta \widetilde W_v-\theta^2v/2)$ gives
\[
 \PP(E_-)\leq\inf_{\theta>0}
   \exp(-\theta m+\theta^2v_+/2)=\exp(-m^2/(2v_+)).
\]
For $m=0$ this is the trivial bound one. When $\underline r>0$, the martingale $\exp[-2\underline r(\widetilde W_v+\underline r v)]$ reaches at least $\exp(2\underline r y_w)$ on $E_-$. Taking the smaller of the two probability bounds gives $\PP(E_-)\leq e^{-L}$.

Write $C(v,r)=\{\sup_{q\leq v}(\widetilde W_q+rq)\geq y_d\}$ and $E_h=\{M_T\geq h\}$. The pathwise bounds imply
\[
 C(v_-,\underline r)\setminus E_-\ \subseteq\ E_h\
 \subseteq\ C(v_+,\overline r)\cup E_- .
\]
For the first inclusion, suppose neither level is reached. The comparison then runs at least until $v_-$, throughout which $\widetilde W_v+\underline r v\leq X_{t(v)}<y_d$. For the second, an upper hit before a lower hit forces the upper comparison to reach $y_d$ by $v_+$. The exceptional event thus covers paths that fall and later recover.

Finally let $\phi_v$ denote the $N(0,v)$ density. Reflecting driftless paths at $y>0$ and weighting their endpoints by $\exp(rx-r^2v/2)$ gives the crossing probability with drift $r$ as
\[
 \int_y^\infty e^{rx-r^2v/2}\phi_v(x)\dif x
 +\int_{-\infty}^y e^{rx-r^2v/2}\phi_v(2y-x)\dif x .
\]
The first integrand equals $\phi_v(x-rv)$. In the second integral put $u=2y-x$ to obtain $e^{2ry}\int_y^\infty\phi_v(u+rv)\dif u$. These are the terms in \eqref{eq:brownian}. Taking probabilities in the inclusions proves \eqref{eq:bracket}.
\end{proof}

At a fixed noise level, \eqref{eq:bracket} gives the bounds reported in Table~\ref{tab:bounds}. For Theorem~\ref{th:fixeddrift} we let $\sigma\downarrow0$, and $w$ must be chosen so that the error $e^{-L}$ is negligible compared with the probabilities that decide the ranking. Both of these probabilities are small, since one is an early hit and the other a late miss. In the following lemma, we show that the same formula gives the exponential decay rate of both events, which can then be compared with the decay of $e^{-L}$.
\begin{lemma}\label{lem:tail}
Let $X_t=rt+\sigma W_t$ with $r>0$, where $W$ is standard Brownian motion. Fix $d,T>0$. For $rT<d$ let $\varrho_\sigma$ be the probability that $X$ reaches $d$ by time $T$. For $rT>d$ let $\varrho_\sigma$ be the probability that it does not. In either case,
\[
       \lim_{\sigma\downarrow0}-\sigma^2\log \varrho_\sigma
                 =\frac{(d-rT)^2}{2T}.
\]
\end{lemma}
\begin{proof}
Suppose first that $rT<d$. Reaching $d$ at or before $T$ requires $\sup_{t\leq T}W_t\geq(d-rT)/\sigma$, while $X_T\geq d$ is sufficient. By reflection, with $x_\sigma=(d-rT)/(\sigma\sqrt T)$,
\[
 1-\Phi(x_\sigma)\leq \varrho_\sigma\leq2\{1-\Phi(x_\sigma)\}.
\]
Both bounds have the stated rate since $\log(1-\Phi(x))\sim-x^2/2$ as $x\to\infty$.

Now suppose $rT>d$. A miss requires $X_T<d$, so the Gaussian tail gives the required lower bound on $-\sigma^2\log \varrho_\sigma$ in the limit. To bound it from above, condition on $X_T=y<d$. The conditional process has the law of $ty/T+\sigma(W_t-tW_T/T)$. Its drift parameter $r$ has disappeared. Reflection at $d$ gives the conditional probability of a hit as the ratio of the reflected and original driftless endpoint densities,
\[
 \exp\left(-\frac{(2d-y)^2-y^2}{2\sigma^2T}\right)
 =\exp\left(-\frac{2d(d-y)}{\sigma^2T}\right).
\]
On $d-2\delta\leq y\leq d-\delta$ the probability of avoiding $d$ is at least $1-e^{-2d\delta/(\sigma^2T)}$. Bounding the density of $X_T$ on this interval by its minimum gives
\[
 \varrho_\sigma\geq\bigl(1-e^{-2d\delta/(\sigma^2T)}\bigr)
 \frac{\delta}{\sigma\sqrt{2\pi T}}\,
 \exp\left(-\frac{(rT-d+2\delta)^2}{2\sigma^2T}\right).
\]
Taking the upper limit of $-\sigma^2\log \varrho_\sigma$ and then letting $\delta\downarrow0$ gives the matching rate.
\end{proof}

\subsection{\texorpdfstring{Proof of Proposition~\ref{prop:reversal}}{Proof of Proposition 4.4}}\label{app:reversal}

We treat the two deadlines separately. At the later one the drifts decide the order and the deterministic paths suffice, whereas at the earlier one the variances decide it.

\begin{proof}[Proof of Proposition~\ref{prop:reversal}]
Set $b_j^0=F_j(s_0,i_0)-\gamma i_0$ for $j\in\{{\rm P},{\rm G}\}$. Since $F_{\rm G}<F_{\rm P}$ and $\beta s_0>\gamma$, we can choose $(b_{\rm G}^0)^+<v<b_{\rm P}^0$ and set $T_2=d/v$. The deterministic peak increase by $T_2$ is $(b_j^0)^+d/v+O(d^2)$, strictly above $d$ for pairs and below it for gatherings. For fixed small $d$, the martingale maximal inequality and Gronwall's inequality give uniform convergence in probability to each deterministic path on $[0,T_2]$. Thus the respective crossing probabilities tend to one and zero.

For $t\leq d$ stop at exit from $(i_0-2d,h)$ or at $t$. Bound the absolute drift by $K_b$ and take the extrema $H_{j,\pm}$ on the admissible part of \eqref{eq:box} with $w=2d$, $T=d$. By continuity and \eqref{eq:reversalcond}, for small $d$,
\[
 H_{{\rm G},-}>\max\{H_{{\rm P},+},H_{{\rm G},+}/4\}.
\]
Write $\varrho_t(q)=2\{1-\Phi(q/(\sigma\sqrt t))\}$ with $\Phi$ the standard normal distribution function. Brownian time change and reflection give, for $K_bt<d$,
\begin{align*}
 P_{\rm G}(t,h)&\geq \varrho_t\left(\frac{d+K_bt}{\sqrt{H_{{\rm G},-}}}\right)
              -\varrho_t\left(\frac{2d-K_bt}{\sqrt{H_{{\rm G},+}}}\right),\\
 P_{\rm P}(t,h)&\leq 2\varrho_t\left(\frac{d-K_bt}{\sqrt{H_{{\rm P},+}}}\right).
\end{align*}
A Brownian rise of $d+K_bt$ by time $\sigma^2H_{{\rm G},-}t$ forces an exit. We subtract a bound on lower exits for gatherings and count either exit for pairs. For $T_1=t<T_2$ small enough, the first argument of $\varrho_t$ is smaller than the other two. Since $\sigma^2\log \varrho_t(q)\to-q^2/(2t)$ for $q>0$, the first term dominates both others.
\end{proof}

\subsection{\texorpdfstring{Proof of Theorem~\ref{th:fixeddrift}}{Proof of Theorem 4.5}}\label{app:fixeddrift}

Here the drifts agree, so at both deadlines we must compare probabilities that vanish as $\sigma\downarrow0$. We choose the lower level so far from the start that the error in Proposition~\ref{prop:interval} is negligible at the scale of these probabilities.

\begin{proof}[Proof of Theorem~\ref{th:fixeddrift}]
Choose $w_0>0$ large enough that
\[
           2w_0>\max_{k=1,2}\frac{(1-\theta_k)^2}{2\theta_k}.
\]
Take $w=w_0d$ in \eqref{eq:box}. For sufficiently small $d$, both $i_0-w$ and $s_-=z_0-\gamma hT-h$ are positive at the two deadlines. We use the exact extrema of $H_j$ and $(F-\gamma i)/H_j$ on the admissible part of the rectangle. Write $\underline r_j$ for the minimum of this ratio and $H_j^0=H_j(s_0,i_0)$. For $T=\theta d/b_0$, $\theta\in\{\theta_1,\theta_2\}$, the rectangle shrinks to the start as $d\downarrow0$. Thus both moment extrema tend to $H_j^0$ and both ratio extrema tend to $b_0/H_j^0>0$.

For either endpoint of the Brownian comparison \eqref{eq:bracket}, write $H'$ and $r'$ for the corresponding extrema and $T'=H'T$. By Brownian scaling,
$\Psi(T'/\sigma^2,r',d/\sigma^2)$ in \eqref{eq:brownian} is the probability that $r't+\sigma W_t$ reaches $d$ by time $T'$. Since $r'T'/d\to\theta$, for sufficiently small $d$ the rare event as $\sigma\downarrow0$ is a hit at the earlier deadline and a miss at the later one. For fixed small $d$, Lemma~\ref{lem:tail} gives the decay rate $\mathcal E=(d-r'T')^2/(2T')$ of the probability of the rare event. For both endpoints,
\begin{equation}\label{eq:exponent}
          \frac{\mathcal E}{d}\ \longrightarrow\
          \frac{b_0(1-\theta)^2}{2\theta H_j^0}
                    \quad\text{as }d\downarrow0.
\end{equation}
The lower-exit error $e^{-L}$ of Proposition~\ref{prop:interval} is at most $\exp(-2w_0\underline r_j d/\sigma^2)$. Its exponent divided by $d$ has lower limit at least $2w_0 b_0/H_j^0$, strictly larger than \eqref{eq:exponent}. At either deadline write $\mathcal E_j^-,\mathcal E_j^+$ for the smaller and larger decay rates for model $j$. For small enough fixed $d$,
\[
 \mathcal E_2^+<\mathcal E_1^-,\qquad \mathcal E_j^+<2w_0\underline r_jd .
\]
Let $\varrho_j=P_j(T_1,h)$ at the first date and $\varrho_j=1-P_j(T_2,h)$ at the second. Then \eqref{eq:bracket} yields
\[
 \liminf_{\sigma\downarrow0}\sigma^2\log(\varrho_2/\varrho_1)
 \geq \mathcal E_1^--\mathcal E_2^+>0 .
\]
\end{proof}

Together, \eqref{eq:exponent} and Lemma~\ref{lem:tail} show that the larger initial variance gives the smaller decay rate for both events. Greater variance therefore favors both an early hit and a late miss, which explains the reversal in Theorem~\ref{th:fixeddrift}.

\section{Reproducing the numerical bounds}\label{app:arithmetic}

Each reversal in Table~\ref{tab:bounds} is established by disjoint intervals for the two probabilities at each deadline. To make these intervals rigorous, we bound both the coefficients and the numerical evaluations in \eqref{eq:bracket}, so that rounding cannot determine the sign. In both comparisons $\beta=2$ and $\gamma=1$, so that
\[
      F-\gamma i=i\{s\,l(i)-1\},\qquad H=si\{l(i)+2\eta s\}.
\]
Here $l(i)=2$ and $\eta=0$ for pairs, whereas $l(i)=2-pi$ and $\eta=p+\rho(1-p)$ for triples. Set $i_-=i_0-w$, $i_+=h$ and let $l_-,l_+$ be the minimum and maximum of $l$ on $[i_-,i_+]$. With $s_\pm$ from \eqref{eq:box} we bound $b=F-\gamma i$ and $H$ by
\begin{align*}
 b_-&=\min_{i\in\{i_-,i_+\}} i(s_-l_--1),&
 b_+&=\max_{i\in\{i_-,i_+\}} i(s_+l_+-1),\\
 \underline H&=s_- i_-(l_-+2\eta s_-),&
 \overline H&=s_+ i_+(l_++2\eta s_+).
\end{align*}
In bounding $b$ we take both endpoints of the $i$ interval because the factor $s\,l(i)-1$ can have either sign. Since $\underline H>0$, the ratio $b/H$ is increasing in $b$ and is monotone in $H$ for each fixed $b$. Thus its bounds are the minimum and maximum of
\[
 \left\{\frac{b_-}{\underline H},\frac{b_-}{\overline H},
         \frac{b_+}{\underline H},\frac{b_+}{\overline H}\right\}.
\]
In all eight cases $L\geq15$ in Proposition~\ref{prop:interval}, so $e^{-L}\leq e^{-15}<10^{-6}$. For example, for pairs at $T=0.0004$ in the first comparison, substituting the coefficient bounds into \eqref{eq:bracket} and allowing $10^{-6}$ on either side gives an interval contained in $[0.16768,0.18309]$. Rounding outward to three decimals gives the first probability interval in Table~\ref{tab:bounds}.

To bound $\Phi$, take $u\in\mathbb R$, $v>0$ and $y=u^2/(2v)$. Write $\sgn(u)$ for the sign of $u$, with $\sgn(0)=0$. Rescaling the integral of the normal density to $[0,1]$ gives
\begin{align*}
 \Phi(u/\sqrt v)-\tfrac12
 &=\sgn(u)\sqrt{\frac{y}{\pi}}\int_0^1 e^{-yt^2}\dif t\\
 &=\sgn(u)\sqrt{\frac{y}{\pi}}
   \sum_{j=0}^\infty\frac{(-y)^j}{j!(2j+1)} .
\end{align*}
For $0<y<160$ the ratio of successive absolute terms is $y(2j+1)/[(j+1)(2j+3)]<1$ for $j\geq160$. The alternating remainder therefore places the sum between the partial sums through indices 160 and 161. The case $y=0$ is exact.

For $0\leq x<130$, each ratio after the first omitted exponential term is at most $x/130$. Summing the resulting geometric bound gives
\[
 0\leq e^x-\sum_{j=0}^{128}\frac{x^j}{j!}
 \leq\frac{x^{129}}{129!}\frac{1}{1-x/130}.
\]
For negative arguments we invert the positive bounds in reverse order. Rational bounds for $\pi$ follow from the alternating series in $\pi=16\arctan(1/5)-4\arctan(1/239)$. We enclose square roots by integer arithmetic and round the final probability intervals outward. The curves in Figure~\ref{fig:bounds} use direct floating-point evaluations on a grid.
\section{Numerical bounds for the pairwise comparison}\label{app:certify}

The peak and the final size in Table~\ref{tab:benchmark} depend on the entire path, while extinction depends on whether prevalence reaches zero by a specified time. We therefore work in two stages. We first bound prevalence as a function of cumulative removals, uniformly in time. We then translate these bounds into calendar time to control the extinction clock of Lemma~\ref{lem:extclock}.

For the table put $k=0$ for P and $k=1$ for E and C. Put $\eta=1$ for C and $\eta=0$ otherwise. In the notation of Section~\secref{sec:final}, with $i=1-y-s$,
\[
 \varphi(y,s)=2s(1-ki/4),\qquad \chi(y,s)=2s(1-ki/4+\eta s).
\]
Here $\gamma=1$, so $\chi=H/i=h_0$. Since $s\leq1-Y$ and $\dd Y=I\dd t$, the martingale $N$ in \eqref{eq:tracking} satisfies
\[
 \langle N\rangle_\infty\leq 2\sigma^2
       \int_0^1(1-y)(1+\eta(1-y))\dif y\leq 5\sigma^2/3.
\]
Indeed the integral with its factor $2$ equals $1+2\eta/3$. For $\sigma=10^{-4}$ the two-sided exponential martingale inequality gives
\[
 \PP\left(\sup_t|N_t|>0.0006\right)
 \leq2\exp\left(-\frac{0.0006^2}{2(5\sigma^2/3)}\right)
 =2e^{-10.8}<0.00005 .
\]
On the complementary event, simultaneously for all $t$,
\begin{equation}\label{eq:tube}
 |S_t-u(Y_t)|=|I_t-\psi(Y_t)|\leq \delta,\qquad \delta=0.0012 .
\end{equation}
To prove \eqref{eq:tube}, put $\widetilde I_t=I_t-\psi(Y_t)=u(Y_t)-S_t$ as in the proof of Theorem~\ref{th:joint}. On $0\leq y\leq1$ the solution of \eqref{eq:profile} stays in $(0,0.75]$, since its derivative is proportional to $-u$ with a bounded positive factor. If $\widetilde I_t>0$, let $r$ be its last zero before $t$. Subtracting \eqref{eq:tracking} from the profile equation gives
\[
 \widetilde I_t=N_r-N_t+\int_r^t
   \{\varphi(Y_v,S_v)-\varphi(Y_v,u(Y_v))\}\dif Y_v
 \leq N_r-N_t .
\]
The inequality follows from $\varphi_s\geq0$. On a negative excursion it reverses. Thus $|\widetilde I_t|\leq2\sup_v|N_v|$, which proves the claim.

We next enclose the deterministic profile on a grid of mesh $\Delta_y=10^{-5}$. On the stated range,
\[
 \varphi(y,s)=2s-\tfrac{k}{2}s(1-y-s),\qquad
 0\leq\varphi_s\leq3,\quad 0\leq\varphi_y\leq1 .
\]
It follows that $-2\leq u'\leq0$ and $|u''|=|-\varphi_y-\varphi_s u'|\leq8$. Write $y_j=j\Delta_y$ and $E_j(s)=s-\Delta_y\varphi(y_j,s)$. Since $E_j'\geq1-3\Delta_y>0$, Taylor's formula propagates an enclosure $u(y_j)\in[\underline u_j,\overline u_j]$ by
\[
 \underline u_{j+1}=E_j(\underline u_j)-4\Delta_y^2,\qquad
 \overline u_{j+1}=E_j(\overline u_j)+4\Delta_y^2,\qquad \underline u_0=\overline u_0=0.75 .
\]
Monotonicity of $u$ then gives, for $y_j\leq y\leq y_{j+1}$,
\[
 1-y_{j+1}-\overline u_j\leq\psi(y)\leq1-y_j-\underline u_{j+1}.
\]
As $I_t\to0$, \eqref{eq:tube} gives $|\psi(Y_\infty)|\leq\delta$. Keeping the cells whose intervals intersect $[-\delta,\delta]$ therefore encloses the final size. For an upper bound on the peak, maximize the cell upper bounds plus $\delta$. For a lower bound, maximize $1-y_j-\overline u_j-\delta$ over $y_j\leq0.4$. All these grid points are visited by time $2$, as checked below. Thus the same bounds decide the crossing of $0.29$ by time $2$. Since peak and final size lie in $[0,1]$, the exceptional event widens each mean bound by at most $0.00005$ on each side.

To pass to calendar time, use time steps $\Delta_t=10^{-4}$. Since $\dot Y=I\in[0,1]$ and $|\psi'|=|-1-u'|\leq1$, we have
\[
 \left|Y_{t+\Delta_t}-Y_t-\Delta_t\psi(Y_t)\right|
 \leq\int_t^{t+\Delta_t}\left(\delta+|Y_v-Y_t|\right)\dif v
 \leq \Delta_t(\delta+\Delta_t).
\]
The map $y\mapsto y+\Delta_t\psi(y)$ has derivative at least $1-\Delta_t$, so evaluating it at the two endpoints propagates the enclosure. In all three cases the lower bound for $Y_2$ exceeds $0.4$.

For a step starting with $Y_t\in[y^-,y^+]$, use $[y^-,\min(1,y^++\Delta_t)]$ throughout the step and \eqref{eq:tube} to bound $S$ and $I$. Let $\alpha_\pm$ and $h_\pm$ bound $\alpha$ and $h_0$, respectively, over that step. By \eqref{eq:clockext}, the multiplier of $B$ is the exponential of the integral of $\alpha$. Since $|\alpha|\leq1$ and $1+x\leq e^x\leq1+x+x^2$ for $|x|\leq \Delta_t$,
\[
 1+\Delta_t\alpha_-\leq B_{t+\Delta_t}/B_t\leq 1+\Delta_t\alpha_++\Delta_t^2 .
\]
Within the step the multiplier lies in $[1-\Delta_t,1+2\Delta_t]$. If $B_t\in[B_t^-,B_t^+]$, integration therefore gives
\[
 \Delta_t h_- B_t^-(1-\Delta_t)\leq
 \frac{U_{t+\Delta_t}-U_t}{\sigma^2}
 \leq \Delta_t h_+ B_t^+(1+2\Delta_t).
\]
All steps use the same event in \eqref{eq:tube}, so we charge its exceptional probability only once. For the resulting bounds $U_t^-\leq U_t\leq U_t^+$ at a query time, Lemma~\ref{lem:extclock} with $2i_0=1/2$ gives
\[
 e^{-1/(2U_t^-)}-0.00005\leq\PP(\tau\leq t)
 \leq e^{-1/(2U_t^+)}+0.00005 .
\]
For pairs, for example, the upper probability bound at $27.9$ is below $0.476$ and the lower bound at $28.3$ exceeds $0.502$. The median therefore belongs to $[27.9,28.3]$. The same test at the two endpoints of each interval gives the other medians in Table~\ref{tab:benchmark}.

We use integer arithmetic with outward rounding in units of $10^{-14}$ for the grid recursions, accumulating $U_t/\sigma^2$ before rescaling. The final exponential bounds use the rational arithmetic of Section~\secref{app:arithmetic}.

\section{The gathering Markov chain}\label{sec:chain}

Our diffusion keeps the noise generated by transmission but treats removals as a deterministic outflow. This is what makes $S+I$ a decreasing resource, the property used by the exact comparisons in Sections~\secref{sec:comparison}--\secref{sec:final}. In a finite population each infective is removed at its own random time. In this section we prove Theorem~\ref{th:chain} and Corollary~\ref{cor:chain}, which give the joint limit and the comparison with pairs for the Markov chain that describes such a population. Section~\secref{app:tracking} bounds the distance between the chain and the deterministic path uniformly in time. Section~\secref{app:branching} compares the last phase of the epidemic with a branching process, and Section~\secref{app:chainproof} combines the two. We end with simulations of the chain and with the results that rely on deterministic removal.

\subsection{The chain and its martingales}\label{app:chain}

Consider $n\geq K$ individuals. Gatherings occur at rate $n\lambda$, and the size of each is drawn from the law of $C$. The attendees of a gathering of size $c$ form a uniformly random subset of $c$ individuals. Given its composition, infections occur as in Section~\secref{sec:model}. Each infective is removed at rate $\gamma$, independently of all other events. Up to corrections of order $1/n$ in the rates, this is a density-dependent Markov chain in the sense of Kurtz~\cite{Kurtz71}. We write $(S_t,I_t,R_t)$ for the proportions at time $t$ and suppress their dependence on $n$. Fix $s_0,i_0>0$ with $z_0=s_0+i_0\leq1$ and start with $\lfloor ns_0\rfloor$ susceptible and $\lfloor ni_0\rfloor$ infectious individuals. Put
\[
 Y_t=z_0-S_t-I_t,\qquad Y^{\rm c}_t=\gamma\int_0^tI_v\dif v .
\]
Then $0\leq Y_0\leq2/n$ and $Y_t-Y_0$ is the proportion removed by time $t$, so $Y_t$ is nondecreasing and $0\leq Y_t\leq z_0$. We call $Y^{\rm c}$ the removal clock. It is continuous and increases strictly while $I>0$.

For $z\geq1$ let $\PP_{s,i}(Z=z)$ be the probability of $z$ infections at a gathering under the multinomial composition of Section~\secref{sec:model}, and let $\PP^n_{s,i}(Z=z)$ be the same probability for the chain. A gathering with $z$ infections changes $(S,I)$ by $(-z,z)/n$ and occurs at rate $n\lambda\PP^n_{S,I}(Z=z)$. The probabilities $\PP_{s,i}(Z=z)$ are polynomials in $(s,i)$. An infection requires a susceptible and an infectious attendee, so $si$ divides them. Drawing without replacement turns each power $x^k$ in the composition probabilities into $x(x-1/n)\cdots(x-(k-1)/n)$ and $1$ into $1-O(1/n)$ in the normalization. The factor $si$ is kept, so for a constant $C$,
\begin{equation}\label{eq:rates}
 \PP_{s,i}(Z=z)\leq C\,si,\qquad |\PP^n_{s,i}(Z=z)-\PP_{s,i}(Z=z)|\leq C\,si/n .
\end{equation}
Here and below $C$ denotes constants that do not depend on $n$. With $F_n=\lambda\sum_zz\PP^n_{s,i}(Z=z)$ and $H_n=\lambda\sum_zz^2\PP^n_{s,i}(Z=z)$, the differences $F_n-F$ and $H_n-H$ are thus at most $Csi/n$ in absolute value. Compensating the jumps gives
\begin{equation}\label{eq:chainmart}
 S_t=S_0-\int_0^tF_n(S_v,I_v)\dif v+N_t,\qquad
 Y_t=Y_0+Y^{\rm c}_t+\widehat N_t ,
\end{equation}
where $N$ and $\widehat N$ are martingales without common jumps. Their jumps are at most $K/n$, and
\[
 \langle N\rangle_t=\frac1n\int_0^tH_n(S_v,I_v)\dif v\leq\frac{C}{n}Y^{\rm c}_t,\qquad
 \langle\widehat N\rangle_t=\frac1nY^{\rm c}_t,\qquad \langle N,\widehat N\rangle=0 .
\]
For $|\theta|K\leq n$, the inequality $e^x-1-x\leq x^2$ for $|x|\leq1$ shows that $\exp(\theta N_t-\theta^2\langle N\rangle_t)$ and $\exp(\theta\widehat N_t-\theta^2\langle\widehat N\rangle_t)$ are supermartingales.

The infectious periods of the at most $n$ individuals who are ever infected are independent exponential variables with mean $1/\gamma$. While $\tau>t$ at least one individual is infectious, so $\tau$ is at most the sum of these periods. In particular $\tau<\infty$ almost surely and $\E[\tau^4]\leq Cn^4$.

\subsection{Uniform tracking}\label{app:tracking}

The deterministic path of the chain is that of Section~\secref{sec:final}. In the next lemma, we prove the counterpart of \eqref{eq:concentrate}. As in Lemma~\ref{lem:track}, we compare the path with its limit at equal values of a removal clock.

\begin{lemma}\label{lem:trackrem}
There exist constants $a_0,c_0,C_0>0$ such that for all $n$ and $n^{-1/2}\leq r<a_0$ there is an event $\Omega_r$ with $\PP(\Omega_r^c)\leq C_0e^{-c_0nr^2}$ on which
\[
 \sup_{t\geq0}\bigl\{|Y_t-\bar Y_t|+|S_t-\bar S_t|+|I_t-\bar I_t|\bigr\}\leq C_0r,\qquad
 |Y^{\rm c}_\infty-y_*|\leq C_0r .
\]
\end{lemma}
\begin{proof}
Let $\Omega_r=\{\sup_t|N_t|\leq r,\ \sup_t|\widehat N_t|\leq r,\ Y^{\rm c}_\infty\leq2\}$. If $Y^{\rm c}$ reaches $2$, then at that time $\widehat N=Y-Y_0-2\leq-1$ and $\langle\widehat N\rangle=2/n$. The supermartingale above with $\theta=-n/4$, applicable for $\widehat N$ because its jumps are $1/n$, gives $\PP(Y^{\rm c}_\infty>2)\leq e^{-n/8}$. Up to the time when $Y^{\rm c}=2$ both brackets are at most $C_1/n$ for some $C_1\geq K$. Taking $\theta=\pm nr/(2C_1)$ gives $\PP(\Omega_r^c)\leq4e^{-nr^2/(4C_1)}+e^{-n/8}$, which has the stated form for $r<1$. From now on we work on $\Omega_r$. Since $r\geq n^{-1/2}$, errors of order $1/n$ are at most $Cr^2$.

\emph{The removal clock.} Write $S^{\rm c}(v)$ and $I^{\rm c}(v)$, and similarly for $N$ and $\widehat N$, for the values when $Y^{\rm c}=v\leq Y^{\rm c}_\infty$. With $\varphi$ from Section~\secref{sec:final} and $I=z_0-Y-S$, we have $F\dif t=\varphi(Y,S)\dif Y^{\rm c}$. By \eqref{eq:rates} and \eqref{eq:chainmart},
\[
 S^{\rm c}(v)=S_0-\int_0^v\varphi\bigl(Y_0+w+\widehat N^{\rm c}(w),S^{\rm c}(w)\bigr)\dif w+N^{\rm c}(v)+O(r^2).
\]
Extend the profile to $[0,y_*+\delta_0]$ as in Lemma~\ref{lem:track}, with $\delta_0>0$ so small that $\psi'\leq-d_*/2$ on $[y_*-2\delta_0,y_*+\delta_0]$. While the path stays within distance $\delta_0$ of the extended curve $\{(y,u(y))\}$, Gronwall's inequality gives
\[
 |S^{\rm c}(v)-u(v)|\leq C_2r,\qquad |I^{\rm c}(v)-\psi(v)|\leq C_2r .
\]
Let $\psi_0>0$ be the minimum of $\psi$ on $[0,y_*-\delta_0]$ and choose $a_0$ with $C_2a_0<\min\{\psi_0,d_*\delta_0/2,\delta_0/2\}$ and so small that no jump exceeds $\delta_0/4$. Then the path cannot leave the neighborhood. Since $I\geq0$ while $\psi(y_*+\delta_0)\leq-d_*\delta_0/2$, the clock stops before $y_*+\delta_0$. Since $I^{\rm c}(Y^{\rm c}_\infty)=0$, we have $|\psi(Y^{\rm c}_\infty)|\leq C_2r<\psi_0$, which places $Y^{\rm c}_\infty$ in $(y_*-\delta_0,y_*+\delta_0)$ and gives $|Y^{\rm c}_\infty-y_*|\leq2C_2r/d_*$.

\emph{Calendar time.} For $t<\tau$, $\dd Y^{\rm c}_t/\dd t=\gamma I_t=\gamma\psi(Y^{\rm c}_t)+\gamma e_t$ with $|e_t|\leq C_2r$, while $\dd\bar Y_t/\dd t=\gamma\psi(\bar Y_t)$. Choose $T$ with $\bar Y_T\geq y_*-\delta_0$. Gronwall's inequality gives $|Y^{\rm c}_t-\bar Y_t|\leq C_Tr$ for $t\leq T\wedge\tau$. Reducing $a_0$, we may assume $C_Ta_0\leq\delta_0$. For $T\leq t<\tau$ both $Y^{\rm c}_t$ and $\bar Y_t$ then lie in $[y_*-2\delta_0,y_*+\delta_0]$, so
\[
 \frac{\dd}{\dd t}|Y^{\rm c}_t-\bar Y_t|\leq-\tfrac12\gamma d_*|Y^{\rm c}_t-\bar Y_t|+\gamma C_2r
 \quad\text{a.e.},
\]
and $|Y^{\rm c}_t-\bar Y_t|\leq\max\{C_T,2C_2/d_*\}r$. For $t\geq\tau$, $Y^{\rm c}_t=Y^{\rm c}_\infty$ and $\bar Y_t$ lies between $\bar Y_\tau$ and $y_*$, so a bound of the same form holds. Since $Y-Y^{\rm c}=Y_0+\widehat N$, $S-\bar S=\{S-u(Y^{\rm c})\}+\{u(Y^{\rm c})-u(\bar Y)\}$ and $I-\bar I=-(Y-\bar Y)-(S-\bar S)$, the Lipschitz continuity of $u$ completes the proof.
\end{proof}

Lemma~\ref{lem:trackrem} controls the chain over the whole outbreak, but its error is absolute. Near extinction the prevalence itself is smaller than the error, so we need a different description of the last phase.

\subsection{The last phase as a branching process}\label{app:branching}

When few infectives remain, a gathering rarely contains two of them, and each infective acts independently at the susceptible fraction $s_*$. By \eqref{eq:rates} the limits $\nu_z=\lambda\lim_{i\downarrow0}\PP_{s_*,i}(Z=z)/i$ exist. In the limiting branching process each particle dies at rate $\gamma$ and produces $z$ further particles at rate $\nu_z$, $1\leq z\leq K$. For a vector $\mu=(\mu_z)$ of such rates write $\alpha_\mu=\gamma-\sum_zz\mu_z$ and
\[
 \Gamma_\mu(v)=\gamma v-(1-v)\sum_{z=1}^K\mu_z\{1-(1-v)^z\},\qquad 0\leq v\leq1 .
\]
Since $F=\lambda\E_{s,i}[Z]$ and $\partial_iF(s_*,0)=\beta s_*$, we have $\alpha_\nu=\gamma-\beta s_*=\alpha_*$, and $\Gamma_\nu$ is the function $\Gamma$ of Theorem~\ref{th:chain}. In the next lemma, we show that the survival probability decays like $\kappa_*e^{-\alpha_*t}$, also when the rates are slightly perturbed.

\begin{lemma}\label{lem:branching}
Let $q_\mu(t)$ be the probability that the process with rates $\mu$ and one initial particle survives to time $t$. For $\mu$ in a neighborhood of $\nu$ and all $t\geq0$, $C^{-1}e^{-\alpha_\mu t}\leq q_\mu(t)\leq e^{-\alpha_\mu t}$. If $t_n\to\infty$ and $|\mu^n-\nu|\,t_n\to0$, then
\[
 e^{\alpha_*t_n}q_{\mu^n}(t_n)\longrightarrow\kappa_*=\exp\left\{-\int_0^1\left(\frac1v-\frac{\alpha_*}{\Gamma_\nu(v)}\right)\dif v\right\}\in(0,1).
\]
\end{lemma}
\begin{proof}
Conditioning on the first event of the initial particle gives $q'=-\Gamma_\mu(q)$ with $q(0)=1$. By Bernoulli's inequality and Taylor's formula, $zv-Cv^2\leq(1-v)\{1-(1-v)^z\}\leq zv$, so $\alpha_\mu v\leq\Gamma_\mu(v)\leq\alpha_\mu v+Cv^2$. For $\mu$ near $\nu$ we have $\alpha_\mu\geq\alpha_*/2$, and therefore $0\leq1/v-\alpha_\mu/\Gamma_\mu(v)\leq C$ on $(0,1]$. Separation of variables gives $t=\int_{q(t)}^1\dd v/\Gamma_\mu(v)$, that is,
\[
 \log q_\mu(t)+\alpha_\mu t=-\int_{q_\mu(t)}^1\left(\frac1v-\frac{\alpha_\mu}{\Gamma_\mu(v)}\right)\dif v\in[-C,0].
\]
This is the first claim. For the second, $q_{\mu^n}(t_n)\to0$, the integrands converge boundedly, and $\alpha_{\mu^n}t_n=\alpha_*t_n+o(1)$. The limit is less than one since $\Gamma_\nu(v)>\alpha_*v$ for $0<v\leq1$.
\end{proof}

We now switch from the deterministic path to the branching process at the time $R_n=(4\alpha_*)^{-1}\log n$, when about $I_*n^{3/4}$ infectives remain. This number is large enough to be known up to a small relative error and small enough for the susceptible fraction to have settled. Put $t_n(x)=(\log n+x)/\alpha_*$ and $\Lambda^\circ(x)=\exp(-\kappa_*I_*e^{-x})$, and let $\mathcal F_t$ be the filtration of the chain.

\begin{lemma}\label{lem:lastphase}
For every $x\in\mathbb R$, as $n\to\infty$,
\begin{equation}\label{eq:chaingumbel}
 \sup_{0\leq\Xi\leq1,\ \Xi\in L^\infty(\mathcal F_{R_n})}
 \bigl|\E[\Xi\ind_{\{\tau\leq t_n(x)\}}]-\Lambda^\circ(x)\E[\Xi]\bigr|\longrightarrow0 .
\end{equation}
Moreover $\sup_n\E[(\alpha_*\tau-\log n)^2]<\infty$.
\end{lemma}
\begin{proof}
Take $r=n^{-3/8}$ in Lemma~\ref{lem:trackrem}, so that $\PP(\Omega_r^c)\leq C\exp(-c_0n^{1/4})$. The deterministic path satisfies $\bar I_{R_n}=I_*n^{-1/4}(1+o(1))$ and $|\bar S_t-s_*|+\bar I_t\leq Cn^{-1/4}$ for $t\geq R_n$. On $\Omega_r$, therefore, $nI_{R_n}=I_*n^{3/4}(1+o(1))$ and
\begin{equation}\label{eq:settled}
 |S_t-s_*|+I_t\leq C_3n^{-1/4}\qquad\text{for all }t\geq R_n .
\end{equation}
While \eqref{eq:settled} holds, \eqref{eq:rates} bounds the rate $n\lambda\PP^n_{S_t,I_t}(Z=z)$ of gatherings with $z$ infections between $nI_t\mu^-_z$ and $nI_t\mu^+_z$, where $\mu^\pm_z=(\nu_z\pm C_4n^{-1/4})^+$. Until \eqref{eq:settled} first fails, we can thus couple the number of infectives with branching processes of rates $\mu^-$ and $\mu^+$ started at time $R_n$ from $nI_{R_n}$ particles, so that the infectives always include the particles of the first and are included among those of the second. Common particles share their removals, and a batch of new particles in a smaller process is also added to the larger ones.

\emph{The limit.} Let $t'_n=t_n(x)-R_n$. Conditionally on $\mathcal F_{R_n}$, the probability of $\{\tau\leq t_n(x)\}$ lies between $\{1-q_{\mu^+}(t'_n)\}^{nI_{R_n}}$ and $\{1-q_{\mu^-}(t'_n)\}^{nI_{R_n}}$, up to the conditional probability that \eqref{eq:settled} fails. Since $n^{-1/4}t'_n\to0$, Lemma~\ref{lem:branching} gives on $\{nI_{R_n}=I_*n^{3/4}(1+o(1))\}$
\[
 nI_{R_n}q_{\mu^\pm}(t'_n)=I_*n^{3/4}\,\kappa_*\,n^{1/4}e^{-\log n-x}(1+o(1))\longrightarrow\kappa_*I_*e^{-x} .
\]
Both bounds therefore converge to the constant $\Lambda^\circ(x)$ in probability. Multiplying by $\Xi$ and taking expectations gives \eqref{eq:chaingumbel}, uniformly in $\Xi$.

\emph{Second moments.} Write $G_n=\alpha_*\tau-\log n$. By the last remark of Section~\secref{app:chain}, $\E[\tau^2\ind_{\Omega_r^c}]\leq(\E[\tau^4])^{1/2}\PP(\Omega_r^c)^{1/2}\to0$. On $\Omega_r$ and for $x\geq0$, the upper process and $q_{\mu^+}(t)\leq e^{-\alpha_{\mu^+}t}$ give
\[
 \PP(G_n>x,\Omega_r)\leq Cn^{3/4}\exp\{-(\alpha_*-Cn^{-1/4})(t_n(x)-R_n)\}\leq Ce^{-x/2}
\]
for large $n$. For $0\leq x\leq\frac12\log n$, the lower process and the lower bound in Lemma~\ref{lem:branching} give $\PP(G_n\leq-x)\leq\exp(-ce^x)+C\exp(-c_0n^{1/4})$ with some $c>0$. Since $G_n\geq-\log n$, the values $x>\frac12\log n$ contribute at most $(\log n)^2\{\exp(-cn^{1/2})+C\exp(-c_0n^{1/4})\}$ to the second moment. These three bounds are integrable against $x\dif x$ uniformly in $n$.
\end{proof}

\subsection{\texorpdfstring{Proofs of Theorem~\ref{th:chain} and Corollary~\ref{cor:chain}}{Proofs of Theorem 7.4 and Corollary 7.5}}\label{app:chainproof}

It remains to identify the Gaussian fluctuations. We follow the proofs of Theorems~\ref{th:response} and~\ref{th:joint} with the two martingales of \eqref{eq:chainmart} in place of one.

\begin{proof}[Proof of Theorem~\ref{th:chain}]
\emph{The driving noise.} By \eqref{eq:rates} and Lemma~\ref{lem:trackrem}, the brackets of $\sqrt nN$ and $\sqrt n\widehat N$ converge to $\int_0^tH(\bar S_v,\bar I_v)\dif v$ and $\bar Y_t$, uniformly on compact time intervals in probability, and the jumps vanish. By the martingale central limit theorem \cite[Chapter~7, Section~1]{EK},
\begin{equation}\label{eq:drivers}
 \sqrt n\,(N,\widehat N)\ \Longrightarrow\
 \left(-\int_0^{\cdot}\sqrt{H(\bar S_v,\bar I_v)}\dif W_v,\ \int_0^{\cdot}\sqrt{\gamma\bar I_v}\dif\widehat W_v\right)
\end{equation}
on compact time intervals, with independent Brownian motions $W$ and $\widehat W$.

\emph{Final size.} Let $\Theta$ be the function of Section~\secref{sec:final}, multiplied by a smooth cutoff that equals one near the deterministic curve. Taylor's formula applied to the jumps of $\Theta(Y_t,S_t)$ gives
\[
 \Theta(Y_t,S_t)-\Theta(Y_0,S_0)=\mathcal M_t+\int_0^t(\Theta_y-\varphi\Theta_s)(Y_v,S_v)\dif Y^{\rm c}_v+O(Y^{\rm c}_t/n),
\]
where $\mathcal M=\int\Theta_s\dif N+\int\Theta_y\dif\widehat N$ up to a martingale with bracket at most $CY^{\rm c}/n^3$. On $\Omega_r$ with a small fixed $r$ the transport equation of Section~\secref{sec:final} makes the second term zero, and $\Theta(Y_\infty,S_\infty)=Y_\infty$ because $S_\infty=z_0-Y_\infty$. Since $\Theta(Y_0,S_0)=y_*+O(1/n)$,
\begin{equation}\label{eq:releaserem}
 \sqrt n(Y_\infty-y_*)=\sqrt n\mathcal M_\infty+o_{\PP}(1).
\end{equation}
By \eqref{eq:chainmart}, $\E[Y^{\rm c}_\infty]\leq1$ and $\E[(Y^{\rm c}_\infty)^2]\leq4$, so Lemma~\ref{lem:trackrem} yields $\E[Y^{\rm c}_\infty-Y^{\rm c}_T]\to y_*-\bar Y_T$. Hence, for every $T_n\to\infty$,
\begin{equation}\label{eq:tail}
 \lim_{T\to\infty}\limsup_{n\to\infty}n\E[(\mathcal M_\infty-\mathcal M_T)^2]=0,\qquad
 n\E[(\mathcal M_\infty-\mathcal M_{T_n})^2]\longrightarrow0 .
\end{equation}
Along the deterministic path $\bar\Theta_s=-J(\cdot,y_*)/d_*$ and $\bar\Theta_y=\bar\varphi\,\bar\Theta_s$. With \eqref{eq:drivers}, \eqref{eq:releaserem} and \eqref{eq:tail}, $\sqrt n(Y_\infty-y_*)$ converges in distribution to
\begin{equation}\label{eq:ZYrem}
 Z^\circ_Y=\int_0^\infty\frac{J(\bar Y_t,y_*)}{d_*}\Bigl\{\sqrt{H(\bar S_t,\bar I_t)}\dif W_t
 -\bar\varphi(\bar Y_t)\sqrt{\gamma\bar I_t}\dif\widehat W_t\Bigr\}.
\end{equation}

\emph{Peak.} Let $\widetilde I_t=I_t-\psi(Y_t)=u(Y_t)-S_t$ and $\widetilde\varphi_t$ be as in the proof of Theorem~\ref{th:joint}. Since $u'=-\varphi(\cdot,u)$, \eqref{eq:chainmart} gives
\[
 \dd\widetilde I_t=-\widetilde\varphi_t\widetilde I_t\dif Y^{\rm c}_t-\dd N_t-\varphi(Y_{t-},u(Y_{t-}))\dif\widehat N_t+\dd\epsilon_t,
\]
where $\widetilde I_0=O(1/n)$ and $\sup_{v\leq t}|\epsilon_v|=O_{\PP}(1/n)$. The solution of this linear equation depends continuously on its driving terms, so jointly with \eqref{eq:drivers}, $\sqrt n\,\widetilde I$ converges on compact time intervals to
\[
 Z^\circ(t)=\int_0^tJ(\bar Y_v,\bar Y_t)\Bigl\{\sqrt{H(\bar S_v,\bar I_v)}\dif W_v
 -\bar\varphi(\bar Y_v)\sqrt{\gamma\bar I_v}\dif\widehat W_v\Bigr\}.
\]
Let $\widehat t$ be the first maximizing time of $I$. By Lemma~\ref{lem:trackrem}, $\widehat t\to t_m$ in probability. Since $Y\geq0$ and $\psi\leq m_*$ on $[0,y_*+\delta_0]$, with probability tending to one
\[
 \widetilde I_{t_m}+\psi(Y_{t_m})-\psi(y_m)\leq M_\infty-m_*\leq \widetilde I_{\widehat t} .
\]
The profile difference on the left is $O_{\PP}(1/n)$, as in Theorem~\ref{th:joint}. Hence $\sqrt n(M_\infty-m_*)$ converges to $Z^\circ_M=Z^\circ(t_m)$, jointly with \eqref{eq:ZYrem}. Since $H(\bar S_t,\bar I_t)\dif t=\bar\chi(\bar Y_t)\dif\bar Y_t$ and $\gamma\bar I_t\dif t=\dd\bar Y_t$, the covariance matrix of $(Z^\circ_M,Z^\circ_Y)$ is $\mathbf\Sigma$ computed from $\bar\chi+\bar\varphi^2$ in place of $\bar\chi$. The splitting of $Z^\circ_Y$ into $J(y_m,y_*)Z^\circ_M/d_*$ and an independent remainder is as in Theorem~\ref{th:joint}.

\emph{Independence.} With probability tending to one, $M_\infty=\max_{t\leq R_n}I_t$, by Lemma~\ref{lem:trackrem} and $\bar I_t\to0$. By \eqref{eq:tail} with $T_n=R_n$, $\sqrt n(Y_\infty-y_*)=\sqrt n\mathcal M_{R_n}+o_{\PP}(1)$. The first two coordinates of \eqref{eq:chainjoint} therefore differ by $o_{\PP}(1)$ from $\mathcal F_{R_n}$-measurable variables. Applying \eqref{eq:chaingumbel} to $\Xi=f(\cdot)$ for Lipschitz functions $f$ of these variables with values in $[0,1]$ gives the joint limit.

\emph{Means.} Peak and final size are bounded, so their means converge to $m_*$ and $y_*$. By Lemma~\ref{lem:lastphase}, $\alpha_*\tau-\log n$ is uniformly integrable, and the law with distribution function $\exp(-ae^{-x})$ has mean $\log a+0.5772\ldots$, where the last number is Euler's constant. This gives \eqref{eq:chainmean}.
\end{proof}

\begin{proof}[Proof of Corollary~\ref{cor:chain}]
(i) By the proof of Corollary~\ref{cor:simultaneous}, $m_{*,{\rm G}}<m_{*,{\rm P}}$, $y_{*,{\rm G}}<y_{*,{\rm P}}$ and $\alpha_{*,{\rm G}}<\alpha_{*,{\rm P}}$. Theorem~\ref{th:chain} gives the convergence of the means and of $\tau/\log n$ to $1/\alpha_*$ in probability, and the comparison of the quantiles.

(ii) The two rules share $F$ and hence $s_*$, $\alpha_*$ and $I_*$. For $0<v<1$ the function $z\mapsto(1-v)^z$ is convex, so $\E[1-(1-v)^Z\mid c,m,1]$ is no larger under the second rule. As $i\downarrow0$ only gatherings with one infective contribute to $\sum_z\nu_z\{1-(1-v)^z\}=\lim_{i\downarrow0}\lambda\E_{s_*,i}[1-(1-v)^Z]/i$. Therefore $\Gamma_\nu$ is no smaller and $\kappa_*$ no larger under the second rule. If the conditional laws of $Z$ differ for some composition $(c,m,1)$ with $w_c>0$, strict convexity makes both inequalities strict. The claims about $\tau$ follow from Theorem~\ref{th:chain}.
\end{proof}

The proof shows where the chain and the diffusion differ. Removal noise adds the same term $\bar\varphi^2$ to the variance weight $\bar\chi$ of every rule with the same incidence, so orders of variances at fixed incidence are preserved. Near extinction, the diffusion replaces the branching process by a Feller diffusion with the same mean and the variance rate $h_*$, which changes the constant in the Gumbel law. Adding the removal noise $\gamma$ to $h_*$ does not repair this. For pairs, it gives the constant $2\alpha_*/(\beta s_*+\gamma)$ in place of $\kappa_*=\alpha_*/\gamma$.

\subsection{Simulation of the chain}\label{app:chainsim}

The chain can be simulated without discretization error by drawing its successive events. For Table~\ref{tab:chain} we used $10^6$ paths for $n=400$, $5\times10^5$ for $n=1600$ and $10^5$ for $n=10^4$ for each model of Table~\ref{tab:benchmark}, with the xoshiro256+ generator. The standard deviations of $\sqrt n(Y_\infty-y_*)$ at $n=10^4$ are $0.558$, $0.591$ and $0.648$ for P, E and C, against the limits $0.560$, $0.590$ and $0.645$. Those of $\sqrt n(M_\infty-m_*)$ are $0.587$, $0.536$ and $0.611$, against $0.608$, $0.561$ and $0.642$. The correlations of peak and final size are $0.401$, $0.347$ and $0.371$, against $0.390$, $0.338$ and $0.354$. The convergence of the peak is slower, because the mean of $M_\infty$ exceeds $m_*$ by $0.0026$ to $0.0032$ at this population size.

\subsection{Results that rely on deterministic removal}\label{app:deterministic}

The exact comparisons at a fixed noise level are different. Theorems~\ref{th:comparison} and~\ref{th:records} require the resource to decrease at a rate, $\dd A_t=-k\dif t$, and paths of $X$ that do not jump over a level. The chain has neither property. Even if removals are given an independent diffusive noise $\sigma\sqrt{\gamma I}$, the resource gains a martingale part. In the removal clock it is then a Brownian motion with drift $-1$ and variance rate $\sigma^2$, independent of the transmission noise. The elimination of the second derivative in the infection coordinate that leads to \eqref{eq:identity} now leaves a term proportional to the curvature of the reward of the reference system in the remaining resource. We do not know the sign of this curvature, and a comparison theorem would have to control it. We therefore do not know whether the sufficiency parts of Theorems~\ref{th:sharp} and~\ref{th:pair}, or Theorem~\ref{th:final}, extend to random removals at a fixed noise level. For the chain in a large population, Corollary~\ref{cor:chain} gives the comparison of all three outcomes. The certified bounds of Section~\secref{sec:numbers} use a monotone resource as well and concern the diffusion \eqref{eq:SIR}.

\section{\texorpdfstring{Proof of Theorem~\ref{th:decouple} and simulation details}{Proof of Theorem 7.3 and simulation details}}\label{app:decouple}

We use the notation of Sections~\secref{sec:final}--\secref{sec:joint}. The proof rests on an exact description of extinction as the absorption of a Feller diffusion run in the clock $U$ of \eqref{eq:clockext} (Section~\secref{app:feller}). It suggests an explicit approximation of the conditional probability of extinction given the path so far, which is a martingale up to an error of order $\sigma^2$ times a power of $L_\sigma$ (Section~\secref{app:fellerid}). In Section~\secref{app:decoupleproof} we follow this probability jointly with the predicted final size and compute their covariance. Section~\secref{app:nextorder} gives the constant in \eqref{eq:nextorder}, and Section~\secref{app:simulation} reports the simulations of the diffusion summarized in Section~\secref{sec:simulation}.

\subsection{Extinction as absorption in a random clock}\label{app:feller}

Lemma~\ref{lem:extclock} bounds extinction probabilities through the clock $U$. Its proof contains an exact statement, which we now make explicit. In the next lemma, we show that the extinction time is the time at which $U$ reaches the absorption time of a critical Feller diffusion, whose law does not depend on $\sigma$.

\begin{lemma}\label{lem:feller}
Let $\mathcal I_t=B_tI_t$ with $B$ and $U$ as in \eqref{eq:clockext}. On a possibly enlarged probability space there is a process $X$ with $X_0=i_0$, absorbed at zero and solving $\dd X_u=\sqrt{X_u}\dif\widetilde W_u$ for a standard Brownian motion $\widetilde W$, such that $\mathcal I_t=X(U_t)$ for all $t\geq0$. Its absorption time $\zeta$ satisfies $\PP(\zeta\leq u)=\exp(-2i_0/u)$ for $u>0$, and $\{\tau\leq t\}=\{\zeta\leq U_t\}$ for every $t\geq0$. For each fixed $R\geq0$, conditionally on $\mathcal F_R$, the process $X(U_R+\cdot)$ is a Feller diffusion of this type started at $\mathcal I_R$.
\end{lemma}
\begin{proof}
As in the proof of Lemma~\ref{lem:extclock}, $\mathcal I$ is a continuous local martingale with $\langle\mathcal I\rangle_t=\int_0^t\mathcal I_v\dif U_v$. While $SI>0$ the clock increases strictly, since $h_0>0$ there, and after $\tau$ we have $\mathcal I=0$. Let $U^{-1}$ be the right-continuous inverse of $U$ on $[0,U_\infty)$ and put $X_u=\mathcal I(U^{-1}(u))$ and $\mathcal G_u=\mathcal F_{U^{-1}(u)}$. Then $X$ is a continuous $(\mathcal G_u)$-local martingale, and the change of variables gives $\langle X\rangle_u=\int_0^uX_r\dif r$. If $U_\infty<\infty$, we continue $X$ after $U_\infty$ by an independent solution of the same equation, which stays at zero if $X$ has already been absorbed. The representation theorem for continuous local martingales \cite[Chapter~V]{RY} provides $\widetilde W$ on an enlarged space with $\dd X=\sqrt X\dif\widetilde W$. Pathwise uniqueness holds by the Yamada--Watanabe theorem, so the law of $X$ is determined, and $\E[e^{-\theta X_u}]=\exp\{-i_0\theta/(1+\theta u/2)\}$ gives $\PP(X_u=0)=\exp(-2i_0/u)$ as $\theta\to\infty$. Zero is absorbing for $X$, and $\mathcal I$ vanishes exactly from $\tau$ on, so $\tau\leq t$ if and only if $\zeta\leq U_t$. Finally $U_R$ is a $(\mathcal G_u)$-stopping time with $\mathcal G_{U_R}=\mathcal F_R$, and the strong Markov property of $X$ gives the last assertion.
\end{proof}

Lemma~\ref{lem:feller} shows that every departure of the law of $\tau$ from the Gumbel limit comes from the clock $U$, since the absorption time itself has the same law for every $\sigma$.

\subsection{The extinction probability along the path}\label{app:fellerid}

Fix $x$, write $t=t_\sigma(x)$ and $L=L_\sigma$, and let $C,b>0$ denote constants that do not depend on $\sigma$ and may change from line to line. Given the path up to a time $v<t$, Lemma~\ref{lem:feller} would give the conditional probability of extinction by $t$ exactly if the rest of the clock were known. We approximate the rest of the clock by its value along the deterministic path that starts from the current state. In the next lemma, we show that the resulting process is a martingale up to a drift of order $\sigma^2$ times powers of $L$.

For a state $(y,s)$ with $i=z_0-y-s\geq0$, let $(s_w,i_w)_{w\geq0}$ solve $s'=-F(s,i)$, $i'=F(s,i)-\gamma i$ from $(s,i)$. For $r>0$ put
\begin{equation}\label{eq:pidef}
\begin{aligned}
 \Upsilon(r,y,s)&=\int_0^r h_0(s_w,i_w)\exp\left\{\int_0^w\alpha(s_{w'},i_{w'})\dif w'\right\}\dif w,\\
 g(r,y,s)&=\frac{2i}{\sigma^2\Upsilon(r,y,s)},\qquad \pi(r,y,s)=e^{-g(r,y,s)}.
\end{aligned}
\end{equation}
Let $\mathcal U$ be the set of states $(y,s)$ with $i\geq0$ within a small fixed distance of the curve $\{(y,u(y)):0\leq y\leq y_*\}$, and let $\varpi=\partial_s\log\Upsilon$ be the derivative at fixed $y$.

\begin{lemma}\label{lem:fellerid}
On $\mathcal U$ and for all $r>0$,
\begin{equation}\label{eq:flowbounds}
 \Upsilon\geq C^{-1}(e^{br}-1),\qquad |\varpi|+|\partial_y\log\Upsilon|\leq C(1+r),\qquad |\partial_s\varpi|\leq C(1+r)^2 .
\end{equation}
While $(Y,S)$ stays in $\mathcal U$, the process $\pi(t-v,Y_v,S_v)$, $0\leq v<t$, has martingale part $\int(g/I)(1+I\varpi)\pi\dif N$ and drift
\begin{equation}\label{eq:pidrift}
 \tfrac12\sigma^2h_0\,\pi\bigl\{2g(g-1)\varpi+I\bigl[(g^2-g)\varpi^2+g\,\partial_s\varpi\bigr]\bigr\},
\end{equation}
which is at most $C\sigma^2(1+t-v)^2$ in absolute value. Here $g/I=2/(\sigma^2\Upsilon)$ is also defined for $I=0$.
\end{lemma}
\begin{proof}
A deterministic path that starts in $\mathcal U$ stays near the curve and ends at a state with $i=0$ and $s$ close to $s_*$, where $\alpha$ is close to $\alpha_*>0$. By compactness $\int_0^w\alpha\geq bw-C$ and $i_w\leq Ce^{-bw}$, uniformly on $\mathcal U$. This gives the first bound, since $h_0$ is bounded below on $\mathcal U$ and near the curve.

For the derivatives, consider the first and second variations of $(s_w,i_w)$ with respect to the initial state. The first variations solve a linear equation whose matrix converges exponentially fast and uniformly on $\mathcal U$ to
\[
 \begin{pmatrix}0&-\beta s_\infty\\0&\beta s_\infty-\gamma\end{pmatrix},\qquad s_\infty=\lim_{w\to\infty}s_w,\quad \beta s_\infty<\gamma .
\]
The variation of $s_w$ is therefore bounded and that of $i_w$ is at most $Ce^{-bw}$. Since $F$ is linear in $s$, each forcing term in the equation for the second variations contains the first variation of $i_w$, so the second variations satisfy the same bounds. It follows that the first and second derivatives of
\[
 \log h_0(s_w,i_w)+\int_0^w\alpha(s_{w'},i_{w'})\dif w'
\]
are at most $C(1+w)$. As $\Upsilon$ is the integral of the exponential of this function, the derivatives of $\log\Upsilon$ are averages over $[0,r]$ of its first derivatives, and $\partial_s\varpi$ is an average of its second derivative plus the variance of the first. This proves \eqref{eq:flowbounds}.

By the definition of $\Upsilon$,
\[
 \partial_r\Upsilon=h_0+\alpha\Upsilon+\gamma i\,\partial_y\Upsilon-F\,\partial_s\Upsilon ,
\]
and $i'=-\alpha i$ along a deterministic path. Without the second-order term, $g(t-v,Y_v,S_v)$ thus has drift $gh_0/\Upsilon=\sigma^2h_0g^2/(2I)$. Since $\partial_si=-1$ at fixed $y$,
\begin{equation}\label{eq:gderiv}
 \partial_sg=-\frac gi(1+i\varpi),\qquad \partial_s^2g=g\left(\frac{2\varpi}i+\varpi^2-\partial_s\varpi\right).
\end{equation}
The first identity gives the martingale part. As $\dd\langle N\rangle=\sigma^2h_0I\dif v$, It\^o's formula gives the drift
\[
 \pi\left\{-\frac{\sigma^2h_0g^2}{2I}+\tfrac12\sigma^2h_0I\bigl[(\partial_sg)^2-\partial_s^2g\bigr]\right\}.
\]
The terms in $g^2/I$ cancel, and the rest is \eqref{eq:pidrift}. The products $g\,e^{-g}$ and $g^2e^{-g}$ are bounded, so \eqref{eq:flowbounds} gives the last bound.
\end{proof}

The cancellation in this proof expresses that $e^{-2x_0/u}$ is the exact extinction probability of the Feller diffusion. Only the dependence of the remaining clock on the state survives, and it carries the factor $\sigma^2$. Since the drift is integrated over a time of order $L$, the total error is $O(\sigma^2L^3)$, which is negligible at the order $\sigma$ considered in Theorem~\ref{th:decouple}.

\subsection{\texorpdfstring{Proof of Theorem~\ref{th:decouple}}{Proof of Theorem 7.3}}\label{app:decoupleproof}

We follow the approximate extinction probability of Lemma~\ref{lem:fellerid} together with the predicted final size. Their covariance accumulates through the common martingale $N$, and it remains to evaluate the resulting integral up to an error $o(1)$. The constant $c_1$ and the variables that enter it are defined in Section~\secref{app:nextorder}.

\emph{Preparation.} Let $\xi$ be the first time at which $|Y-\bar Y|+|S-\bar S|+|I-\bar I|$ exceeds $\sigma^{1/2}$. By \eqref{eq:concentrate}, $\PP(\xi<\infty)\leq2e^{-b/\sigma}$, and for small $\sigma$ the path stays in $\mathcal U$ before $\xi$. Since $|\Delta_\sigma|\leq C/\sigma$ and $f'$ is bounded, the event $\{\xi<\infty\}$ changes the expectations below by $O(e^{-b/\sigma})$. We stop all processes at $\xi$ and omit these errors. Integrating the bound \eqref{eq:concentrate} shows that the second moment of $\sup_v\{|Y_v-\bar Y_v|+|S_v-\bar S_v|+|I_v-\bar I_v|\}$ is $O(\sigma^2)$. For the prevalence we also need decay in time,
\begin{equation}\label{eq:Idecay}
 \E\bigl[\ind_{\{v<\xi\}}|I_v-\bar I_v|^2\bigr]\leq C\sigma^2e^{-bv},\qquad v\geq0 .
\end{equation}
To see this, choose $T_0$ and $b$ with $\alpha(S_v,I_v)\geq2b$ for $T_0\leq v<\xi$. Then $e^{2bv}I_v$ is a supermartingale on $[T_0,\xi)$, so $\E[\ind_{\{v<\xi\}}I_v]\leq Ce^{-2bv}$. The difference $I-\bar I$ has drift $-\alpha(S,I)(I-\bar I)-\{\alpha(S,I)-\alpha(\bar S,\bar I)\}\bar I$ and variance rate $\sigma^2h_0I$. Applying It\^o's formula to $e^{bv}|I_v-\bar I_v|^2$ from $T_0$ and using that $\bar I_v\leq Ce^{-2bv}$ for a smaller $b$ gives \eqref{eq:Idecay}.

For each $\sigma$ the law of $\tau$ has at most countably many atoms. The left-hand side of \eqref{eq:decouple} and the distribution function of $\tau$ are right-continuous in $x$, the limiting expressions are continuous, and all error bounds below are uniform for $x$ in compact sets. We may therefore assume that $\PP(\tau=t)=0$. Write $\pi_v$, $g_v$ and $\varpi_v$ for $\pi$, $g$ and $\varpi$ at $(t-v,Y_v,S_v)$. As $v\uparrow t$, $\Upsilon\to0$ and hence $\pi_v\to\ind_{\{\tau\leq t\}}$ almost surely.

\emph{The law of the extinction time.} By Lemma~\ref{lem:fellerid} and bounded convergence,
\[
 \PP(\tau\leq t)=\pi_0+O(\sigma^2L^3).
\]
Along the deterministic path $\bar B_w=i_0/\bar I_w$ and $\bar I_w=I_*e^{-\alpha_*w}(1+O(e^{-\alpha_*w}))$, so $h_0(\bar S_w,\bar I_w)\bar B_w=(i_0h_*/I_*)e^{\alpha_*w}+O(1)$. Integrating over $[0,t]$ and using $\sigma^2e^{\alpha_*t}=e^x$ gives
\begin{equation}\label{eq:gzero}
 g_0=\frac{2\alpha_*I_*}{h_*}e^{-x}+O(\sigma^2L),\qquad \pi_0=\Lambda(x)+O(\sigma^2L),\qquad g_0\pi_0=\Lambda'(x)+O(\sigma^2L).
\end{equation}
This proves the last assertion of the theorem.

\emph{The predicted final size.} Put $\Delta^v=\{\Theta(Y_v,S_v)-y_*\}/\sigma$. Then $\Delta^0=0$, and $\Delta^v\to\Delta_\sigma$ as $v\to\infty$ since $\Theta(Y_\infty,S_\infty)=Y_\infty$. By the transport equation in the proof of Theorem~\ref{th:response},
\[
 \dd\Delta^v=\sigma^{-1}\Theta_s\dif N_v+\tfrac12\sigma\,\Theta_{ss}H\dif v .
\]
Write $\bar\Theta_s(v)$, $\bar h_0(v)$ and $\bar H_v=\bar h_0(v)\bar I_v$ for the values of $\Theta_s$, $h_0$ and $H$ at $(\bar Y_v,\bar S_v)$, and let $\mathsf N$ be a standard normal variable. The functions
\[
 f_v(z)=\E\left[f\left(z+\mathsf N\Bigl(\int_v^\infty\bar\Theta_s(w)^2\bar H_w\dif w\Bigr)^{1/2}\right)\right]
\]
satisfy $\partial_vf_v+\frac12\bar\Theta_s(v)^2\bar H_vf_v''=0$ and $f_v\to f$, and their first three derivatives are bounded by those of $f$. As $V_Y=\int_0^\infty\bar\Theta_s(w)^2\bar H_w\dif w$, we have $f_0'(0)=\E[f'(Z_Y)]$. By It\^o's formula $f_v(\Delta^v)$ has drift
\[
 \mu_v=\tfrac12\bigl(\Theta_s^2H-\bar\Theta_s(v)^2\bar H_v\bigr)f_v''(\Delta^v)+\tfrac12\sigma\,\Theta_{ss}Hf_v'(\Delta^v).
\]
Since $H=h_0I$, the bound \eqref{eq:Idecay} shows that the $L^2$-norm of $\mu_v$ is at most $C\sigma e^{-bv}$.

\emph{The covariance as an integral.} On $\{\tau\leq t\}$ the path is constant after $\tau$, so $\Delta^t=\Delta_\sigma$, and $|f_t-f|\leq C\int_t^\infty\bar H_w\dif w=O(\sigma^2)$. Let $b^\pi_v$ be the drift \eqref{eq:pidrift}. Lemma~\ref{lem:fellerid} and It\^o's formula for the product $f_v(\Delta^v)\pi_v$ on $[0,t)$ give
\begin{align*}
 \E\bigl[f(\Delta_\sigma)\ind_{\{\tau\leq t\}}\bigr]
 ={}&f_0(0)\pi_0+\E\int_0^t\bigl\{f_v(\Delta^v)b^\pi_v+\pi_v\mu_v\bigr\}\dif v\\
 &+\sigma\,\E\int_0^t\Theta_sh_0(1+I_v\varpi_v)f_v'(\Delta^v)g_v\pi_v\dif v+O(\sigma^2).
\end{align*}
Moreover $\E[f(\Delta_\sigma)]=f_0(0)+\E\int_0^\infty\mu_v\dif v$ and $\PP(\tau\leq t)=\pi_0+\E\int_0^tb^\pi_v\dif v$. Subtracting the product of the last two expressions yields
\begin{equation}\label{eq:covint}
 \operatorname{Cov}\bigl(f(\Delta_\sigma),\ind_{\{\tau\leq t\}}\bigr)
 =\sigma\,\E\int_0^t\Theta_sh_0(1+I_v\varpi_v)f_v'(\Delta^v)g_v\pi_v\dif v+\epsilon,
\end{equation}
where
\[
 \epsilon=\E\int_0^t\bigl(f_v(\Delta^v)-\E[f(\Delta_\sigma)]\bigr)b^\pi_v\dif v+\E\int_0^t(\pi_v-\pi_0)\mu_v\dif v-\pi_0\,\E\int_t^\infty\mu_v\dif v+O(\sigma^2).
\]
The first term is $O(\sigma^2L^3)$, because $f_v(\Delta^v)$ has bounded first moments, and the third is $O(\sigma e^{-bt})$. For the second, the martingale part of $\pi$ has bracket
\[
 \int_0^v\frac{2h_0}{\Upsilon(t-w,Y_w,S_w)}\,g_w\pi_w^2(1+I_w\varpi_w)^2\dif w\leq CL^2e^{-b(t-v)}\qquad\text{for }v\leq t-1
\]
by \eqref{eq:flowbounds}. Hence $\pi_v-\pi_0\to0$ in $L^2$ for each fixed $v$. Since the $L^2$-norm of $\mu_v$ is at most $C\sigma e^{-bv}$, dominated convergence shows that the second term is $o(\sigma)$. Thus $\epsilon=o(\sigma)$.

\emph{Reduction to the deterministic path.} Let $\bar\Upsilon_v=\Upsilon(t-v,\bar Y_v,\bar S_v)$, let $\bar\varpi_v$ be the value of $\varpi$ at the same point, and put
\[
 k_v=\exp\left\{-\int_0^v\frac{\bar h_0(w)}{\bar\Upsilon_w}\dif w\right\}
 =\frac{\int_v^t\bar h_0(w)\bar B_w\dif w}{\int_0^t\bar h_0(w)\bar B_w\dif w},\qquad 0\leq v<t .
\]
The second form follows by differentiation from $\bar B_v\bar\Upsilon_v=\int_v^t\bar h_0(w)\bar B_w\dif w$. We claim that, uniformly for $0\leq v<t$,
\begin{equation}\label{eq:qv}
 q_v:=\E\bigl[f_v'(\Delta^v)g_v\pi_v\bigr]=k_v\,\E[f'(Z_Y)]\,g_0\pi_0+O(\sigma L).
\end{equation}
By \eqref{eq:gderiv}, the drift of $g_v\pi_v=g_ve^{-g_v}$ is $-(h_0/\Upsilon)g_v\pi_v$ plus terms bounded by $C\sigma^2(1+t-v)^2$, where the terms in $g^2/I$ combine to the first expression because the function $ge^{-g}$ and its first two derivatives satisfy $(ge^{-g})'+(ge^{-g})''=-e^{-g}$. By \eqref{eq:flowbounds}, replacing $h_0/\Upsilon$ by $\bar h_0(v)/\bar\Upsilon_v$ changes it by at most $C(1+t-v)\{|Y_v-\bar Y_v|+|S_v-\bar S_v|\}\,\bar h_0(v)/\bar\Upsilon_v$, since $L\sigma^{1/2}\to0$. The drift of $f_v'(\Delta^v)$ is $O(\sigma e^{-bv})$ in $L^1$ by the argument for $\mu_v$. The joint bracket of $f_v'(\Delta^v)$ and $g_v\pi_v$ has density
\[
 -\sigma\,\Theta_sh_0(1+I_v\varpi_v)f_v''(\Delta^v)(1-g_v)g_v\pi_v ,
\]
with expectation at most $C\sigma(1+Le^{-bv})$ in absolute value. Therefore
\[
 q_v'=-\frac{\bar h_0(v)}{\bar\Upsilon_v}\,q_v+O\left(\sigma L\,\frac{\bar h_0(v)}{\bar\Upsilon_v}\right)+O\bigl(\sigma(1+Le^{-bv})\bigr).
\]
Variation of constants with $k_v\int_0^v(\bar h_0(w)/\bar\Upsilon_w)k_w^{-1}\dif w=1-k_v$ and $k_v\leq k_w$ for $w\leq v$ proves \eqref{eq:qv}.

By the bounds for the deviations, replacing $\Theta_sh_0(1+I_v\varpi_v)$ in \eqref{eq:covint} by $\bar\Theta_s(v)\bar h_0(v)(1+\bar I_v\bar\varpi_v)$ costs $O(\sigma L^2)$ in $L^1$ for each $v$, and hence $O(\sigma L^3)$ after integration. Together with \eqref{eq:qv} and \eqref{eq:gzero} this gives
\begin{equation}\label{eq:Dsigma}
\begin{aligned}
 \operatorname{Cov}\bigl(f(\Delta_\sigma),\ind_{\{\tau\leq t\}}\bigr)&=\sigma\Lambda'(x)\,\E[f'(Z_Y)]\,\mathcal D_\sigma+o(\sigma),\\
 \mathcal D_\sigma&=\int_0^t\bar\Theta_s(v)\bar h_0(v)(1+\bar I_v\bar\varpi_v)k_v\dif v .
\end{aligned}
\end{equation}

\emph{Evaluation of $\mathcal D_\sigma$.} The weights $\bar h_0(w)\bar B_w$ grow like $e^{\alpha_*w}$, so $1-k_v\leq Ce^{-\alpha_*(t-v)}$ and $\int_0^tk_v\dif v=t-1/\alpha_*+o(1)$. Since $\bar\Theta_s(v)\bar h_0(v)\to-h_*/d_*$ exponentially fast,
\[
 \int_0^t\bar\Theta_s(v)\bar h_0(v)k_v\dif v=-\frac{h_*}{d_*}\Bigl(t-\frac1{\alpha_*}\Bigr)+e_0+o(1).
\]
For the remaining part, let $a_v(w)$ be the derivative of $\alpha$ at time $w\geq v$ along the deterministic path from $(\bar Y_v,\bar S_v)$, with respect to the initial susceptible fraction at fixed removals. The terminal susceptible fraction of this path is $z_0-\Theta$, so $a_v(w)\to\beta\bar\Theta_s(v)$ exponentially fast. At the same rate, the corresponding derivative of $\log h_0$ tends to $-\bar\Theta_s(v)\partial_sh_0(s_*,0)/h_*$. By \eqref{eq:pidef}, $\bar\varpi_v$ is an average over $w\in[v,t]$ with weights $\bar h_0(w)\bar B_w$. The averaged quantity is this derivative of $\log h_0$ at time $w$ plus the integral of $a_v$ over $[v,w]$. The average of $w$ is $t-1/\alpha_*$ up to $O(Le^{-b(t-v)})$. Hence, up to the same error,
\[
 \bar\varpi_v=\beta\bar\Theta_s(v)\Bigl(t-\frac1{\alpha_*}-v\Bigr)+\int_v^\infty\bigl\{a_v(w)-\beta\bar\Theta_s(v)\bigr\}\dif w-\bar\Theta_s(v)\frac{\partial_sh_0(s_*,0)}{h_*}.
\]
Multiplying by $\bar\Theta_s(v)\bar H_vk_v$ and integrating, we may replace $k_v$ by one, because $\bar H_v\leq Ce^{-bv}$. With $V_Y=\int_0^\infty\bar\Theta_s(v)^2\bar H_v\dif v$ this gives
\begin{multline*}
 \int_0^t\bar\Theta_s(v)\bar H_v\bar\varpi_vk_v\dif v=\beta V_Y\Bigl(t-\frac1{\alpha_*}\Bigr)-V_Y\frac{\partial_sh_0(s_*,0)}{h_*}\\
 +\int_0^\infty\bar\Theta_s(v)\bar H_v\Bigl\{\int_v^\infty\bigl(a_v(w)-\beta\bar\Theta_s(v)\bigr)\dif w-\beta v\bar\Theta_s(v)\Bigr\}\dif v+o(1).
\end{multline*}
The last integral is $\operatorname{Cov}(Z_Y,Z_\alpha)$. Indeed, by linearity
\begin{align*}
 Z_Y&=-\int_0^\infty\bar\Theta_s(v)\sqrt{\bar H_v}\dif W_v,\\
 \partial_s\alpha(\bar S_w,\bar I_w)Z^S_w+\partial_i\alpha(\bar S_w,\bar I_w)Z^I_w&=-\int_0^wa_v(w)\sqrt{\bar H_v}\dif W_v,
\end{align*}
so the braces are the kernel of $Z_\alpha$ with respect to $-\sqrt{\bar H_v}\dif W_v$. Since $t-1/\alpha_*=(L+x-1)/\alpha_*$, adding the two parts gives
\[
 \mathcal D_\sigma=\frac1{\alpha_*}\Bigl(\beta V_Y-\frac{h_*}{d_*}\Bigr)(L+x-1)+c_1+o(1)=\vartheta(L+x-1)+c_1+o(1).
\]
With \eqref{eq:Dsigma} this proves \eqref{eq:decouple}.\qed

The proof shows where the two terms of $\vartheta$ and the constant come from. The factor $1$ in $1+\bar I_v\bar\varpi_v$ represents the noise that final size shares with prevalence, and it accumulates over the whole decline. The term $\bar I_v\bar\varpi_v$ represents the effect of a change in susceptibles on the remaining clock. It arises early in the outbreak, when $\bar I_v$ is not small, and grows with the remaining time.

\subsection{\texorpdfstring{The constant of order $\sigma$}{The constant of order sigma}}\label{app:nextorder}

We now define the constant $c_1$ in Theorem~\ref{th:decouple} and evaluate it for the models of Section~\secref{sec:numbers}. Let $(Z^S,Z^I)$ be the Gaussian limit of $((S-\bar S)/\sigma,(I-\bar I)/\sigma)$. It solves the linear equation obtained by differentiating the drift of \eqref{eq:SIR} along $(\bar S,\bar I)$, driven by $(-1,1)\sqrt{\bar H_v}\dif W_v$ from zero, and $Z_Y=-\lim_{v\to\infty}Z^S_v$. Put
\begin{align*}
 Z_\alpha&=\int_0^\infty\bigl\{\partial_s\alpha(\bar S_v,\bar I_v)\,Z^S_v+\partial_i\alpha(\bar S_v,\bar I_v)\,Z^I_v-\beta Z_Y\bigr\}\dif v,\\
 e_0&=\int_0^\infty\left\{\frac{h_*}{d_*}-\frac{J(\bar Y_v,y_*)}{d_*}h_0(\bar S_v,\bar I_v)\right\}\dif v .
\end{align*}
Both integrals converge, since $\partial_s\alpha\to-\beta$ and $Z^S_v\to-Z_Y$ exponentially fast. The constant is
\begin{equation}\label{eq:cone}
 c_1=\operatorname{Cov}(Z_Y,Z_\alpha)-V_Y\frac{\partial_sh_0(s_*,0)}{h_*}+e_0 .
\end{equation}
The first term comes from fluctuations of the decay rate before the end of the outbreak, the second from the effect of the terminal susceptible fraction on the noise near extinction, and the third from the part of the shared noise that arises before $h_0$ and $J$ reach their limits.

We computed $\vartheta$ and $c_1$ by solving the deterministic equations with relative tolerance $10^{-11}$ and the adjoint equations for the kernels of $Z_Y$ and $Z_\alpha$ backward on $[0,80]$. The computed $V_Y$ reproduces the limiting standard deviations $0.47333$ and $0.54053$ of final size that Section~\secref{sec:numbers} reports for rules E and C. The integral $\mathcal D_\sigma$ in \eqref{eq:Dsigma}, evaluated at the asymptotic median, differs from its limiting expression $\vartheta(L_\sigma+x-1)+c_1$ by less than $0.014$ at $\sigma=0.04$ and by less than $0.001$ at $\sigma=0.01$ for all three models. The constants are as follows.
\begin{center}
\begin{tabular}{@{}lcccccc@{}}
\hline
Model & $V_Y$ & $\vartheta$ & $\operatorname{Cov}(Z_Y,Z_\alpha)$ & $-V_Y\partial_sh_0/h_*$ & $e_0$ & $c_1$\\
\hline
P & $0.2013$ & $0.0586$ & $-0.423$ & $-1.522$ & $0.000$ & $-1.945$\\
E & $0.2240$ & $0.0347$ & $-0.630$ & $-1.506$ & $0.173$ & $-1.963$\\
C & $0.2922$ & $0.1390$ & $-0.577$ & $-2.218$ & $-0.138$ & $-2.932$\\
\hline
\end{tabular}
\end{center}
For pairs $e_0=0$, because $J(\bar Y_v,y_*)h_0(\bar S_v,\bar I_v)=h_*$ along the whole path. At the asymptotic median the right-hand side of \eqref{eq:nextorder} changes sign only when $L_\sigma$ exceeds $20.2$ for C, $31.9$ for P and $55.4$ for E. These values correspond to populations of about $6\times10^8$, $7\times10^{13}$ and $10^{24}$, respectively.

\subsection{Simulation details}\label{app:simulation}

The simulations in Section~\secref{sec:simulation} integrate \eqref{eq:SIR} by the Euler scheme with step $0.004$ while $I>30\sigma^2$. Below this level the scheme freezes $\alpha$ and $h_0$ at the current state over each step of length $0.02$ and draws $I$ exactly from the resulting linear Feller transition. That transition is a Poisson mixture of gamma laws with an atom at zero, so that, given the frozen coefficients, absorption within a step has its exact probability. The susceptible fraction is updated from $S+I$, which decreases by $\gamma\int I\dif t$ over the step, with the integral computed by the trapezoidal rule. We record the extinction time as the midpoint of the step in which $I$ reaches zero. Each path runs until $I$ reaches zero or time $400$, and every simulated path reached zero before time $40$. Each configuration combines two runs of the xoshiro256+ generator with different seeds. At $\sigma=0.01$ under C, a run of $2\times10^6$ paths with both step sizes halved gives probability $0.501$ of extinction by the asymptotic median and normalized covariance $-1.51\pm0.06$, against $0.503$ and $-1.50\pm0.04$ in the table below. The difference of the probability from $1/2$ thus falls from $0.003$ to $0.001$, so most of it is discretization error.

The following table gives the results at the asymptotic median $x$ of the Gumbel limit, with $3\times10^6$ paths for P and E and $4\times10^6$ for C. The covariance column is the left-hand side of \eqref{eq:nextorder} with one standard error, the prediction is the right-hand side of \eqref{eq:nextorder} without its remainder, and the last column is its leading term $\vartheta(L_\sigma+x-1)$ alone.
\begin{center}
\begin{tabular}{@{}lccccc@{}}
\hline
Model & $\sigma$ & $\PP(\alpha_*\tau-L_\sigma\leq x)$ & Covariance & Prediction & Leading term\\
\hline
P & $0.04$ & $0.499$ & $-1.50\pm0.01$ & $-1.49$ & $0.45$\\
P & $0.01$ & $0.503$ & $-1.26\pm0.04$ & $-1.33$ & $0.62$\\[3pt]
E & $0.04$ & $0.500$ & $-1.71\pm0.01$ & $-1.70$ & $0.26$\\
E & $0.01$ & $0.504$ & $-1.54\pm0.04$ & $-1.61$ & $0.36$\\[3pt]
C & $0.04$ & $0.498$ & $-1.92\pm0.01$ & $-1.91$ & $1.02$\\
C & $0.02$ & $0.501$ & $-1.71\pm0.02$ & $-1.72$ & $1.21$\\
C & $0.01$ & $0.503$ & $-1.50\pm0.04$ & $-1.53$ & $1.40$\\
C & $0.005$ & $0.504$ & $-1.46\pm0.08$ & $-1.34$ & $1.60$\\
\hline
\end{tabular}
\end{center}
The two-term prediction describes the covariance within about two standard errors in every case. The leading term is positive throughout, so it would give the wrong sign at these noise levels. The ancillary files contain the simulation program and the scripts that compute $\vartheta$, $c_1$ and this table.

\section{Deviations from the deterministic path}\label{app:deviations}

This section contains two proofs that support Sections~\secref{sec:final} and~\secref{sec:duration}. The first bounds the distance to the deterministic path uniformly in time. The second uses this bound to show that the epidemic ends with probability exponentially close to one, although never with probability one.

\subsection{\texorpdfstring{Proof of Lemma~\ref{lem:track}}{Proof of Lemma 5.3}}\label{app:track}

At equal removals, the martingale $N$ controls the distance between $S$ and $u(Y)$. We then pass to calendar time, where the negative slope of $\psi$ at $y_*$ keeps the error bounded for all times.

\begin{proof}[Proof of Lemma~\ref{lem:track}]
Before the first zero, $u\geq s_0e^{-cy}$, so a zero occurs before $z_0$. There $\psi'=cs_*-1\leq0$. Equality would give $\psi''=-c$ at that zero, contradicting positivity on the left. Extend the profile slightly beyond $y_*$. With $L$ a Lipschitz constant for $\varphi$ in $s$ on this extended region, \eqref{eq:tracking} gives, until that endpoint,
\[
 \sup_{v\leq t}|S_v-u(Y_v)|\leq e^{Lz_0}\sup_{v\leq t}|N_v|,
 \qquad \langle N\rangle_\infty\leq Kcz_0\sigma^2 .
\]
On $\{\sup_{t\geq0}|N_t|\leq r\}$, Gronwall's inequality for $Y$ gives $|Y-\bar Y|\leq C_Tr$ up to any fixed $T$, where $C_T$ is independent of $r$ and $\sigma$. Choose $T$ so that $\bar Y$ thereafter stays in the middle half of an interval about $y_*$ with $\psi'\leq-d_*/2$. There,
\[
 \frac{\dd}{\dd t}|Y-\bar Y|
 \leq-\tfrac12\gamma d_*|Y-\bar Y|+\gamma e^{Lz_0}r
 \quad\text{a.e.}
\]
For small $r$ these bounds preclude exit by continuity. The exponential martingale inequality for $N$ proves \eqref{eq:concentrate}.
\end{proof}

The same argument with one more martingale gives the corresponding bound for the Markov chain (Lemma~\ref{lem:trackrem}).

\subsection{The probability that extinction never occurs}\label{app:mass}

By Proposition~\ref{prop:exist}, exhaustion of susceptibles while $I>0$ implies $\tau=\infty$. We prove that, for some $C,b>0$ independent of $\sigma$,
\[
 0<\PP(\tau=\infty)\leq Ce^{-b/\sigma^2}.
\]

\emph{Lower bound.} To bound the probability from below, we stop $S$ at zero and keep prevalence away from zero, so that transmission noise can still drive $S$ down. Let $0<t_0<i_0/(4\gamma)$ and $\xi=\inf\{t:S_t=0\ \text{or}\ I_t=i_0/4\}$. Until $\xi\wedge t_0$,
\[
 I_t\geq i_0/4,\qquad
 \sigma^2H(S_t,I_t)\geq aS_t
\]
for some $a>0$, by \eqref{eq:F}. To bound the probability that $S$ reaches zero first, use the function $w(t,s)=\exp[-2s/(a(t_0-t))]$. Then
\[
 w_t-Fw_s+\tfrac12\sigma^2H w_{ss}
 =w\left(\frac{2F}{a(t_0-t)}
 +\frac{2(\sigma^2H-as)}{a^2(t_0-t)^2}\right)\geq0 .
\]
Apply optional sampling at $\xi\wedge t$, $t<t_0$, and take the upper limit as $t\uparrow t_0$. On $\{\xi>t_0\}$ the value tends to zero. On an exit through $I=i_0/4$, \eqref{eq:resource} gives $S_\xi\geq z_0-\gamma t_0-i_0/4>s_0+i_0/2$, so the value is at most $w(0,s_0+i_0/2)$. Therefore
\[
 \PP(\tau=\infty)\geq\PP(\xi\leq t_0,S_\xi=0)
 \geq e^{-2s_0/(at_0)}-e^{-(2s_0+i_0)/(at_0)}>0 .
\]

\emph{Upper bound.} Fix a small radius in \eqref{eq:concentrate}. Since $\bar S_t\to s_*>0$ and $\gamma-\beta s_*>0$, on the event of uniform closeness both $\alpha$ and $h_0$ are bounded below by positive constants after a deterministic time. Hence $U_\infty:=\lim_{t\to\infty}U_t=\infty$ there. For each fixed $t$, $U_t$ has a deterministic upper bound by \eqref{eq:clockext}. Lemma~\ref{lem:extclock} gives
\[
 \PP(\tau>t)\leq 1-e^{-2i_0/u_-}+\PP(U_t<u_-)\qquad\text{for every }u_->0.
\]
Let $t\to\infty$ and then $u_-\to\infty$ and use \eqref{eq:concentrate}.

The lower bound holds at every noise level, so the mean extinction time of the diffusion is infinite. The upper bound shows that each fixed quantile is nevertheless finite for small noise.

\end{document}